\documentclass[11pt,twoside]{amsart}
\input{includeNice3}
\usepackage{mabliautoref}
\usepackage{amssymb}
\usepackage{amscd}
\usepackage[abbrev,alphabetic]{amsrefs}
\usepackage{hyperref}
\usepackage[a4paper,margin=1in]{geometry}  
\usepackage{CJKutf8}
\usepackage{soul}
\usepackage{multicol}
\usepackage{mathrsfs}
\usepackage{xypic}
\usepackage{tikz-cd}
\usepackage{caption}

\usepackage{url}
\RequirePackage{booktabs, multirow}
\RequirePackage{pgf}

\theoremstyle{plain}
\title[Witt CMness of log canonical 3-fold singularities]
{Witt Cohen--Macaulayness of log canonical threefolds} 
\author[J.~Baudin, F.~Bernasconi and Q.~Posva]{Jefferson Baudin, Fabio Bernasconi and Quentin Posva} 

  \address{Department of Mathematics, Stockholm University, Albano Hus 1, Stockholm, Sweden}
  \email{jefferson.baudin@outlook.com}

\address{Dipartimento di Matematica “Guido
Castelnuovo”, SAPIENZA Università di Roma, Piazzale Aldo Moro 5, I-00185,
Roma} 
\email{fabio.bernasconi@uniroma1.it}

\address{Institut de Mathématiques, Université de Neuchâtel, Rue Emile-Argand 11, 2000 Neuchâtel, Switzerland} 
\email{quentin.posva@unine.ch}

\DeclareMathOperator{\Diff}{Diff}

\DeclareMathOperator{\Supp}{Supp}

\DeclareMathOperator{\id}{id}
\DeclareMathOperator{\Spec}{Spec}

\DeclareMathOperator{\Pic}{Pic}

\DeclareMathOperator{\Frac}{Frac}
\DeclareMathOperator{\Ext}{Ext}
\DeclareMathOperator{\crys}{crys}
\DeclareMathOperator{\Proj}{Proj}

\DeclareMathOperator{\Hom}{Hom}
\DeclareMathOperator{\Tr}{Tr}

\DeclareMathOperator{\Exc}{Exc}
\DeclareMathOperator{\pr}{pr}

\DeclareMathOperator{\res}{res}
\DeclareMathOperator{\im}{im}
\DeclareMathOperator{\depth}{depth}
\DeclareMathOperator{\codim}{codim}

\DeclareMathOperator{\ord}{ord}
\DeclareMathOperator{\coker}{coker}

\DeclareMathOperator{\Nklt}{Nklt}
\DeclareMathOperator{\perf}{perf}
\DeclareMathOperator{\RGamma}{R\Gamma}

\newcommand{\et}{\acute{e}t}

\newcommand{\sHom}{\mathcal{H}om}

\newcommand{\bP}{\mathbb{P}}
\newcommand{\bA}{\mathbb{A}}

\newcommand{\sO}{\mathcal{O}}

\newcommand{\Z}{\mathbb{Z}}
\newcommand{\bZ}{\mathbb{Z}}

\newcommand{\bF}{\mathbb{F}}

\newcommand{\fm}{\mathfrak{m}}

\newcommand{\sE}{\mathcal{E}}
\newcommand{\sG}{\mathcal{G}}
\newcommand{\bQ}{\mathbb{Q}}
\newcommand{\sQ}{\mathcal{Q}}
\newcommand{\sF}{\mathcal{F}}

\newcommand{\sN}{\mathcal{N}}

\newcommand{\sY}{\mathcal{Y}}

\newcommand{\cA}{\mathcal{A}}
\newcommand{\cO}{\mathcal{O}}

\renewcommand{\cH}{\mathcal{H}}
\newcommand{\sI}{\mathcal{I}}

\renewcommand{\cR}{\mathcal{R}}

\newcommand{\cF}{\mathcal{F}}
\newcommand{\cC}{\mathcal{C}}

\newcommand{\cN}{\mathcal{N}}

\newcommand{\cM}{\mathcal{M}}

\DeclareMathOperator{\Tors}{Tors}
\DeclareMathOperator{\coh}{coh}
\DeclareMathOperator{\Crys}{Crys}

\newcommand{\HHom}{\mathcal{H}om}

\newcommand{\inc}{\subseteq}

\begin{document}
	
\maketitle

\begin{abstract}
   We study various weakenings of Serre's conditions on the depth of algebraic varieties over perfect fields of characteristic $p > 0$ via Witt vectors, and establish new vanishing theorems for Witt vector cohomology. As applications, we prove that points on log canonical threefold singularities that are not log canonical centers are Witt--$S_3$, and that fibers of locally stable families are $S_2$ up to universal homeomorphism (and thus Witt-$S_2$).
\end{abstract}

\tableofcontents

\section{Introduction}

Over fields of characteristic 0, the study of the depth and rationality properties of the singularities appearing in the Minimal Model Program (MMP, for short) has been crucial for the development of birational geometry (see e.g.\ the book \cite{kk-singbook}). A fundamental result of Elkik shows that singularities of klt type are Cohen--Macaulay (CM, for short) and rational \cite{Elkik_Rationalite_des_singularites_canoniques}. The study of log canonical singularities has proven more complicated. From the cohomological point of view, we can summarise two of the main properties of log canonical singularities in the following:

\begin{thm}[Characteristic 0] \label{thm_char0}
    Let $(x \in X)$ be a log canonical singularity over a field of characteristic 0. The following hold:
    \begin{enumerate}
        \item[(1)] If $x$ is not a log canonical centre, then $X$ satisfies Serre's condition $S_3$ (see \cite{Ale08, kollar-local-kvv});
        \item[(2)] $X$ has Du Bois singularities (see \cite{Kollar-Kovacs-lc-dubois}).
    \end{enumerate}
\end{thm}
These results have important consequences for moduli theory in characteristic 0: the result on the depth is used to show the properness of the moduli stack of stable pairs \cite[Definition–Theorem 2.3]{k-families-book}, and the Du Bois property implies that the CM locus is both open and closed for locally stable families \cite[Corollary 1.6]{Kollar-Kovacs-deformations}.

Over fields of prime characteristic $p>0$, results analogous to \autoref{thm_char0}.(1) have been established for $F$-singularities: strongly $F$-regular singularities are CM and $F$-rational, and $F$-pure singularities satisfy the $S_3$ condition outside of centres of $F$-purity \cite{Patakfalvi--Schwede}. 
While these results are useful in several contexts, these $F$-singularity classes  are too restrictive for the purposes of the MMP and moduli theory in characteristic $p>0$ and the general comprehension of the cohomological properties of klt and log canonical singularities remains an active area of research. For example, some klt singularities fail to be CM already in dimension 3 in low characteristics \cite{Cascini--Tanaka--non-normal, Ber21, ABL22, Totaro_Terminal_non_CM_3folds}, and the $S_3$ result for closed points of log canonical threefold singularities that are not log canonical centres is false in every positive characteristic \cite[Theorem 1.3]{ABP24}.

For these reasons, it is natural to seek a weakening of the depth condition that holds uniformly for singularities in positive characteristic. In the recent paper \cite{Bau25}, the first author introduces variants of the Serre properties $S_i$ in terms of $\mathbb{Q}_p$-cohomology and Witt vectors, and establishes a Witt vectors analogue of the Grauert--Riemenschneider theorem. 
As a consequence, he shows that klt threefold singularities are Witt--CM. 
The aim of this article is to extend this result to the class of threefold log canonical singularities, to obtain a similar statement to \autoref{thm_char0}.(1).

\setcounter{theorem}{0}
\begin{thm_letter} [see \autoref{thm: witt--CM--lc}] \label{thm: main-3fold-logcanonical}
    Let $X$ be a threefold log canonical singularity over a perfect field of characteristic $p>0$. 
    If $x\in X$ is not a log canonical centre of $X$, then $X$ is Witt--$S_3$ around $x$. 
\end{thm_letter}

We briefly explain the strategy underlying the proof of \autoref{thm: main-3fold-logcanonical}. In characteristic $0$, as explained in \cite[Section 7.3]{kk-singbook}, part (1) of \autoref{thm_char0} is proved by relating the vanishing of the second local cohomology group of a point to the torsion-freeness of certain higher direct images from a resolution. The latter is then established using the Ambro--Fujino torsion-free theorems \cite{Ambro03,Fujino-vanishing}. These torsion-freeness statements are known to fail for coherent cohomology in characteristic $p$, as illustrated by examples of wild fibres in elliptic fibrations.
Nevertheless, after replacing the structure sheaf $\mathcal{O}_X$ with the collection $\left\{W_n \mathcal{O}_X \right\}_n$, we prove a torsion-free statement for the first higher direct images of Witt vector sheaves:
\begin{thm_letter} [see \autoref{prop:reduced_fiber_thm}] \label{thm: main-witt-vanishing}
    Let $C$ be a regular curve, let $X$ be a snc variety and let $f \colon X \to C$ be a flat projective morphism with $f_*\mathcal{O}_X=\mathcal{O}_C$. 
    Then the sheaves $\{R^1f_*W_n\cO_X\}_n$ are torsion-free up to uniform $p$--power torsion.
\end{thm_letter}
The proof of this torsion-freeness statement, which we believe to be of independent interest, illustrates the topological flexibility that Witt vector sheaves offer. 
We start by proving a torsion-freeness result on a well-behaved alteration $X'\to C'$. Then we descend it to $X\to C$ using a trace argument for Witt vector sheaves developed in \autoref{prop:trace_maps_snc_schemes}.
From this, we are then able to deduce \autoref{thm: main-3fold-logcanonical} by taking a dlt modification $Y\to X$ with exceptional locus $E\to C$, and applying the vanishing result of \autoref{thm: main-witt-vanishing} to $E \to C$. 

Along our way, in \autoref{s: witt-CM-etc}, we develop the basic theory of the aforementioned weakenings of Serre's conditions. We give a few equivalent definitions, prove that these conditions are open, study invariance under special types of morphisms, and provide cone (non-)examples. 
Let us mention two relevant properties for the present discussion: these conditions descend and ascend finite universal homeomorphisms (\autoref{lem: descent_witt_fp-Serre}); and, surprisingly, all weaker $S_2$ conditions are equivalent to being $S_2$ up to universal homeomorphism (\autoref{Hartogs_for_weakened_S_2}). 

As mentioned above, the importance of log canonical singularities stems also from the moduli theory of higher dimensional varieties. 
For this, we investigate the $\mathbb{F}_p$-- and Witt--CMness properties in locally stable families.
In \cite{Kollar-families-3folds-charp, Posva_pathological_MMP_Sings}, Koll\'{a}r and the third author construct in every characteristic $p>0$ an example of a stable limit of slc pairs which does not satisfy Serre's condition $S_2$. 
We show that such pathological behaviour is ruled out for our weakenings of the $S_2$-condition. 

\begin{thm_letter}[see \autoref{thm: fibres-locallystable-F_p-Witt}] \label{thm2}
    Let $C$ be a regular curve over $k$, and $f\colon X \to C$ be a locally demi-stable family. 
    Then each closed fiber $X_c$ is $S_2$ up to universal homeomorphism, and nodal in codimension one.
\end{thm_letter}

We conclude with the study of Cohen--Macaulayness in locally stable families in characteristic $p>0$. In \cite[Corollary 1.6]{Kollar-Kovacs-deformations},  the CM locus is shown to be clopen for locally stable families families with $F$-pure singularities.
Neither $\bF_p$-, Witt-, nor $\bQ_p$-CMness is an open condition in locally stable families (see \autoref{prop:Fp-CM_not_open}, \autoref{prop:Witt_CM_not_open} and \autoref{prop:Qp-CM_not_open} respectively), but one can ask whether these conditions propagate from general fibers to special ones.
We construct in \autoref{thm:non_Fp_CM_central_fiber} an example which shows that this is not the case for the $\bF_p$-CM condition, while we leave open the question for Witt--CMness (even for families of threefolds):

\begin{question}
    Let $C$ be a regular curve over a perfect field $k$ and let $f \colon X \to C$ be a locally stable family of varieties in characteristic $p>0$. 
    Assume that the general fibre of $f$ is Witt--CM.
    Are all fibres of $f$ Witt--CM?
\end{question}

So far, the only case we are able to solve is when the family arises as the relative cone of a \emph{smooth} projective family, see \autoref{smooth_case_closedness}. Already in this case, some rather deep results from crystalline cohomology theory appear.

\subsection{Outline}

We overview the organisation of the article. 
In \autoref{s: prelims}, we collect the necessary preliminary notations and results on Witt vectors, cohomology, dualizing complexes and torsion-free sheaves.
In \autoref{s: witt-CM-etc}, we introduce the weakening notions of Serre's conditions that involve the notions of Witt and $\mathbb{Q}_p$ cohomology, we establish some basic properties and study these conditions for cones. 
In \autoref{s: traces}, we study the trace formulas for Witt structure sheaves we will need to prove the necessary vanishing theorems for Witt vector cohomology.
Finally in \autoref{s: witt_results_3-folds} we prove our main results on the torsion freeness of the first direct image of Witt sheaves and we prove \autoref{thm: main-3fold-logcanonical}. 
In \autoref{s: locallystable-CM}, we then discuss the case of locally stable families where we prove \autoref{thm2} and construct a locally stable degeneration of smooth varities with non-$\mathbb{F}_p$-CM central fibre.
In \autoref{appendix: witt-cones}, we collect results on cones of Witt rings and their local cohomology.

\subsection{AI disclosure}

The authors did not use any AI model for this article.

\subsection{Acknowledgments}
JB is supported by the Postdoc.Mobility fellowship and by grant \#20021/231484 from the Swiss National Science Foundation. FB is partially supported by 2025 Sapienza research grant `Moduli spaces in positive and mixed characteristic' and is a
member of the GNSAGA group of INDAM. 
QP is supported by Ambizione grant number PZ00-2-233513 from the Swiss National Science Foundation.

\section{Preliminaries} \label{s: prelims}

\subsection{Notation}\label{ss: notation}

\begin{enumerate}
    \item Throughout this article, we fix a prime number $p>0$. Unless stated otherwise, $k$ denotes a \emph{perfect} field of characteristic $p$, and $\overline{k}$ denotes an algebraic closure of $k$.
    \item A \emph{variety} is an integral scheme which is separated and of finite type over $k$.
    \item Given an $\bF_p$-scheme $X$, its absolute Frobenius endomorphism will be denoted by $F \colon X \to X$. We say that $X$ is $F$-finite if $F$ is finite.
    \item Whenever we write ``Let $X$ be an $F$-finite scheme'', it is understood that $X$ is an $\bF_p$-scheme.
    \item Given a complex $\cC^{\bullet}$ with values in some abelian category and $i \in \Z$, we denote by $\cH^i(\cC^{\bullet})$ its $i$-th cohomology object.
    \item For a Noetherian scheme $X$ of finite Krull dimension admitting a dualizing complex $\omega_X^{\bullet}$, we will suppose it is always normalised according to the following convention (see \emph{e.g.} \cite[Section 2.1]{7authors}): $\mathcal{H}^{-i}(\omega_X^{\bullet})=0$ if $i>\dim(X)$ and $\mathcal{H}^{-\dim(X)}(\omega_X^{\bullet}) \neq 0$. If $X$ is equi-dimensional, we denote by $\omega_X=\mathcal{H}^{-\dim(X)}(\omega_X^{\bullet})$.
    \item Given a separated and finite type morphism of Noetherian schemes $f \colon X \to Y$, we denote by $f^!$ the exceptional inverse image (or upper-shriek) functor defined in \stacksproj{0A9Y}. 
    In particular, if $Y=\Spec(k)$ and $X$ is equidimensional of dimension $d$, we let $\omega_X^{\bullet}=f^!\sO_{\Spec(k)}$ and
    $\omega_X=\cH^{-d}(\omega_X^\bullet)$.
    
    \item Given an abelian category $\cA$, we denote by $\cA_{\bQ}$ the Serre quotient of $\cA$ by morphisms whose kernel and cokernel are killed by some integer $0 \neq n \in \bZ$ (see \cite[Section 3.7.1 and 3.7.2]{Chatz_Rulling_Witt_rational}). 
    The image in $\cA_{\bQ}$ of some object $A \in \cA$ is denoted by $A_{\bQ}$. 
    The key property is that multiplication by any (non--zero) integer is an isomorphism in this category.
    
    \item We say that $(X, \Delta)$ is a \emph{pair} if $X$ is normal, $\Delta$ is an effective $\mathbb{Q}$-divisor and $K_X+\Delta$ is $\mathbb{Q}$-Cartier. For the definition of singularities of pairs appearing in the MMP (as klt, dlt, log canonical, semi-log canonical) we follow \cite{kk-singbook}.
    \item Let $C$ be a regular curve over $k$. We say that a flat morphism of finite type $f\colon (X,\Delta)\to C$ with $f_*\sO_X=\sO_C$ and fibers of pure dimension, is \emph{locally demi-stable} if for every closed point $c\in C$, the couple $(X,\Delta+X_c)$ is semi-log canonical, cf.\ \cite[\S 2.1]{Benozzo_Posva}.
    \item Let $Z$ be a Noetherian scheme with irreducible components $\{Z_i\}$. We call a \emph{stratum} of $Z$ any irreducible component of some
    $$\bigcap_{i\in I}Z_i \setminus \bigcup_{j\notin I}Z_j$$
    where $I$ is a subset of indices. In particular, each stratum is a locally closed subset of $Z$.
\end{enumerate}

\subsection{Torsion-freeness up to $p$-torsion}

We introduce the following terminology for sheaves:

\begin{definition}\label{def:torsion-free}
    Let $e \geq 0$ be a natural integer. 
    We say that a sheaf of abelian groups $\cF$ on a scheme $X$ is \emph{torsion-free} (resp.\ \emph{torsion-free up to $p^e$-torsion}) if for all open subsets $V \inc U$ with $V$ dense in $U$, the restriction $\cF(U) \to \cF(V)$ is injective (resp.\ its kernel is $p^e$-torsion) (\footnote{Notice that being torsion-free up to $p^0$-torsion is the same as being torsion-free.}).

    A collection $\{\cF_n\}_{n \in I}$ of abelian sheaves on $X$ is \emph{torsion-free up to uniform $p$-power torsion} if there exists an $e\geq 0$ such that for every $n\in I$ the sheaf $\cF_n$ is torsion-free up to $p^e$-torsion.
\end{definition}

\begin{remarks}\label{rmks:def_tors-free}
\begin{enumerate}
    \item \label{rmks:def_tors-free-1} Take $X=V(xy)\subset \bA^2_{xy}$ and $U=\{x\neq 0\}$. Then $U$ is not dense in $X$ and $y$ belongs to the kernel of $\sO_X(X)\to \sO_X(U)$. In this example $\sO_X$ ought to be torsion-free: this explains the density condition of $V$ in $U$ in the above definition.

    \item \label{rmks:def_tors-free-2} In \autoref{def:torsion-free}, it is sufficient to test injectivity of restriction maps $\sF(U)\to \sF(V)$ for $U$ \emph{affine}. Indeed, suppose that the restriction map is not injective and that $U$ is not affine. Let $\{U_i\}$ be an open affine cover of $U$, and let $0\neq f\in \sF(U)$ be an element such that $f|_V=0$. By the separation property of the sheaf $\sF$, there exists an $U_i$ with $f|_{U_i}\neq 0$. By the density property $V\cap U_i$ is still dense in $U_i$, and we get a non-zero element in the kernel of $\sF(U_i)\to \sF(U_i\cap V)$.

    \item \label{rmks:def_tors-free-3} Here is an equivalent formulation of \autoref{def:torsion-free}: $\sF$ is torsion-free on $X$ if and only if, for every closed $Z\subset X$ that contains no generic point of $X$, we have $\cH^0_Z(\sF)=0$. (Here $\cH_Z^\bullet$ denotes the local cohomology functors with support in $Z$.)
\end{enumerate}
\end{remarks}

The proofs of the following lemmas are straightforward, and we will implicitly use them throughout the paper.

\begin{lemma}\label{lemma:torsion_and_exact_sequences}
Let $0\to \sF'\to \sF\to \sF''$ be a short exact sequence of sheaves of abelian groups on a scheme.
    \begin{enumerate}
        \item If $\sF$ is torsion-free up to $p^e$-torsion, then so is $\sF'$.
        \item Assume that $\sF'$ and $\sF''$ are torsion-free up to $p^{f}$--torsion and $p^{g}$-torsion respectively. Then $\sF$ is torsion-free up to $p^{f+g}$-torsion.
    \end{enumerate}
\end{lemma}

\begin{lemma}\label{lemma:map_to_torsion-free}
Let $\alpha\colon \sF\to \sG$ be a homomorphism of abelian sheaves on a scheme. Assume that $\sG$ is torsion-free. If $s\in \ker(\sF(U)\to \sF(V))$ for non-empty open subsets $V\subset U$ with $V$ dense in $U$, then $s\in \ker(\alpha_U)$.
\end{lemma}

\begin{lemma}\label{lemma:push_of_tf_is_tf}
Let $f\colon X\to Y$ be a surjective morphism of schemes, and $\sF$ be an abelian torsion-free sheaf on $X$ (respectively $\{\sF_n\}$ be a collection of abelian sheaf on $X$ that is torsion-free up to uniform $p$-power torsion). Then $f_*\sF$ is torsion-free (respectively $\{f_*\sF_n\}$ is torsion-free up to uniform $p$-power torsion).
\end{lemma}

While \autoref{def:torsion-free} applies to any sheaf of abelian groups, we shall only use it for sheaves of the form $W_n\sO_X$ and $W\sO_{X}$, (higher) push-forwards of these, and kernels and cokernels of maps of such sheaves. As the following result shows, in this case our definition of torsion-freeness agrees with the usual ones for modules over rings.


\begin{lemma}\label{lemma:equiv_def_torsion_freeness}
Let $X$ be an Noetherian scheme, and $\sN$ a quasi-coherent sheaf on $X$. 
    \begin{enumerate}
        \item If $\sN$ is coherent with full support, then it is torsion-free in the sense of \autoref{def:torsion-free} if and only if it is $S_1$.
        \item If $X$ is $S_1$, then $\sN$ is torsion-free if and only if for every \emph{affine} open subset $U\subset X$, if $0\neq r\in \sN(U)$ and $x\in \sO_X(U)$ is a non-zero-divisor, then $xr\neq 0$.
    \end{enumerate}
\end{lemma}
\begin{proof}
If $\sN$ is coherent with full support, then it follows from \cite[5.10.2]{EGA_IV.2} that $\sN$ is $S_1$ if and only if $\cH^0_Z(\sN)=0$ for every closed $Z\subset X$ that contains no generic point of $X$ (see also \cite[5.10.14]{EGA_IV.2}). By \autoref{rmks:def_tors-free}\autoref{rmks:def_tors-free-3}, this is equivalent to torsion-freeness. This proves the first assertion.

Now assume that $X$ is $S_1$, that $\sN$ is quasi-coherent, and that there exists an affine open subset $U$ and $0\neq r\in \sN(U)$ and $x\in \sO_X(U)$ a non-zero-divisor such that $xr=0$. The open subset $D_U(x)\subset U$ is dense in $U$ (indeed, $U$ has no embedded points \stacksproj{0346} and $x$ does not belong to any minimal prime), and $r$ belongs to the kernel of $\sN(U)\to \sN(D_U(x))$.

Conversely, suppose that some restriction map $\sN(U)\to \sN(V)$ is not injective, where $V$ is dense in $U$. We may assume that $U$ is affine, as observed in \autoref{rmks:def_tors-free}\autoref{rmks:def_tors-free-2}. Say $U=\Spec(A)$ and $\sN=\widetilde{N}$ for an $A$-module $N$. Let $\xi$ be a generic point of $X$ contained in $V$. Since $X$ is $S_1$ we have $\sO_{X,\xi}=Q(A)$ where $Q(A)$ is the localization of $A$ at the set of non-zero-divisors (use \stacksprojs{0346}{0EMF}). The map
        $$N=\sN(U)\longrightarrow \sN\otimes \sO_{X,\xi}=N\otimes Q(A)$$
factors through $\sN(V)$, and therefore is not injective. This means that there exists $x\in A$ and a non-zero-divisor and $0\neq n\in N$ such that $xn=0$.
\end{proof}

For latter use, let us also record the following lemma:

\begin{lemma}\label{lemma:torsion_and_Matlis_dual}
Let $(R,\fm)$ be a Noetherian local ring, let $E$ be an injective hull of $R/\fm$, and let $M$ be a finitely generated $R$-module.
    \begin{enumerate}
        \item $M$ is $p^e$-torsion if and only if its completion $\widehat{M}$ is $p^e$-torsion.
        \item $\Hom_R(M,E)$ is $p^e$-torsion if and only if $M$ is $p^e$-torsion.
    \end{enumerate}
Assume in addition that $M$ is a Frobenius module, so that $\Hom_R(M,E)$ has the dual structure of Cartier module (see \cite[Construction 4.1.1]{Baudin_Duality_Cartier_F_p_sheaves}). Then:
    \begin{enumerate}\setcounter{enumi}{2}
        \item $M$ is a nilpotent Frobenius module if and only if $\widehat{M}$ is a nilpotent Frobenius module.
        \item $M$ is a nilpotent Frobenius module if and only if $\Hom_R(M,E)$ is a nilpotent Cartier module.
    \end{enumerate}
\end{lemma}
\begin{proof}
Recall that the canonical morphism $M\to \widehat{M}$ is injective (hence the \emph{if}) and that $\widehat{M}\cong \varprojlim M/\fm^n M$ (hence the \emph{only if}). This proves $(a)$.
Applying $\Hom(-,E)$ sends $p^e$-torsion modules to $p^e$-torsion modules. This proves the \emph{if} direction of $(b)$. If $\Hom_R(M,E)$ is $p^e$-torsion then so is $\Hom_{\widehat{R}}(\Hom_R(M,E))$, which is isomorphic to $\widehat{M}$ by Matlis duality; applying point $(a)$ yields that $M$ is $p^e$-torsion, so we get the other implication of $(b)$.
The last two statements are proved during the proof of \cite[Proposition 4.4.5]{Baudin_Duality_Cartier_F_p_sheaves}.
\end{proof}

\subsection{Witt vectors and cohomology}\label{section:Witt_vectors}

We recall some basic facts about Witt vectors (see \cite[\S 1]{Illusie_Complexe_de_dR_et_coh_cristalline} for details). 
Given an $\bF_p$-algebra $A$ and $n \geq 1$, we denote by $W_nA$ the $n$--truncated $p$--typical Witt vectors on $A$. 
We consider the following standard operators on Witt vectors:
\begin{itemize}
    \item the restriction operator $R \colon W_{n + 1}A \to W_nA$, which is a ring homomorphism;
    \item the Frobenius ring homomorphism $F \colon W_nA \to W_nA$, where we use the same letter to denote the $W_nA$-module homomorphism $F \colon W_nA \to F_*W_nA$;
    \item the Verschiebung operator $V \colon F_*W_nA \to W_{n + 1}A$, which is a $W_{n+1}A$-module homomorphism.
\end{itemize}
These operators satisfy the relations
$RFV=FVR=p$.

Given an $\bF_p$-scheme $X$, we denote by $W_n\cO_X$ the sheaf of rings on $X$ whose value on \emph{every} open $U \inc X$ is $W_n\cO_X(U)$. This defines the scheme $W_nX=(|X|,W_n\sO_X)$. We have a closed inclusion $X\hookrightarrow W_nX$ which is a universal homeomorphism.
If $f \colon X \to Y$ is a morphism, there is an induced morphism $W_nX \to W_nY$ which we still denote by $f$. 
If $X$ is Noetherian separated of finite type over $k$, then $W_nX$ is Noetherian separated and of finite type over $W_n(\Spec k)$. 

For every $n,m\geq 1$ we have a short exact sequence in the category of $W_{n+m}\cO_X$-modules:
        \begin{equation}\label{eqn:F_V_exact_sequence}
            \begin{tikzcd}
                0\arrow[r] & 
                F^m_*W_{n}\sO_X \arrow[r, "V^m"] &
                W_{n+m}\sO_X \arrow[r, "R^n"] &
                W_m\sO_X \arrow[r] & 0.
            \end{tikzcd}
        \end{equation}
We will use the following observation several times: for any open $U\subset X$, the induced sequence 
        $$\begin{tikzcd}
                0\arrow[r] & 
                F^m_*W_{n}\sO_X(U) \arrow[r, "V^m"] &
                W_{n+m}\sO_X(U) \arrow[r, "R^n"] &
                W_m\sO_X(U) \arrow[r] & 0
            \end{tikzcd}$$
is exact.

\begin{lemma}\label{lemma:Sn_preserved_by_Witt}
Let $X$ be a Noetherian $\bF_p$-scheme with the $S_i$-property. Then $W_nX$ has the $S_i$-property for every $n\geq 1$.
\end{lemma}
\begin{proof}
Let $x\in W_nX$ be an arbitrary point. Since $W_nX$ is homeomorphic to $X$, we think of $x$ as a point of $|X|$. Moreover
        $$\dim \sO_{X,x}=\dim \sO_{W_nX,x}=d.$$
We have to show that the local cohomology groups $H^j_x(\sO_{W_nX,x})=0$ for $j<\min\{i,d\}$. The long exact sequence of local cohomology supported at $x$ associated with the sequence \autoref{eqn:F_V_exact_sequence}, with $m=1$,
shows that $H^j_x(W_{n+1}\sO_{X,x})$ vanishes if both $H_x^j(\sO_{X,x})$ and $H_x^j(F_*W_n\sO_{X,x})=F_*H^j_x(W_n\sO_{X,x})$ vanish. So the result follows by induction on $n$.
\end{proof}

We recall the definition of Witt--dualising complex and refer to \cite[Section 2.2]{Bau25} for more details.

\begin{definition} \label{def: witt-dualising}
If $f\colon X \to \Spec(k)$ is a separated morphism of finite type, we set $W_n\omega_X^{\bullet} \coloneqq f^!\cO_{W_n(\Spec k)}$: this is a dualizing complex on $W_nX$ \stacksproj{0AA3}. 
We denote the associated Grothendieck duality
functor by $\mathbb{D} \coloneqq \cR\mathcal{H}om_{W_n \mathcal{O}_X} (-, W_n\omega^{\bullet}_X)$. If $X$ is equidimensional of dimension $d$, we set $W_n\omega_X \coloneqq \cH^{-d}(W_n\omega_X^\bullet)$.  
\end{definition}

The dualizing complex $W_n \omega_X^\bullet$ is endowed with a  \emph{Cartier operator} $C \colon F_*W_n \omega_X^\bullet \to W_n \omega_X^\bullet$, which is the Grothendieck dual of the Frobenius $W_n\sO_X\to F_*W_n\sO_X$ \cite[Section 2.2]{Bau25}
Note that $C$ induces a Cartier module structure on every cohomology sheaf $\cH^i(W_n\omega_X^\bullet)$, in the following sense:

\begin{definition} \label{def: perfection_Wn}
\begin{enumerate}
    \item A $W_n$-Cartier module on a Noetherian and $F$-finite scheme $Y$ is a pair $(\cM, \kappa)$ consisting of a coherent $W_n\cO_Y$-module $\cM$, together with a morphism $\kappa \colon F_*\cM \to \cM$. A morphism of $W_n$-Cartier modules $(\cM_1, \kappa_1) \to (\cM_2, \kappa_2)$ is a morphism $\cM_1 \to \cM_2$ commuting with $\kappa_1$ and $\kappa_2$. For more on this topic, we invite the reader to look at \cite{Blickle_Bockle_Cartier_crystals, Baudin_Duality_Cartier_F_p_sheaves, Baudin_Rulling_Riemann_Hilber_Cartier_modules}; in this paper, we will barely need anything apart from their definition.
    
    \item A $W_n$-Cartier module $(\cM, \kappa)$ is nilpotent if $\kappa^e = 0$ for some $e > 0$. 
    
    \item Given a $W_n$-Cartier module $(\cM, \kappa)$, we set 

        \[ \cM^{\perf} \coloneqq \varprojlim
    \left( \cM \overset{\kappa}{\longleftarrow}
    F_*\cM \overset{F_*\kappa}{\longleftarrow}
    F^2_*\cM \longleftarrow \dots
    \right). \] 
\end{enumerate}
\end{definition}

Perfection detects nilpotence in the following way:
\begin{lemma}[{\cite[Lemma 13.1]{Gab04}}]\label{lemma:vanishing_cohom_of_perf}
    Let $\cM$ be a $W_n$-Cartier module. Then $\cM$ is nilpotent if and only if $\cM^{\perf} = 0$.
\end{lemma}
\begin{proof}
    This is \cite[Lemma 4.4.2.(c)]{Baudin_Duality_W_n_Z/pn} (which is a direct consequence of the fact that the descending sequence $\im(\kappa^e \colon F^e_*\cM \to \cM)$ stabilizes, see \cite[Lemma 4.4.2.(a)]{Baudin_Duality_W_n_Z/pn} and its origin \cite[Lemma 13.1]{Gab04}).
\end{proof}

Next, we quickly recall some facts about Witt vector cohomology. We define the sheaf of rings $W\cO_X= \varprojlim_{n} W_n\cO_X$ on $X$: it inherits the operators $F$ and $V$, which satisfy $FV=VF=p$.
It holds that
$H^i(X,W\sO_X)=\varprojlim H^i(X,W_n\sO_X)$ where the limit is taken over the restriction maps \cite[II.2.1]{Illusie_Complexe_de_dR_et_coh_cristalline}. 
We refer to \cite[\S 3.1]{Patakfalvi_Zdanowicz_Ordinary_varieties_with_trivial_canonical_bundle_are_not_uniruled} for the definition of $H^i(X,W\sO_{X,\bQ})$.

\begin{lemma}\label{lemma:p_tors_in_proj_lim}
Assume that $X$ is proper over $k$, and let $i\geq 1$. 
Then $H^i(X,W\sO_{X,\bQ})=0$ if and only if 
$\{H^i(X,W_n\sO_X)\}_n$ is of uniform $p$-power torsion.
\end{lemma}
\begin{proof}
In general, $H^i(X,W\sO_{X,\bQ})=0$ if and only if some $p^e$ annihilates $H^i(X,W\sO_X)$, cf.\ the paragraph just before \cite[Definition 3.2]{Patakfalvi_Zdanowicz_Ordinary_varieties_with_trivial_canonical_bundle_are_not_uniruled}. Then the \emph{if} direction becomes clear.
Conversely, assume that $p^e\cdot H^i(X,W\sO_X)=0$. For every $m\geq 1$ we have the exact sequence
    $$0\to F_*^mW\sO_X\overset{V^m}{\longrightarrow}
    W\sO_X \to W_m\sO_X\to 0$$
induced by taking the inverse limit along $n$ of the sequences \autoref{eqn:F_V_exact_sequence}. We obtain the exact
        $$H^i(X,W\sO_X)\to H^i(X,W_m\sO_X)\to 
        H^{i+1}(X,W\sO_X)[V^m].$$
We have $FV=p$ on the cohomology groups of $W\sO_X$, so $H^{i+1}(X,W\sO_X)[V^m]$ is contained in $H^{i+1}(X,W\sO_X)[p^\infty]$. By a result of Bloch, the latter $W(k)$-module is in fact annihilated by some $p^{e_{i+1}}$: see \cite[Lemma 3.2.8]{Bau25}, \cite[Proposition 2.10]{BBE} or \cite[II.2.12]{Illusie_Complexe_de_dR_et_coh_cristalline}. So $H^i(X,W_m\sO_X)$ is $p^{e+e_{i+1}}$-torsion. As this does not depend on $m$, we are done.
\end{proof}

There is a similar description of vanishing of $\bQ_p$-cohomology, which we explain in the next lemma.
For the definition of $H^i_\text{\'{e}t}(X,\mathbb{Q}_p)$, we refer to \cite[\S 3.3]{Patakfalvi_Zdanowicz_Ordinary_varieties_with_trivial_canonical_bundle_are_not_uniruled}.

\begin{lemma}\label{lemma:Qp_cohom_via_Witt_cohom}
Assume that $X$ is proper over $k$, and let $i\geq 1$. Then 
$H^i_\text{\'{e}t}(X_{\overline{k}},\mathbb{Q}_p)=0$  if and only if there exists $e\geq 1$ such that $p^e$ annihilates every $H^i(X,W_n\sO_X)$ up to Frobenius nilpotence.
\end{lemma}
\begin{proof}
In general, $H^j_\text{ét}(X_{\overline{k}},\mathbb{Q}_p)=0$ if and only if a fixed power of $p$ annilihates every group $H^j_\text{ét}(X_{\overline{k}},(\bZ/p^n)_X)$: this follows from \cite[Definition 3.14]{Patakfalvi_Zdanowicz_Ordinary_varieties_with_trivial_canonical_bundle_are_not_uniruled} and the discussion in \emph{op.cit.}, \S 3.1, taking in account that multiplication by non-zero prime-to-$p$ integers are automorphisms on $\bZ_p$-sheaves.

We relate $\mathbb{Z}/p^n$-cohomology to $W_n\sO$-cohomology using the Artin--Schreier--Witt sequences
        $$0\to (\mathbb{Z}/p^n)_X\to W_n\sO_X 
        \overset{1-F}{\longrightarrow} 
        W_n\sO_X \to 0$$
which are exact in the \'{e}tale topology. Write $H^i_n \coloneqq H^i(X,W_n\sO_X)$. Then $H^i_n\otimes_{W_nk} W_n\bar{k}=H^i(X_{\bar{k}},W_n\sO_{X_{\bar{k}}})$ compatibly with the Frobenius action: indeed, this holds in the case $n=1$, and so for all $n\geq 1$ by induction using the sequences \autoref{eqn:F_V_exact_sequence}. Thus, we may assume that $k$ is algebraically closed.
Then using \autoref{lemma:p_linear_endom_over_Wn} below, we see that the long exact sequence of cohomology splits into short exact sequences of abelian groups
        $$0\to H^i_\text{ét}(X_,(\mathbb{Z}/p^n)_X)
        \to H^i_n \overset{1-F}{\longrightarrow} H^i_n
        \to 0$$
for every $n\geq 1$ and $i\geq 0$.

Assume first that $H^j_\text{ét}(X,(\bZ/p^n)_X)$ is $p^f$-torsion for every $n\geq 1$. The exact sequence above identifies it with the set of fixed points of the endomorphism $F$ of $H^j_n$: so the sub-$W_n(k)$-module $H^j_{n,\mathrm{ss}}$ generated by these fixed points inside $H^j_n$ is also $p^f$-torsion. The Frobenius action on the quotient $H^j_n/H^j_{n,\mathrm{ss}}$ is nilpotent by \autoref{lemma:p_linear_endom_over_Wn}. Thus, $H^j_n$ is $p^f$-torsion up to Frobenius nilpotence.

Conversely, assume that the cokernel $C^j_n$ of
$H^j_n[p^e]\hookrightarrow H^j_n$ is a nilpotent Frobenius module for every $n\geq 1$. Consider the commutative diagram
    $$\begin{tikzcd}
    0\arrow[r] & H^j_n[p^e] \arrow[r] \arrow[d, "1-F"] 
    & H^j_n \arrow[r] \arrow[d, "1-F"] 
    & C^j_n \arrow[r] \arrow[d, "1-F"] & 0 \\
    0 \arrow[r] & H^j_n[p^e] \arrow[r] & H^j_n \arrow[r] & C^j_n \arrow[r] & 0.
    \end{tikzcd}$$
As $F$ on $C_n^j$ is nilpotent, the formal series $\sum_{r\geq 1}F^r$ is a well-defined operator on $C^j_n$, and an inverse to $1-F$. So the rightmost vertical arrow is an isomorphism. By the snake lemma it follows that the kernel of $(1-F)|_{H^j_n}$ is isomorphic to the kernel of $(1-F)|_{H^j_n[p^e]}$, and so it is $p^e$-torsion.
As $H^{j}_\text{ét}(X,(\bZ/p^n)_X)$ is isomorphic to $\ker (1-F)|_{H^{j}_n}$,
we deduce that it is $p^{e}$-torsion for every $n\geq 1$.
\end{proof}

\begin{lemma}[{cf.\ \cite[Lemme 6]{Serre_Mexico_paper}}]\label{lemma:p_linear_endom_over_Wn}
Assume that $k$ is algebraically closed. Let $M$ be a finitely generated $W_n(k)$-module, and let $\varphi\colon M\to M$ be a $F$-linear module map, where $F$ is the Frobenius of $W_n(k)$.
Then:
	\begin{enumerate}
		\item The additive map $1-\varphi\colon M\to M$ is surjective.
        \item If $M_\mathrm{ss}$ is the $W_n(k)$-submodule generated by the fixed points of $\varphi$, then the induced $F$-linear endomorphism of $M/M_\mathrm{ss}$ is nilpotent. 
	\end{enumerate}
\end{lemma}
\begin{proof}
For $m\in M$ we have $\varphi(pm)=F(p)\varphi(m)=p\varphi(m)$, so $\varphi$ descends to a $F$-linear endomorphism $\overline{\varphi}$ of the $k$-vector space $\overline{M}=M/pM$. 
By \cite[Exposé XXII, \S 1]{SGA7_II}, there is a decomposition
        $$\overline{M}=\overline{M}_\mathrm{ss}\oplus \overline{M}_\mathrm{nil}$$
where $\overline{M}_\mathrm{ss}$ is generated by the fixed points of $\overline{\varphi}$, and $\overline{\varphi}$ is nilpotent on $\overline{M}_\mathrm{nil}$; moreover, $1-\overline{\varphi}$ is surjective onto $\overline{M}$.

Let $\overline{x}\in \overline{M}$ be a fixed point of $\overline{\varphi}$.
Let $x_1\in M$ be any lift: then $\varphi(x_1)-x_1=py_1$ for some $y_1\in M$. Since $1-\bar{\varphi}$ is surjective, there are $x_2,y_2\in M$ such that $y_1=-\varphi(x_2)+x_2+py_2$, and so $\varphi(x_1+px_2)-(x_1+px_2)=p^2y_2$. Since $p^nM=0$, continuing in this way we eventually find a fixed point of $\varphi$ reducing to $\overline{x}$ modulo $p$. This proves that $M_\mathrm{ss}$ reduces to $\overline{M}_\mathrm{ss}$ modulo $p$. 

Let $N=M/M_\mathrm{ss}$: then $N/pN=\overline{M}_\mathrm{nil}$ by the previous paragraph. Let $\psi$ be the induced $F$-linear map of $N$, and $\overline{\psi}$ be its reduction modulo $p$. Since $N$ is finitely generated, we have $(\overline{\psi})^m=0$ for some $m\gg 0$. So $\psi^m(N)\subseteq pN$, and it follows that $\psi^{nm}=0$. 

It remains to show that $1-\varphi$ is surjective. Since $1-\varphi$ restricts to the $W_{n-1}(k)$-module $pM$ and descends to $\overline{M}$, we conclude using the snake lemma, surjectivity of $1-\overline{\varphi}$ and induction on $n$.
\end{proof}


We recall also the definition of $W\cO$--rational and $\bQ_p$--rational singularities from \cite{Chatz_Rulling_Witt_rational} and \cite{Patakfalvi_Zdanowicz_Ordinary_varieties_with_trivial_canonical_bundle_are_not_uniruled}. For the notion of $\bQ_p$-étale sheaves that we will use, we refer the reader to \cite{Patakfalvi_Zdanowicz_Ordinary_varieties_with_trivial_canonical_bundle_are_not_uniruled}. For the notion of quasi--resolution, we refer the reader to \cite[Definition 4.3.1]{Chatz_Rulling_Witt_rational}. They exist in every dimension by the work of de Jong \cite{deJong_smoothness, dJ97}.
Since we will mostly work with varieties of dimension at most 3, we know that resolutions of singularities exist, so we will not have to work with quasi--resolutions.

\begin{definition} \label{def: wo-rational}
    Let $X$ be a variety. Then we say that $X$ has $W\cO$--\emph{rational} (resp.\ $\bQ_p$--\emph{rational}) \emph{singularities} if for all quasi--resolutions $\pi \colon Y \to X$, we have that $\pi_*W\cO_{Y, \bQ} = W\cO_{X, \bQ}$ (resp.\ $\pi_*\bQ_{p, Y} = \bQ_{p, X}$) and for all $i > 0$, $R^i\pi_*W\cO_{Y, \bQ} = 0$ (resp.\ $R^i\pi_*\bQ_{p, Y} = 0$).
\end{definition}

\begin{remark} \label{rem:wittrational}
    \begin{enumerate}
        \item By \cite[Theorem 4.3.3]{Chatz_Rulling_Witt_rational}, it is enough to check the conditions of \autoref{def: wo-rational} for one quasi--resolution (e.g.\ a resolution if one exists).
        \item The $W\cO$-rational condition above is equivalent to requiring that the natural maps $W_n\cO_X \to \pi_*W_n\cO_Y$ are isomorphisms up to uniform $p$-power torsion, and that for all $i > 0$, the sheaves $R^i\pi_*W_n\cO_Y$ vanish up to uniform $p$-power torsion (see \cite[Proposition 3.10]{Patakfalvi_Zdanowicz_Ordinary_varieties_with_trivial_canonical_bundle_are_not_uniruled}). 
        \item Similarly, the $\bQ_p$-rational condition is equivalent to requiring that the natural maps $W_n\cO_X \to \pi_*W_n\cO_Y$ are isomorphism up to Frobenius nilpotence and uniform $p$-power torsion, and that for all $i > 0$, the sheaves $R^i\pi_*W_n\cO_Y$ vanish up to Frobenius nilpotence and to uniform $p$-power torsion (see e.g.\ the beginning of the $\bQ_p$-part of the proof of \cite[Theorem 5.1.4]{Bau25}).
    \end{enumerate}
\end{remark}

\section{Witt-, $\bF_p$-, and $\bQ_p$-analogues of Serre's condition for singularities} \label{s: witt-CM-etc}

In this section, we consider weakenings of Serre's conditions $(S_i)$ for singularities in characteristic $p$ defined using Witt vectors and Frobenius action on local cohomology, and we study their basic properties.

\subsection{Definitions and reformulations}
We define three weakenings of Serre's conditions on the depth, following \cite{BBK} and \cite{Bau25}.

\begin{definition}\label{def:variant_Serre_cond}
Let $X$ be a Noetherian and $F$-finite scheme.
    
    \begin{enumerate}
        \item We say that $X$ is $\bF_p$--$S_i$ (or $S_i$ \emph{up to nilpotence}, cf.\ \cite{BBK}) if for all $x\in X$, the action of the Frobenius on 
        $H^j_x(\sO_{X,x})$ is nilpotent for $j<\min\{i,\dim(\sO_{X,x})\}$.
        
        \item We say that $X$ is \emph{Witt--}$S_i$ if there exists an $e \geq 1$ such that for all $x\in X$ and all $n \geq 1$, the group
        $H^j_{x}(W_n\sO_{X,x})$ is $p^e$-torsion when $j<\min\{i,\dim(\sO_{X,x})\}$.
        
        \item We say that $X$ is  $\mathbb{Q}_p$-$S_i$ if there exists an $e \geq 1$ such that for all $x\in X$ and every $n\geq 1$, the group
        $H^j_{x}(W_n\sO_{X,x})$ is $p^e$-torsion up to Frobenius nilpotence when $j<\min\{i,\dim(W_n\sO_{X,x})\}$.
        \end{enumerate}

    We say that $X$ is $\bF_p$--Cohen--Macaulay (resp. Witt--Cohen--Macaulay, $\bQ_p$--Cohen--Macaulay) if it is $\bF_p$--$S_i$ (resp. Witt--$S_i$, $\bQ_p$--$S_i$) for all $i \geq 0$.
\end{definition}

Let us also introduce a ``pointwise" version of these notions:

\begin{definition}
Let $X$ be a Noetherian $F$-finite scheme, $x\in X$ be a schematic point, and $i\geq 0$. We say that \emph{$\bF_p$--$S_i$ at $x$} (resp.\ \emph{Witt--$S_i$} at $x$, \emph{$\bQ_p$--$S_i$ at $x$}) if the scheme $\Spec(\sO_{X,x})$ is $\bF_p$--$S_i$ (resp.\ Witt--$S_i$, $\bQ_p$--$S_i$).
\end{definition}

\begin{remark}
Given $x\in X$, the condition that $H^j_{x}(\sO_{X,x})$ is Frobenius-nilpotent for all $j<\min\{i,\dim(\sO_{X,x})\}$ is not equivalent to say that $X$ is $\bF_p$--$S_i$ at $x$. 
This subtlety already appears for the usual Serre's conditions: see \cite[5.7.2-3]{EGA_IV.2}. Similar remarks apply to the Witt--$S_i$ and $\bQ_p$--$S_i$ conditions. However, it follows from \autoref{prop:weak_Serre_cond_local_cohom} that these subtleties do not exist for the Cohen--Macaulay version of these conditions.
\end{remark}

There are several natural questions arising from these definitions, which we will discuss in this section:

\begin{enumerate}
    \item How do these definitions compare with each other, and with the usual $S_i$ condition? (See \autoref{lem: implication_various_S_i} and \autoref{rmk:implications_are_strict}.)
    \item What are examples and non-examples of these notions? (See \autoref{rmk:implications_are_strict}, \autoref{section:examples}.)
    \item Is the $\bF_p$--$S_i$ (resp. $\bQ_p$--$S_i$, Witt--$S_i$) locus open? (Yes: see \autoref{prop:weak_Serre_condition_open}.)
    \item Are there adjunction and inversion of adjunction statements? (See \autoref{lem: CM-adjunction}, \autoref{rem_inversion_adjunction}.)
    \item The usual $S_2$ condition can be rephrased as the Hartogs property (namely, we can extend functions from an open subset whose complement has codimension at least two). Is there a similar geometric interpretation of the $\bF_p$--$S_2$, Witt--$S_2$ and $\bQ_p$--$S_2$ conditions? (Yes: see \autoref{Hartogs_for_weakened_S_2})
    \item Are these notions invariant under étale, or more generally smooth morphisms? (See \autoref{lem:etale_descent}, \autoref{lem:descent_and_ascent}.)
\end{enumerate}

\begin{lemma} \label{lem: implication_various_S_i}
    For $X$ Noetherian and $F$-finite, we have the following implications:
    $$\begin{tikzcd}
    & X\text{ is Witt-}S_i \arrow[Rightarrow, dr] \\
    X\text{ is }S_i \arrow[Rightarrow, ur] \arrow[Rightarrow, dr] && X\text{ is }\bQ_p\text{-}S_i \\
    & X\text{ is }\bF_p\text{-}S_i \arrow[Rightarrow, ur]
    \end{tikzcd}$$
\end{lemma}

\begin{proof}
  This follows immediately from the definitions.
\end{proof}

\begin{remark}\label{rmk:implications_are_strict}
    We will see in \autoref{Hartogs_for_weakened_S_2} that the $\bF_p$--, Witt-- and $\bQ_p$--$S_2$ conditions are equivalent.
    In all other cases, the implications of \autoref{lem: implication_various_S_i} are strict: 
    \begin{enumerate}
        \item Let $v\colon Z=\Spec k[\varepsilon]/(\varepsilon^2)\to \bA^2$ be a non-zero tangent direction at the origin, and let $X$ be the pushout of $\Spec(k)\leftarrow Z\rightarrow \bA^2$. Then $X$ is a scheme \cite[Théorème 5.4]{Ferrand_Conductor_descente_pincement}, the natural morphism $\bA^2\to X$ is the normalization, a finite universal homeomorphism and an isomorphism in codimension one. In particular, $X$ is not $S_2$ while it satisfies the three other variants thanks to \autoref{Hartogs_for_weakened_S_2}.
        
        \item If $X$ is Cohen--Macaulay and $f \colon X \to Y$ is a finite universal homeomorphism (e.g.\ a quotient by a $1$-foliation with $X$ normal), then $Y$ is automatically $\bF_p$--CM, Witt--CM and $\bQ_p$-CM. However, $Y$ is usually not Cohen--Macaulay, see \cite[Lemma 2.5.4]{Posva_Sing_of_qt_by_1_foliations}.
        \item The cone over a supersingular abelian surface $A$ is $\mathbb{F}_p$--CM but not Witt--CM (see \autoref{example:cone_over_abelian_var}).
        \item A $\mathbb{Z}/p\mathbb{Z}$-quotient singularity is Witt--CM (and thus $\mathbb{Q}_p$--CM) by \cite[Lemma 5.6]{Bau25}, but it is not necessarily $\mathbb{F}_p$--CM starting from dimension three by \cite[Lemma 5.1]{BBK}.
    \end{enumerate}  
\end{remark}

\begin{remark}
    By \cite[Theorem 5.1.4]{Bau25}, a variety with $\bQ_p$-rational singularities (resp.\ with W$\cO$-rational singularities and of dimension at most three) is $\bQ_p$--CM (resp.\ Witt--CM). 
\end{remark}

It will be useful to have equivalent formulations of the Witt-, $\bQ_p$- or $\bF_p$-version of Serre's conditions in terms of dualizing complexes. To motivate them, let us recall the formulation of the classical Serre's conditions in such terms. Recall that for a Noetherian $F$-finite scheme $X$, there exists a dualizing complex $\omega_X^{\bullet}$  by \cite[Theorem 1.0.1]{bhatt_ffiniteschemesdualizingcomplex} (see also the earlier work \cite[Remark 13.6]{Gab04} in the affine case). The induced duality functor will be denoted $\bD \coloneqq \cR\HHom(-, \omega_X^{\bullet})$.

\begin{notation}
    We remind the reader that, throughout the paper, our dualizing complexes are normalized as explained in \autoref{ss: notation}. Also, given a dualizing complex $\omega_X^{\bullet}$ and $x \in X$, we denote its stalk at $x$ by $\omega_{X, x}^{\bullet}$. Note that by catenarity $\omega^{\bullet}_{X, x}[-d(x)]$ is normalized on $\cO_{X, x}$.
\end{notation}

We also use the following notation: given a Noetherian $F$-finite scheme $X$ and $x\in X$, we define the function 
    $$d \colon |X| \to \mathbb{N} \text{ defined as } d(x) \coloneqq \dim(\overline{\{x\}})$$ 
A result of Kunz \cite{Kunz76} shows that $X$ has finite Krull dimension and is excellent (and thus catenary) and therefore $$d(x)=\max\{\:\dim(Z) \: | \: x \in Z \inc X \mbox{ irreducible component }\} - \dim(\cO_{X, x}).$$

\begin{lemma}\label{lemma:equiv_def_Serre_cond}
    Let $X$ be a connected, Noetherian and $F$-finite scheme with a dualizing complex $\omega_X^{\bullet}$, and let $i \geq 2$. The following conditions are equivalent:
    \begin{enumerate}
        \item $X$ satisfies Serre's condition $S_i$, that is: for all $x\in X$ we have
                $$\depth(\sO_{X,x})\geq \min \{i,\dim \sO_{X,x}\}.$$
        
        \item for all $x \in X$, we have 
        $$\cH^j(\omega_{X, x}^{\bullet}) = 0 
        \quad \forall \ j > -d(x) - \min\{i, \dim(\cO_{X, x})\}.$$
        
        \item for all $j > -\dim(X)$, we have \[ \dim(\Supp(\cH^j(\omega_X^{\bullet}))) \leq -j - i. \]
        
        \item for all $x \in X$, there exists $j<i$, we have \[ \cH^j(\bD(\tau_{> -\dim(X)}(\omega_X^{\bullet})) = 0.\]
    \end{enumerate}
\end{lemma}
\begin{remark}\label{remark_equidimensionality}
    As we will see in the proof, the only moment when the condition $i \geq 2$ was used was to ensure equidimensionality of $X$, assuming the $S_2$ property and connectedness of $X$ \cite[0FIW]{stacks-project}.
    This is in fact important: if $X$ is the union of a plane and a line meeting at a point is $S_1$, but $\dim(\Supp(\cH^{-1}(\omega_X^{\bullet}))) = 1$, so condition $(c)$ is not satisfied. Nonetheless, we always have the implications
    $(c) \iff (d) \implies (a) \iff (b)$. One could rightfully argue that a more natural way to phrase condition (c) would be to say that for any $x \in X$, there is an open neighbourhood $U \ni x$ such that for all $j > -\dim(U)$, we have $\dim(\Supp(\cH^j(\omega_X^{\bullet}|_U))) \leq -j - i$ (and similarly for $(d)$) and in this case, we would neither need to ask for connectedness, nor for $i \geq 2$. Nevertheless, we found this formulation more cumbersome, especially since it only really matters for $i = 1$.
\end{remark}
\begin{proof}
    By local duality \stacksproj{0AAK}, the completed local stalk 
    $\cH^j(\omega_X^\bullet)\otimes \widehat{\sO}_{X,x}$
    is the Matlis dual of the local cohomology group $H^{-d(x)-j}_x(\sO_{X,x})$. Moreover, $\depth(\sO_{X,x})$ is the smallest integer $\delta\geq 0$ such that $H^\delta_x(\sO_{X,x})\neq 0$ \cite[Theorem 9.1]{24_hours_local_cohomology}. This proves the equivalence of the first two conditions.
    

    Note also that as a consequence of \stacksproj{0A7U} and a standard hypercohomology spectral sequence argument, conditions (c) and (d) are equivalent. We are therefore left to study the equivalence between (b) and (c). First, assume that (c) holds, and let $x \in X$ and $j > -d(x) - \min\{i, \dim(\cO_{X, x})$. Then in particular $j > -d(x) - i$, so $d(x) > -j- i$ and $x \notin \Supp(\cH^j(\omega_X^{\bullet}))$ by condition (c) (we have that $j > -d(x) - \dim(\cO_{X, x}) \geq -\dim(X)$), so $\cH^j(\omega_{X, x}^{\bullet}) = 0$. Let us finally prove that (b) implies (c), so fix $x \in \Supp(\cH^j(\omega_X^{\bullet})$, and assume that $j > - \dim(X)$. Since $X$ is $S_2$, catenary and connected, it is equidimensional by \stacksproj{0FIW}, so again catenarity gives that for all $x \in X$, $d(x) + \dim(\cO_{X, x}) = \dim(X)$. If we now pick $x \in X$ and $j > -\dim(X)$ with $d(x) > -j-i$, we want to show that $x \notin \Supp(\cH^j(\omega_X^{\bullet}))$. The second equation gives $j > -d(x) - i$. Since $j > -\dim(X) = -d(x) - \dim(\cO_{X, x})$, we deduce that $j > -d(x) - \min\{i, \dim(\cO_{X, x})\}$, so condition (b) enforces $\cH^j(\omega^{\bullet}_{X, x}) = 0$.
\end{proof}


Let us phrase what seems to us to be the correct notion of system of dualizing complexes on Witt schemes:

\begin{definition}[cf.\ {\cite[Theorem 9.1]{KTTWY_III}}]
    Let $X$ be a Noetherian and $F$--finite scheme. Given integers $e \geq 0$ and $n \geq m \geq 1$, define $\iota^e_{m, n} \colon W_mX \to W_nX$ as the composition 
    \[ \begin{tikzcd}
        W_mX \arrow[r, "F^e"] & W_mX \arrow[r, hook] & W_nX.
    \end{tikzcd} \]
   A \emph{Witt-system of dualizing complexes} $\{W_n\omega_X^{\bullet}\}_{n \geq 1}$ is a collection of dualizing complexes $W_n\omega_X^{\bullet}$ on $W_nX$ for all $n \geq 1$, together with isomorphisms \[ \{\rho^e_{m, n} \colon W_m\omega_X^{\bullet} \to (\iota^e_{m, n})^!W_n\omega_X^{\bullet}\} \] for all $e \geq 0$ and $n \geq m \geq 1$ such that for all integers $e$, $e'$, $l$, $m$, $n \in \bZ$ with $n \geq m \geq l \geq 1$ and $e, e' \geq 0$, the equality 
    $$(\iota^{e'}_{l, m})^!\rho^e_{m, n} \circ \rho^{e'}_{l, m} = \rho^{e + e'}_{l, n}$$ holds.
\end{definition}

\begin{remark} \label{rem: Witt-deRham-complex-dualising}
    \begin{enumerate}
        \item By \cite[Theorem 9.1]{KTTWY_III}, there always exists a Witt-system of dualizing complexes on a Noetherian and $F$-finite affine scheme $X$. For our purposes, there is therefore no loss of generality in assuming that such systems exist. The results of \cite{bhatt_ffiniteschemesdualizingcomplex} (see also the affine case \cite[Remark 13.6]{Gab04}) suggest that any Noetherian and $F$--finite scheme is canonically endowed with a Witt--system of dualizing complexes.
        \item Let $X$ be a regular and $F$-finite connected scheme (not necessarily over a field). Then as explained in \cite{Ekedahl_Multiplicative_properties_dRW_complex_I} and \cite[Proposition 9.10]{KTTWY_III} , the collection $\{W_n\Omega_X^r[\dim(X)]\}_{n \geq 1}$ consisting of the last piece of the \emph{absolute} de Rham--Witt complex $W_n\Omega^{\bullet}_X$ (see \cite{Illusie_Complexe_de_dR_et_coh_cristalline}) gives a Witt-system of dualizing complexes.
        \item As explained in the proof of \cite[Theorem 9.1]{KTTWY_III}, if for example $X$ is separated and essentially of finite type over a perfect field $k$ with structural map $\pi \colon X \to \Spec k$, then the collection $\{W_n\omega_X^{\bullet} \coloneqq \pi^!W_n\cO_{\Spec k}\}_{n \geq 1}$ (see \cite{Nayak_Compactification_for_essentially_finite_type_maps}) is naturally a Witt-system of dualizing complexes. Whenever $X$ is in addition regular, then this construction agrees with that explained in the previous point by \cite{Ekedahl_Multiplicative_properties_dRW_complex_I} and \cite[Proposition 9.10]{KTTWY_III}.
        \item \label{cartier-structure-cohomology-wn} Note that setting $m = n$ and $e = 1$ gives a Cartier operator $C \colon F_*W_n\omega_X^{\bullet} \to W_n\omega_X^{\bullet}$, which endows $\mathcal{H}^i(W_n\omega_X^{\bullet})$ with a $W_n$-Cartier module structure. We can therefore set, as in \autoref{def: perfection_Wn},  \[ \cH^i(W_n\omega_X^{\bullet})^{\perf} \coloneqq \varprojlim_C F^e_*\cH^i(W_n\omega_X^{\bullet}) \] for any $i \in \bZ$.
        \item The additional structure of a Witt-system of dualizing complexes  $\{W_n\omega_X^{\bullet}\}_{n \geq 1}$, compared to a collection of dualizing complexes on each $W_nX$, is useful to define Cartier operators (so for equivalent formulations of the $\bF_p$-- and $\bQ_p$--conditions) and to obtain Cartier equivariant exact triangles 
        \[ \begin{tikzcd}
            W_m\omega_X^{\bullet} \arrow[r] & W_n\omega_X^{\bullet} \arrow[r] & F^{m}_*W_{n-m}\omega_X^{\bullet} \arrow[r, "+1"] & {}
        \end{tikzcd} \] for $1 \leq m \leq n$. This will be useful for some arguments in \autoref{section:openess_Serre_cond}. 
    \end{enumerate}
\end{remark}

As previously, the stalk of a dualizing complex $W_n\omega_X^{\bullet}$ on $W_nX$ at a point $X$ is denoted $W_n\omega^{\bullet}_{X, x}$. We come now to an equivalent formulation of the Witt-, $\bQ_p$- and $\bF_p$-Serre conditions, in the spirit of the condition $(b)$ of \autoref{lemma:equiv_def_Serre_cond}. 

\begin{proposition}\label{prop:weak_Serre_cond_local_cohom}
Let $X$ be a Noetherian and $F$-finite scheme, together with a Witt-system of dualizing complexes $\{W_n\omega_X^{\bullet}\}_{n \geq 1}$, and fix $i\geq 1$. Then the following holds:
    \begin{enumerate}
        \item $X$ is $\bF_p$-$S_i$ if and only if for all if for all $x \in X$ and
            $$j > -d(x) - \min\{i, \dim(\cO_{X, x})\},$$ we have $\cH^j(\omega_{X, x}^{\bullet})^{\perf}= 0$. 

        \item $X$ is Witt-$S_i$ if and only if for all $x \in X$ and
            $$j > -d(x) -\min\{i, \dim(\cO_{X, x})\},$$ the sheaves $\{\cH^j(W_n\omega_{X, x}^{\bullet}) \}_{n\geq 1}$ are of uniform $p$--power torsion.

        \item $X$ is $\bQ_p$-$S_i$ if and only if for all $x \in X$ and
            $$j > -d(x)  -\min\{i, \dim(\cO_{X, x})\},$$  the sheaves $\{\cH^j(W_n\omega_{X, x}^{\bullet})^{\perf}\}_{n\geq 1}$  are of uniform $p$--power torsion.
    \end{enumerate}
\end{proposition}

\begin{proof}
The three cases are quite similar; let us start with $\bF_p$-$S_i$. For any $j\in \bZ$, let $\mathscr{H}^{j}=\cH^{j}(\omega_X^\bullet)$, endowed with its Cartier module structure (see \autoref{rem: Witt-deRham-complex-dualising}\autoref{cartier-structure-cohomology-wn}). As we have seen in \autoref{lemma:vanishing_cohom_of_perf}, $\cH^{j}(\omega_X^\bullet)^{\perf}=0$ if and only if the Cartier operator of $\mathscr{H}^{j}$ is nilpotent; moreover, the nilpotence of the Cartier operator can be checked after localizing at stalks. On the other hand, for any $x\in X$, by local duality \stacksproj{0AAK} we have isomorphisms of $\widehat{\sO}_{X,x}$-modules
        $$\mathscr{H}^{j}\otimes\widehat{\sO}_{X,x}
        \cong 
        \mathrm{Ext}^{d(x)+j}(\sO_{X,x},\omega_X^\bullet[-d(x)])\otimes_{\sO_{X,x}}
        \widehat{\sO}_{X,x}
        \cong 
        \mathrm{Hom}(H^{-d(x)-j}_x(\sO_{X,x}),E)$$
where $E$ is an injective hull of the residue field at $x$. By \cite[Proposition 4.4.5]{Baudin_Duality_Cartier_F_p_sheaves}, the Cartier module structure on the Matlis dual of $H^{-d(x)-j}_x(\sO_{X,x})$ induced by these isomorphisms is the dual of the natural Frobenius structure on $H^{-d(x)-j}_x(\sO_{X,x})$. By \autoref{lemma:torsion_and_Matlis_dual}, we then obtain that
$\cH^{j}(\omega_{X, x}^\bullet)^{\perf}=0$ if and only if the Frobenius action on $H^{-d(x)-j}_x(\sO_{X,x})$ is nilpotent. The condition $j>-d(x)-\min \{i,\dim(\sO_{X,x})\}$ is equivalent to $-d(x)-j<\min\{i,\dim(\sO_{X,x})\}$, so the equivalent description of the $\bF_p$-$S_i$ condition is proved.

Next, we consider the Witt-$S_i$ condition. Write $\mathscr{H}^j_n=\cH^j(W_n\omega_X^\bullet)$ and let $x\in W_nX$. By local duality, we obtain as above that
$\mathscr{H}^j_n\otimes \widehat{\sO}_{W_nX,x}$ is $p^e$-torsion if and only if the Matlis dual of $H_x^{-d(x)-j}(W_n\sO_{X,x})$ is $p^e$-torsion. By \autoref{lemma:torsion_and_Matlis_dual} we obtain that 
$\mathscr{H}^j_n\otimes\sO_{W_nX,x}$ is $p^e$-torsion
if and only if $H_x^{-d(x)-j}(W_n\sO_{X,x})$ is $p^e$-torsion. The equivalent formulation of Witt-$S_i$ follows.

Finally, let us consider the the $\bQ_p$-$S_i$ condition. Let $\mathscr{H}^j_n$ and $x\in W_nX$ be as in the previous paragraph. We have an exact sequence of $W_n$-Cartier modules
        $$0\to \mathscr{H}^j_n[p^e]\overset{i_{n,e}}{\longrightarrow}
        \mathscr{H}^j_n \overset{\cdot p^e}{\longrightarrow}
        \mathscr{H}^j_n.$$
       
The perfection is an exact functor on the category of $W_n$-Cartier modules \cite[Lemma 4.4.2]{Baudin_Duality_W_n_Z/pn}, so we obtain the exact sequence
        $$\begin{tikzcd} 
        0 \arrow[r] & 
        (\mathscr{H}^j_n[p^e])^{\perf} \arrow[rr, "(i_{n,e})^{\perf}"] &&
        \cH^j(W_n\omega_X^\bullet)^{\perf}
        \arrow[r, "\cdot p^e"] &
        \cH^j(W_n\omega_X^\bullet)^{\perf}.
        \end{tikzcd}$$
Using \autoref{lemma:vanishing_cohom_of_perf}, we obtain that $\cH^j(W_n\omega_X^\bullet)^{\perf}$ is $p^e$-torsion if and only if the inclusion morphism $i_{n,e}$ is an isomorphism up to Cartier nilpotence. Through the local duality theorem \cite[Proposition 4.4.5]{Baudin_Duality_Cartier_F_p_sheaves} (\footnote{
    In \emph{op.cit.}, the Noetherian local ring $R$ is assumed to be an $\bF_p$-algebra. However, the proof extends to the case where $R$ is a $W_nk$-algebra, using the results of \cite{Baudin_Duality_W_n_Z/pn} at the appropriate places.
}) 
and \autoref{lemma:torsion_and_Matlis_dual}, we get that $i_{n,e}\otimes \sO_{X,x}$ is an isomorphism up to Cartier nilpotence if and only if the inclusion 
    $$H_x^{-d(x)-j}(W_n\sO_{X,x})[p^e]
    \hookrightarrow H_x^{-d(x)-j}(W_n\sO_{X,x})$$ 
is an isomorphism up to Frobenius nilpotence. This completes the proof.
\end{proof}

In order to phrase the analogue of (c) in \autoref{lemma:equiv_def_Serre_cond}, we will need the correct notion of support for Cartier modules, first developed in \cite[Section 4]{Blickle_Bockle_Cartier_crystals}.

\begin{definition}
    Let $\cM$ be a $W_n$-Cartier module on a Noetherian and $F$-finite scheme $X$. We set \[ \Supp_{\crys}(\cM) = \{\: x \in X \: | \: \cM_x \text{ is not nilpotent } \} \inc \Supp(\cM) \inc X. \]
\end{definition}

\begin{remark}\label{rmk:crys_supp_closed}
    Note that $\Supp_{\crys}(\cM)$ is always a closed subset. Indeed, the descending sequence of ($W_n$-Cartier) submodules $\cN_e \coloneqq \im(F^e_*\cM \to \cM)$ stabilizes by \cite[Lemma 4.4.2.(a)]{Baudin_Duality_W_n_Z/pn} (see also the original result \cite[Lemma 13.1]{Gab04}). If we set $\cN \coloneqq \cN_e$ for $e \gg 0$, then $F_*\cN \to \cN$ is surjective, whence $\Supp_{\crys}(\cN) = \Supp(\cN)$, which is closed. Since $\cM/\cN$ is nilpotent by construction, $\Supp_{\crys}(\cN) = \Supp_{\crys}(\cM)$.
\end{remark}

To understand the relevance of the $i \geq 2$ assumption below, we refer the reader to \autoref{remark_equidimensionality}. 

\begin{corollary}\label{cor:Serre_cond_with_supports}
    Let $X$ be a connected, Noetherian and $F$-finite scheme, together with a Witt-system of dualizing complexes $\{W_n\omega_X^{\bullet}\}_{n \geq 1}$, and fix $i\geq 2$. Then the following holds:
    \begin{enumerate}
        \item $X$ is $\bF_p$-$S_i$ if and only if for all if for all $j > -\dim(X)$, we have \[ \dim(\Supp_{\crys}(\cH^j(\omega_X^{\bullet}))) \leq -j-i; \]

        \item $X$ is Witt-$S_i$ if and only if for all there exists $e > 0$ such that for all $n \geq 1$ and $j > -\dim(X)$, we have
        \[  \dim(\Supp(p^e\cH^j(W_n\omega_X^{\bullet}))) \leq -j-i; \]

        \item $X$ is $\bQ_p$-$S_i$ if and only if for all there exists $e > 0$ such that for all $n \geq 1$ and $j > -\dim(X)$, we have
        \[ \dim(\Supp_{\crys}(p^e\cH^j(W_n\omega_X^{\bullet}))) \leq -j-i. \]
    \end{enumerate}
\end{corollary}
\begin{proof}
    This follows immediately from \autoref{prop:weak_Serre_cond_local_cohom}, the same argument as in the end of the proof of \autoref{lemma:equiv_def_Serre_cond}, the fact that $\Supp_{\crys}$ is closed and the fact that a $W_n$--Cartier module $\cM$ is nilpotent if and only if $\Supp_{\crys}(\cM) = \emptyset$.
\end{proof}

We invite the reader to formulate and prove the analogue of condition $(d)$ of \autoref{lemma:equiv_def_Serre_cond} for our weaker $S_i$ notions. This will be useful in the proof of \autoref{lem:descent_and_ascent}.

\subsection{Openness of the loci}\label{section:openess_Serre_cond}

In order to show that the $\bF_p$--$S_i$, $\bQ_p$--$S_i$ and Witt--$S_i$ loci are open, we will need the following commutative algebra lemma:

\begin{lemma}\label{lem:sections_dont_vanish_randomly}
    Let $X$ be a Noetherian scheme, let $x\in X$, and let $\cM$ be a coherent sheaf on $X$. Let $U$ be the complement of the support of $\ker(\cM \to \cM_x)$. 
    Then for any open $x \in V \inc U$, we have \[ \dim_V(\Supp(\cM) \cap V) = \dim_{\Spec(\sO_{X,x})}(\Supp(\cM_x)) + d(x), \] where it is understood that $\dim(\emptyset) = -\infty$.
\end{lemma}
\begin{proof}
    We may assume that $V = X$, and hence that $\cM \to \cM_x$ is injective. Note that if either module is zero, then so is the other one and hence the equality above trivially holds. Assume therefore that they are not zero, and set $Z \coloneqq \Supp(\cM)$. Note that any irreducible component $Z' \inc Z$ containing $x$ must satisfy $\dim(Z') = \dim(\cO_{Z', x}) + d(x)$ by catenarity, so we are left to show that the injectivity of $\cM \to \cM_x$ forces all irreducible components of $Z$ to contain $x$. This is however immediate.
\end{proof}

We are now able to prove that our weakened Serre conditions are all open properties:

\begin{proposition}\label{prop:weak_Serre_condition_open}
    Let $X$ be a Noetherian and $F$-finite scheme, and fix $i \geq 1$ and $x \in X$. Assume that $X$ is $\bF_p$--$S_i$ (resp. Witt--$S_i$, $\bQ_p$--$S_i$) at $x$. Then some open neighbourhood of $x$ is $\bF_p$--$S_i$ (resp. Witt--$S_i$, $\bQ_p$--$S_i$).
\end{proposition}
\begin{proof}
    This result is local, so we may assume that $X$ is affine and connected. Appealing to the upcoming \autoref{anything_is_S_1_up_to_nilpotence}, we may assume that $i \geq 2$. By \cite[Theorem 9.1]{KTTWY_III}, we may fix a Witt-system of dualizing complexes $\{W_n\omega_X^{\bullet}\}_{n \geq 1}$.
    
    Let us start with assuming that $X$ is $\bF_p$--$S_i$ at $x$, and let us extend this property to some open neighbourhood of $x$. Throughout, we will implicitly use \autoref{lemma:vanishing_cohom_of_perf}. Given that $\omega_{X, x}^{\bullet}[-d(x)]$ is normalized on $\Spec(\cO_{X, x})$, the fact that $\Spec(\cO_{X, x})$ is $\bF_p$--$S_i$ implies that \[ \dim(\Supp_{\crys}(\cH^j(\omega_{X, x}^{\bullet}))) \leq - (j + d(x)) - i  \] for all $j + d(x) > -\dim(\cO_{X, x})$ (i.e. $j >- \dim_x(X)$). Taking $U$ to be the open complement of $\Supp_{\crys}(\ker(\cH^j(\omega_X^{\bullet}) \to \cH^j(\omega_{X, x}^{\bullet}))$, we deduce that for all $j > -\dim(X)$, \[ \dim(\Supp_{\crys}(\cH^j(\omega_X^{\bullet})) \cap U) \leq -j-i \] by \autoref{lem:sections_dont_vanish_randomly}, so $U$ is $\bF_p$--$S_i$ (more precisely, we apply \autoref{lem:sections_dont_vanish_randomly} to the coherent sheaf $\im\left(C^e \colon F^e_*\cH^j(\omega_X^{\bullet}) \to \cH^j(\omega_X^{\bullet})\right)$ for $e \gg 0$, where these images stabilize by \cite[Lemma 13.1]{Gab04}).

    Before going on with the proof, let us note that if we really only wanted to find some neighbourhood of $X$ to extend the $\bF_p$--$S_i$ property, we did not need the explicit version of $U$ given above: at least intuitively we could simply say that if some sheaves vanish at $x$, then they vanish in a neighbouhood of $x$ and we are done. However, the situation becomes significantly more tedious for the Witt and $\bQ_p$-versions of Serre's conditions: since we want statements about each $\cH^i(W_n\omega_X^{\bullet})$ for $n \geq 1$, we would have to take a countable intersection of open subsets, which would have no reason to be open in general. As the reader will notice, this is where the explicit choice of the open $U$ coming from \autoref{lem:sections_dont_vanish_randomly} will truly shine.
    
    Let us come back to the proof, and let us tackle the Witt--$S_i$ case now. Hence, assume that there exists $e > 0$ such that for all $n \geq 1$, we have \[ \dim(\Supp(p^e\cH^j(W_n\omega_{X, x}^{\bullet}))) \leq -(j + d(x)) - i \] for all $j > -\dim(X)$. Given a coherent sheaf $\cM$, let us set $\Tors_x(\cM) \coloneqq \ker(\cM \to \cM_x) \inc \cM$. We obtain by \autoref{lem:sections_dont_vanish_randomly} that if we set $U_n$ to be the complement of $\Supp(\Tors_x(p^e\cH^j(W_n\omega_X^{\bullet})))$, then \[ \dim(\Supp(p^e\cH^j(W_n\omega_X^{\bullet}) \cap U_n)) \leq - j - i \] for all $n \geq 1$. Our objective will therefore be to find a uniform open neighbourhood of $x$ contained in $U_n$ for every $n$. For any $n \geq 1$, the short exact sequence \[ \begin{tikzcd}
        0 \arrow[r] & F_*W_n\cO_X \arrow[r] & W_{n+1}\cO_X \arrow[r] & \cO_X \arrow[r] & 0
    \end{tikzcd} \] induces by duality an exact sequence \[ \begin{tikzcd}
        \cH^j(\omega_X^{\bullet}) \arrow[r, "\theta_n"] & \cH^j(W_{n +1}\omega_X^{\bullet}) \arrow[r] & F_*\cH^j(W_n\omega_X^{\bullet}).
    \end{tikzcd} \] 
    Since $\Tors_x(-)$ is a left exact functor, we obtain a short exact sequence \[ \begin{tikzcd}
        0 \arrow[r] & \Tors_x(\cH^j(\omega_X^{\bullet})/\ker(\theta_n)) \arrow[r] & \Tors_x(\cH^j(W_{n +1}\omega_X^{\bullet})) \arrow[r] & \Tors_x(F_*\cH^j(W_n\omega_X^{\bullet}))
    \end{tikzcd} \]
    Note that $\{\ker(\theta_n)\}_{n \geq 1}$ is an ascending sequence of submodules of $\cH^j(\omega_X^{\bullet})$, so it must stabilize by Noetherianity. Thus, the exact sequences above show that there exists a closed subset $Z \inc X$ not containing $X$ such that for all $n \geq 1$, \[ \Supp(\Tors_x(\cH^j(W_n\omega_X^{\bullet}))) \inc Z. \] In particular, we have \[ \Supp(p^e\Tors_x(\cH^j(W_n\omega_X^{\bullet}))) = \Supp(\Tors_x(p^e\cH^j(W_n\omega_X^{\bullet}))) \inc \Supp(\Tors_x(\cH^j(W_n\omega_X^{\bullet}))) \inc Z, \] so $U \coloneqq X \setminus Z$ is an open neighbourhood of $x$ satisfying $U \inc U_n$ for all $n \geq 1$, so the proof is complete by \autoref{lem:sections_dont_vanish_randomly}.

    The proof in the $\bQ_p$--$S_i$ case follows from combining the ideas from the Witt--$S_i$ and the $\bF_p$--$S_i$ cases.
\end{proof}


\subsection{Invariance and adjunction properties}

Let us prove properties that one might expects from the usual Serre's conditions:

\begin{lemma} \label{lem:etale_descent}
    Let $f \colon X \to Y$ be a surjective étale morphism. Then $X$ is Witt-$S_i$ (resp.\ $\bQ_p$-$S_i$, $\bF_p$-$S_i$) if and only if $Y$ is Witt-$S_i$ (resp.\ $\bQ_p$-$S_i$, $\bF_p$-$S_i$).
\end{lemma}
\begin{proof}
By \cite[0.1.5.8]{Illusie_Complexe_de_dR_et_coh_cristalline}, the morphism $W_n(f)\colon W_nX\to W_nY$ is \'{e}tale for every $n\geq 1$. If $x\in X$ and $y=f(x)\in Y$, then we get
    $$H^j_x(W_n\sO_{X,x})
    =H^j_y(W_n\sO_{Y,y})\otimes_{W_n\sO_{Y,y}}W_n\sO_{X,x}
    \quad \text{for every }j \text{ and }n.$$
So we reduce to the fact that the properties of being zero, $p^e$-torsion or Frobenius-nilpotent ascends and descends \'{e}tale extensions of scalars, which is clear.
\end{proof}

\begin{proposition}\label{lem:descent_and_ascent}
    Let $f \colon X \to Y$ be a faithfully flat morphism of finite type with Cohen--Macaulay fibers, and fix $i \geq 0$. Then $X$ is $\bF_p$--$S_i$ (resp. $\bQ_p$--$S_i$) if and only if $Y$ is.
\end{proposition}
\begin{remark}
    We do not know whether the same statement holds for the Witt--$S_i$ property, even for smooth morphisms. We invite the reader to read the proof in the case of the $\bQ_p$--$S_i$ property to understand why it does not yield anything in the Witt--$S_i$ case.
\end{remark}
\begin{proof}
    We may assume that $Y$ is affine, that $X$ and $Y$ are connected, that $f$ is separated and that $i \geq 2$ by the upcoming \autoref{anything_is_S_1_up_to_nilpotence}. In particular, we may assume that $Y$ admits a Witt-system of dualizing complexes $\{W_n\omega_Y^{\bullet}\}_{n \geq 1}$, and define $W_n\omega_X^{\bullet} \coloneqq f^!W_n\omega_X^{\bullet}$. We will denote by $\bD$ the induced duality functors. Let also $d = \dim(X) - \dim(Y)$.

    First, let us first show that the functor $f^! \colon D^b_{\coh}(Y) \to D^b_{\coh}(X)$ sends $D^{\leq 0}$ to $D^{\leq -d}$. In general, we set $D^{\leq j}$ to be the full subcategory of complexes $\cM^{\bullet}$ in the derived category such that $\cH^s(\cM^{\bullet}) = 0$ for all $s > j$.

    By \stacksproj{0B6U}, there is an isomorphism of functors $f^!(-) \cong Lf^*(-) \otimes^L f^!\cO_Y$, so flatness of $f$ implies that it is enough to show that $f^!\cO_Y \in D^{\leq -d}$ (in fact, we will implicitly show later that it is supported only in degree $-d$). Assume that this is not the case, and let $j > -d$ be the maximal integer such that $\cH^j(f^!\cO_Y) \neq 0$, and let $x \in \Supp(\cH^j(f^!\cO_Y))$. Set $y = f(x)$ and consider the Cartesian square 
    \[ \begin{tikzcd}
        X_y \arrow[r, "i_{X_y}"] \arrow[d, "h"'] & X \arrow[d, "f"] \\
        y \arrow[r, "i_y"', hook]                & Y.               
    \end{tikzcd} \]
    By flatness of $f$, we obtain an isomorphism $Li^*_{X_y} \circ f^! \cong Lh^* \circ i_y^!$ by \stacksproj{0E9U} (note that the isomorphism in \emph{loc. cit.} is instead $i_{X_y}^! \circ Lf^* \cong h^! \circ Li_y^*$, but applying the functor $\bD$ and \stacksproj{0AU2} gives what we claimed). Hence, we obtain by Nakayama's lemma that \[ 0 \neq i^*_{X_y}\cH^j(f^!\cO_Y) = \cH^j(Li^*_{X_y}f^!\cO_Y) = \cH^j(h^!\cO_{\Spec k(y)}) = 0, \] where the last equality comes from the fact that $X_y$ is Cohen--Macaulay of dimension $d$. 

    To understand the relevance of this claim, assume that our objective was to show that if $Y$ is Cohen--Macaulay, then so is $X$. We would then say that by \autoref{lemma:equiv_def_Serre_cond}, $Y$ being Cohen--Macaulay implies that $\omega_Y^{\bullet} \in D^{\leq -\dim(Y)}$, so our claim above would show that $\omega_X^{\bullet} = f^!\omega_Y^{\bullet} \in D^{\leq -\dim(X)}$ and we would again conclude by \autoref{lemma:equiv_def_Serre_cond}. One can write down a proof that works similarly for the $\bF_p$--Cohen--Macaulay condition, and with a bit more effort for the $\bQ_p$--Cohen--Macaulay condition. Nonetheless, we need the result for the $S_i$ analogues of these conditions, which will require more care.

    It turns out that introducing more terminology will be useful for us, so let us do that first. We define the \emph{perverse $t$-structure} $({}^pD^{\leq 0}, {}^pD^{\geq 0})$ on $D^b_{\coh}(W_nX)$ to be the image under $\bD$ of the standard $t$-structure $(D^{\geq 0}, D^{\leq 0})$. In particular, we have associated truncation functors ${}^p\tau_{\leq 0}$ and ${}^p\tau_{\geq 0}$ for this $t$-structures, which by construction satisfy ${}^p\tau_{\leq 0} = \bD \circ \tau_{\geq -j} \bD$ and ${}^p\tau_{\geq j} = \bD \circ \tau_{\leq -j} \bD$ for any $j \in \bZ$. We refer the interested reader to \cite[Section 4.1]{BBLSZ_perverse_comm} for more about this topic. We will nonetheless need the fact that \[ {}^pD^{\leq r} = \{\cM^{\bullet} \in D^b_{\coh}(W_nX) \: | \: \dim\Supp\cH^j(\cM^{\bullet}) \leq  -j + r \mbox{ for all $j \in \bZ$}\}, \] for any $r \in \bZ$, which is a consequence of \stacksproj{0A7U} and a standard hypercohomology spectral sequence argument (compare with point (c) of \autoref{lemma:equiv_def_Serre_cond}). 
    
    Given that $f^!$ sends $D^{\leq 0}$ to $D^{\leq -j}$ and $f^! = \bD \circ Lf^* \circ \bD$ by \stacksproj{0AU2}, we formally deduce that $Lf^*$ sends ${}^pD^{\geq 0}$ to ${}^pD^{\geq d}$. In fact, it follows immediately from the flatness of $f$ and the explicit description of ${}^pD^{\leq r}$ we just gave that $Lf^*$ sends ${}^pD^{\leq r}$ to ${}^pD^{\leq r + d}$. Combining these two statements together show the following fundamental formula: for any $\cM^{\bullet} \in D^b_{\coh}(X)$ and $r \in \bZ$ we have
    \begin{equation}\label{eq:perverse_t_exactness_up_to_shift}
        Lf^*({}^p\tau_{\leq r}(\cM^{\bullet})) = {}^p\tau_{\leq r + d}(Lf^*\cM^{\bullet}),
    \end{equation} and similarly for ${}^p\tau_{\geq r}$, although we will not use it. Note also that by faithful flatness of $f$, we also have that for any $\cM^{\bullet} \in D^b_{\coh}(X)$, then \begin{equation}\label{eq:faithful_flatness}
        \cM^{\bullet} \in D^{\geq i} \iff Lf^*\cM^{\bullet} \in D^{\geq i}.
    \end{equation} 
    
    In order to get used to this language, let us show now that if $Y$ is $S_i$ if and only if $X$ is $S_i$. We should first interpret the $S_i$ condition in these terms: thanks to point (d) of \autoref{lemma:equiv_def_Serre_cond} and the fact that $\omega_X^{\bullet} = \bD(\cO_X)$ by definition, we have that $X$ is $S_i$ if and only if \[ {}^p\tau_{<\dim(X)}(\cO_X) \in D^{\geq i}, \] and similarly for $Y$. Thus, we obtain that $Y$ being $S_i$ is equivalent to $\cO_Y \in {}^p\tau_{<\dim(Y)}(\cO_Y) \in D^{\geq i}$, which by combining \autoref{eq:perverse_t_exactness_up_to_shift}, \autoref{eq:faithful_flatness} and $Lf^*\cO_Y = \cO_X$ is equivalent to the fact that ${}^p\tau_{<\dim(Y)}(\cO_Y) \in D^{\geq i}$, which is itself equivalent to the $S_i$ condition on $X$.

    Let us now prove the statement for the $\bF_p$--$S_i$ property, along these lines. First, we should see $\cO_X$ and $\cO_Y$ as \emph{Frobenius crystals}, which should be thought of as Frobenius modules up to nilpotence (see \cite[Definitions 3.1.3 and 4.3.1]{Baudin_Duality_W_n_Z/pn} for a precise definition). We will denote by $\Crys_Z^F$ the category of $W_n$-Frobenius crystals, and by $\Crys^C_Z$ the category of $W_n$-Cartier crystals. In \cite{Baudin_Duality_Cartier_F_p_sheaves}, the author showed that the duality functor $\bD$ extends to a duality between Frobenius crystals and Cartier crystals (see also \cite{Ren_Duality_lax_equalizers} for a modern treatment using $\infty$-categories). Thanks to this duality, we can again tranfer the standard $t$-structure on the derived category of Cartier crystals to obtain a perverse $t$-structure on the derived category of Frobenius crystals (one can also define it more directly, see e.g. \cite{BBLSZ_perverse_comm, Mattis_Weiss_Derived_infinity_Cartier_Modules, Mattis_Weiss_Derived_infinity_Frobenius_modules}. Thus, we obtain as before that a Noetherian and $F$-finite scheme $Z$ is $\bF_p$--$S_i$ if and only ${}^p\tau_{<\dim(Z)}(\cO_Z) \in D^{\geq i}$. Furthermore, \eqref{eq:perverse_t_exactness_up_to_shift} holds, since it already holds on $D^b_{\coh}$. Finally, we also have that for any complex of Frobenius modules $\cM^{\bullet}$, then $Lf^*\cM^{\bullet} \in D^{\geq i}$ if and only if $\cM^{\bullet} \in D^{\geq i}$: since $f$ is flat, this reduces to showing that given a Frobenius module $\cM$, then $\cM$ is nilpotent if and only if $f^*\cM$ is, which is again immediate by faithful flatness of $f$. Thus, we can repeat the above proof to deduce that $X$ is $\bF_p$--$S_i$ if and only if $Y$ is. 
    
    Let us now handle the $\bQ_p$--$S_i$ case. We can use the results of \cite{Baudin_Duality_W_n_Z/pn} to obtain a perverse $t$-structure on the derived category of $W_n$-Frobenius crystals, extending that of $D^b_{\coh}(W_nX)$. Hence, we obtain as previously that a Noetherian and $F$-finite scheme $Z$ is $\bQ_p$-$S_i$ if and only if there exists $e > 0$ such that for all $j < i$, we have \[ \cH^j({}^p\tau_{< \dim(Z)}(\cO_Z))[p^e] = \cH^j({}^p\tau_{< \dim(Z)}(\cO_Z)) \] (we are implicitly using the same trick as in the proof of \cite[Claim 7.5]{BBK} to go from some power of $p$ being zero on cohomology sheaves to being zero on complexes in the derived category). However, there are new subtelties arising: the morphism $f \colon W_nX \to W_nY$ is in general \emph{not} flat, and the functor $Lf^*$ loses the properties we needed in the previous paragraph. One might therefore wish to show results by dévissage instead of working directly on $W_nX$ and $W_nY$, but we encounter another fundamental problem: given integers $1 \leq m \leq n$, the diagram 
    \[ \begin{tikzcd}
        D^b_{\coh}(W_mY) \arrow[r] \arrow[d, "Lf^*"'] & D^b_{\coh}(W_nY) \arrow[d, "Lf^*"] \\
        D^b_{\coh}(W_mX) \arrow[r]                    & D^b_{\coh}(W_nX)
    \end{tikzcd} \] does \emph{not} commute in general (this is why we do not know how to handle the Witt--$S_i$ case). Nonetheless, what saves us in the $\bQ_p$-case is that the diagram 
    \[ \begin{tikzcd}
        D^b(\Crys_{W_mY}^F) \arrow[r] \arrow[d, "Lf^*"'] & D^b(\Crys_{W_nY}^F) \arrow[d, "Lf^*"] \\
         D^b(\Crys_{W_mX}^F) \arrow[r]                    &  D^b(\Crys_{W_nX}^F)
    \end{tikzcd} \] \emph{does} commute: one way to see this is via the Riemann--Hilbert correspondence \cite[Theorem 3.2.3]{Baudin_Duality_W_n_Z/pn} (see also \cite[Theorem 9.6.1]{Bhatt_Lurie_Riemann_Hilbert} and the earlier work \cite{Bockle_Pink_Cohomological_Theory_of_crystals_over_fct_fields} when $n = 1$) to reduce to showing the analogous statement for the inverse image functor $f^{-1}$ on étale $\bZ/p^m\bZ$-sheaves and $\bZ/p^n\bZ$-sheaves, which is immediate. Furthermore, the functor $D^b(\Crys_{W_mX}^F) \to D^b(\Crys_{W_nX}^F)$ is perverse $t$-exact and similarly on $Y$ (this is already true on $D^b_{\coh}$). Given that we already proved that $Lf^* \colon D^b(\Crys_Y^F) \to D^b(\Crys_X^F)$ satisfies \eqref{eq:perverse_t_exactness_up_to_shift} and \eqref{eq:faithful_flatness}, we deduce by a dévissage argument (using e.g.\ the Frobenius crystal analogue of the argument in \cite[Lemma 5.2.6]{Baudin_Duality_W_n_Z/pn}) that: $Lf^* \colon D^b(\Crys^F_{W_nY}) \to D^b(\Crys^F_{W_nX})$ also satisfies \eqref{eq:perverse_t_exactness_up_to_shift}; 
    and that for any $\cM^{\bullet} \in D^b(\Crys_{W_nX}^F)$, we have that $Lf^*\cM^{\bullet} = 0$ if and only if $\cM^{\bullet} = 0$. 
    
    Now we fix integers $e > 0$ and $j < i$. We have proved that the injection $\cH^j({}^p\tau_{<\dim(Y)}(\cO_Y))[p^e] \to \cH^j({}^p\tau_{<\dim(Y)}(\cO_Y))$ is an isomorphism if and only if it is one after applying $Lf^*$.
    Moreover, we have also shown that $Lf^*$ transforms this map into $\cH^j({}^p\tau_{<\dim(X)}(\cO_X))[p^e] \to \cH^j({}^p\tau_{<\dim(X)}(\cO_X))$. Thus, $X$ is $\bQ_p$--$S_i$ if and only if $Y$ is $\bQ_p$--$S_i$.
\end{proof}

Now that we have proven properties that are expected from the usual picture, let us now discuss more exotic properties.

\begin{lemma} \label{lem: descent_witt_fp-Serre}
    Let $f \colon X \to Y$ be a finite universal homeomorphism. Then $X$ is Witt-$S_i$ (resp.\ $\bQ_p$-$S_i$, $\bF_p$-$S_i$) if and only if $Y$ is Witt-$S_i$ (resp.\ $\bQ_p$-$S_i$, $\bF_p$-$S_i$).
\end{lemma}

\begin{proof} 
Let $r\gg 1$ be such that the $r$-th absolute Frobenius of $X$ is equal to $f$ followed by some finite universal $g\colon Y\to X$. 
Then $W_n(g)\circ W_n(f)$ is the $r$-th Frobenius $F^r$ of $W_nX$: this follows, for example, from \cite[IX, \S 1]{Bourbaki_AC_8-9}, equation (43) in n.\ 7 and Proposition 5 in n.\ 8.
Let $x\in X$ and $y=f(x)\in Y$. Then for every $n\geq 1$ and $j\in \bZ$ we have a commutative diagram
        $$\begin{tikzcd}
        H^j_y(W_n\sO_{Y,y}) \arrow[r, "W_nf^*"] \arrow[rr, bend left, "F_Y^r"] &
        H^j_x(W_n\sO_{X,x}) \arrow[r, "W_ng^*"] \arrow[rr, bend right, "F_X^r" above] &
        H^j_y(W_n\sO_{Y,y}) \arrow[r, "W_nf^*"] &
        H^j_x(W_n\sO_{X,x}).
        \end{tikzcd}$$
This shows the following: for any $m\geq 1$, the iterated Frobenius $F_X^{(m+1)r}$ of $H^j_x(W_n\sO_{X,x})$ factors through the iterated Frobenius $F_Y^{mr}$ of $H^j_y(W_n\sO_{Y,y})$. We now prove the three different statements.
\begin{enumerate}
    \item If $Y$ is $\mathbb{F}_p$-$S_i$, there exists $e>0$ such that $F^{er}_Y$ acts trivially on $H^j_y(\mathcal{O}_{Y,y})$ for $j<i$ and this implies that $F^{(e+1)r}_X$ acts trivially on $H^i_x(\mathcal{O}_{X,x})$, concluding that $X$ is $\mathbb{F}_p$-$S_i$.
    \item If $Y$ is Witt-$S_i$, there exists an $e>0$ such that $p^eH^j(W_n\mathcal{O}_{Y,y})=0$ for $j<i$ for every $n$. 
    Therefore the composition $p^eW_ng^*$ is zero and the above diagram implies that $p^eF_X^r=0$ on $H^i_x(W_n\mathcal{O}_{X,x})$. 
    As $p^r=V^rR^rF^r$ it follows that $p^{e+r}$ annihilates $H^i_x(W_n \mathcal{O}_X)$.
    \item If $Y$ is $\mathbb{Q}_p$-$S_i$, then  there exists $e>0$ such that $p^eH^j(W_n\mathcal{O}_{Y,y})$ is Frobenius-nilpotent.
    The same argument as in (b) shows that $p^{e+r}H^j(W_n\mathcal{O}_{Y,y})$ is Frobenius--nilpotent, concluding.
\end{enumerate}
We have thus shown one implication of the statement. To prove the converse, it suffices to replace $f\colon X\to Y$ by $g\colon Y\to X$ in the previous arguments.
\end{proof}

When $i\leq 2$, our variants of the $S_i$ conditions are easily stated in more usual terms. When $i=1$, they carry no content:

\begin{proposition}\label{anything_is_S_1_up_to_nilpotence}
    Any Noetherian and $F$-finite scheme $X$ is $\bF_p$--$S_1$, $\bQ_p$--$S_1$ and Witt--$S_1$.
\end{proposition}
\begin{proof}
    The reduction of $X$ is $S_1$, so this follows from \autoref{lem: descent_witt_fp-Serre} and \autoref{lem: implication_various_S_i}.
\end{proof}

Now we show, as announced in \autoref{rmk:implications_are_strict}, that our variants of the $S_2$-condition are equivalent. Recall that if $X$ is excellent, its $S_2$-fication is defined as the morphism $g\colon X'\to X_\mathrm{red}$ of \cite[5.10.16]{EGA_II}: here $g$ is finite, an isomorphism in codimension one, and $X'$ is the ``smallest" $S_2$-scheme dominating $X_\mathrm{red}$.

\begin{lemma}\label{Hartogs_for_weakened_S_2}
    Let $X$ be a Noetherian and $F$-finite scheme. Then the following are equivalent:
    \begin{enumerate}
        \item $X$ is $\bF_p$--$S_2$;
        \item $X$ is Witt--$S_2$;
        \item $X$ is $\bQ_p$--$S_2$;
        \item the $S_2$-fication of $X$ is a finite universal homeomorphism;
        \item for any dense open subset $U \inc X$ whose complement has codimension at least $2$, and for any function $f \in \Gamma(U, \cO_U)$, there exists $e > 0$ such that $f^{p^e}$ extends uniquely to $X$.
    \end{enumerate}
    In particular, if $X$ is connected, then it is equidimensional. 
\end{lemma}
\begin{proof}
All conditions hold for $X$ if and only if they hold for $X_\mathrm{red}$: this is clear for the last two ones, while we use \autoref{lem: descent_witt_fp-Serre} for the first three ones. So we may assume that $X$ is reduced. The final statement follows from \stacksproj{0FIW}.
The equivalence $(d)\Leftrightarrow (e)$ follows from the definition of the $S_2$-fication in \cite[5.10.16]{EGA_II}.
In view of \autoref{lem: implication_various_S_i} and \autoref{lem: descent_witt_fp-Serre}, it remains to show that $(c)\Rightarrow (e)$.

So assume that $X$ is $\bQ_p$--$S_2$, and let $U\subset X$ be an open subset with reduced complement $Z$ of codimension $\geq 2$. Pick $f\in \sO_X(U)$. Let $\eta$ be the generic point of $Z$: by Noetherian induction, it suffices to show that some power $f^{p^e}$ extends to $\eta$. We write $R=\sO_{X,\eta}$ with maximal ideal $\mathfrak{m}$.
Then for every $n\geq 1$, we have an exact sequence
        \begin{equation}\label{eqn:1st_terms_local_cohomology}
        0\to H^0_{\mathfrak{m}_n}(W_nR)\to  W_nR\to 
        H^0(\Spec(W_nR)\setminus \{\mathfrak{m}_n\},\sO_{\Spec(W_nR)}) 
        \overset{\alpha_n}{\longrightarrow} 
        H^1_{\mathfrak{m}_n}(W_nR).
        \end{equation}
Let $\underline{f}_n\in H^0(\Spec(W_nR)\setminus\{\mathfrak{m}_n\}, \sO_{\Spec(W_nR)})$ be the $n$-truncated Teichmüller lift of $f$ to $\Spec(R_n)\setminus\{\mathfrak{m}_n\}$, cf.\ \autoref{section:Witt_of_graded_rings}. Its image through $\alpha_n$ gives a class $\mathfrak{f}_n\in H^1_{\mathfrak{m}_n}(W_nR)$. 
By assumption, there exists $e\geq 1$ and $r\geq 1$ such that $F^r(p^e\mathfrak{f}_n)=0$ in $H^1_{\mathfrak{m}_n}(W_nR)$. Let us take $n=e$ in what follows. 
Since $F^r$ acts on the exact sequence \autoref{eqn:1st_terms_local_cohomology} of abelian groups, we deduce that $F^r(p^e\cdot \underline{f}_e)$ extends to an element $\mathbf{a}=(a_0,\dots,a_{e-1})$ of $W_eR$. Let $V= \Spec(R)\setminus\{\mathfrak{m}\}$: it follows from \cite[IX,\S 1, n.8, proposition 5]{Bourbaki_AC_8-9} and $p=FVR$ that
        $$(a_0|_V,\dots,a_{e-1}|_V)=
        \mathbf{a}|_{W_nV}=
        F^r(p^e\cdot \underline{f}_e)|_{W_nV}=
        F^r(0,\dots,0,f^{p^e})|_{W_nV}
        = (0,\dots,0,f^{p^{e+r}}|_V).$$
Therefore $a_{e-1}\in R$ extends the function $f^{p^{e+r}}$ from $\Spec(R)\setminus\{\mathfrak{m}\}$ to $\Spec(R)$.
\end{proof}

\begin{example}\label{example_non_S_2}
    As a consequence of \autoref{Hartogs_for_weakened_S_2}, if for example we pinch the plane at two distinct points, then the resulting variety does not satisfy any of these weakened $S_2$ conditions. Similarly, the union of two planes meeting at one point also does not satisfy any of these properties. 
\end{example}

Next, we consider (inversion of) adjunction for our conditions.

\begin{remark}[Inversion of adjunction fails]\label{rem_inversion_adjunction}
    Note that because of \autoref{anything_is_S_1_up_to_nilpotence}, the statement that if a Cartier divisor $D \inc X$ is Witt--CM (resp. $\bF_p$--CM or $\bQ_p$--CM), then $X$ is Witt--CM (resp. $\bF_p$--CM or $\bQ_p$--CM in a neighbourhood of $D$) cannot hold. Indeed, otherwise it would imply by induction and \autoref{anything_is_S_1_up_to_nilpotence} that any integral, Noetherian and $F$--finite scheme is Witt--CM, $\bQ_p$--CM and $\bF_p$--CM, which is not true (see e.g. \autoref{example_non_S_2}).
\end{remark}

Nonetheless, adjunction is true, at least in the $\bF_p$-- and $\bQ_p$--cases (we do not know about the Witt case, cf.\ the proof):

\begin{lemma}[Adjunction] \label{lem: CM-adjunction}
    Let $D \subset X$ be a Cartier divisor. If $X$ is $\bF_p$--$S_{i + 1}$ (resp. $\bQ_p$--$S_{i+1}$) along $D$, then $D$ is $\bF_p$--$S_i$ (resp. $\bQ_p$--$S_i$).
\end{lemma}

\begin{proof}
    Let $x \in D \inc X$, and assume that $D$ is cut out by a non-zero divisor $f$ around $x$. Then note that for any $m \geq 1$, we have a commutative diagram \[ \begin{tikzcd}
        0 \arrow[r] & {\cO_{X, x}} \arrow[r, "f"] \arrow[d, "F^m_*(f^{p^m - 1}) \circ F^m"'] & {\cO_{X, x}} \arrow[r] \arrow[d, "F^m"] & {\cO_{D, x}} \arrow[r] \arrow[d, "F^m"] & 0 \\
        0 \arrow[r] & {F^m_*\cO_{X, x}} \arrow[r, "F_*f"]                                & {F^m_*\cO_{X, x}} \arrow[r]             & {F^m_*\cO_{D, x}} \arrow[r]             & 0,
    \end{tikzcd} \] so applying the long exact sequence in local cohomology gives immediately that if $F^m$ is zero on $H^j_x(\cO_{X, x})$ and on $H^{j+1}_x(\cO_{X, x})$, then $F^{2m}$ is zero on $H^j_x(\cO_{D, x})$. Hence, if $X$ is $\bF_p$--$S_{i+1}$, then $D$ is $\bF_p$--$S_i$.

    Let us now show the $\bQ_p$-version of the statement. We can apply the very same diagram, with $\cO_{X, x}$ replaced by $W_n\cO_{X, x}$ and $f$ replaced by $[f] = (f, 0, \dots, 0) \in W_n\cO_{X, x}$. This shows that if $X$ is $\bQ_p$--$S_{i+1}$, then there exists $e > 0$ such that for all $n \geq 1$, the Frobenius action on $p^eH^j_x(W_n\cO_{X, x}/[f])$ is nilpotent for all $j < \min\{i, \dim(\cO_{D, x})$. However, unlike the case where $n = 1$, it is not true that the natural map $W_n\cO_{X, x}/[f] \to W_n\cO_{D, x}$ is an isomorphism (which is the reason why we do not know the result for the Witt--$S_i$ version). Nonetheless, the kernel of the surjection $W_n\cO_{X, x}/[f] \to W_n\cO_{D, x}$ is annihilated by some power of the Frobenius depending on $n$ (the image of $[f]$ is precisely the Teichmüller lift of $\cO(-D)$, so this follows immediately from its explicit description in \cite[Definition 3.1]{Tanaka_Vanishing_thm_of_Kod_type_for_Witt_sheaves}). We then deduce that the Frobenius action on $p^eH^j_x(W_n\cO_{D, x})$ is also nilpotent for all $j < \min\{i, \dim(\cO_{D, x})\}$, giving that $D$ is $\bQ_p$--$S_i$.
\end{proof}

\begin{remark}
In general, the properties of being $\bF_p$-, Witt- or $\bQ_p$-CM do not deform in one-parameter families (contrary to the CM condition). In \autoref{section:non_openness} we will see examples even for locally stable families $Y\to T$.
\end{remark}

\subsection{Partial Serre duality}\label{section:partial_serre_duality}
Our next objective is to set up a Serre duality machinery to perform the cone computations of the next sub-section, \autoref{section:examples}.

Let $Z$ a proper equidimensional $k$-scheme of dimension $d\geq 1$. To simplify notation, we write $W_nZ=Z_n$ with structural morphism $f_n\colon Z_n\to \Spec W_n(k)$. Let also $\omega_{Z_n}^\bullet=f_n^!\sO_{\Spec W_nk}$ and
write $\omega_{Z_n}=\cH^{-d}(\omega_{Z_n}^\bullet)$. Then we have a distinguished triangle 
    $$\omega_{Z_n}[d]\longrightarrow \omega_{Z_n}^\bullet \longrightarrow \tau_{\geq -d+1}\omega_{Z_n}^\bullet=K_n^\bullet 
        \overset{+1}{\longrightarrow}$$
Let $\sF$ be a locally free sheaf on $Z_n$. 
Tensor the  distinguished triangle by $\sF^\vee$ and take cohomology to obtain the exact sequences
    \begin{equation}\label{eqn:serre_duality_exact_seq}
    H^{-s-1}(\sF^\vee \otimes K_n^\bullet) \to 
    H^{d-s}(\sF^\vee \otimes \omega_{Z_n}) \overset{\vartheta^s_n}{\longrightarrow} 
    H^{-s}(\sF^\vee \otimes \omega_{Z_n}^\bullet) \to 
    H^{-s}(\sF^\vee \otimes K_n^\bullet).
    \end{equation}
(We omit the ambient space $Z_n$ from the notation for simplicity.)
By Grothendieck--Serre duality, the target of $\vartheta^s_n$ can be described as
        $$H^{-s}(\sF^\vee\otimes \omega_{Z_n}^\bullet)
        \cong \Ext^{-s}(\sF,\omega_{Z_n}^\bullet) 
        \cong H^s(Z_n,\sF)^*$$
where $(-)^\star=\Hom_{W_nk}(-,W_nk)$: indeed, $W_nk$ is Gorenstein. We obtain the natural maps
    \begin{equation*} 
    \theta^s_n(\sF)\colon H^{d-s}(Z_n,\sF^\vee \otimes \omega_{Z_n})\longrightarrow
    H^s(Z_n,\sF)^\star
    \end{equation*}
for all $n\geq 1$ and $0\leq s\leq d$. The reader will compare the following statement with the usual Serre duality statement
\cite[III.7.6]{Hartshorne_Algebraic_Geometry}.

\begin{proposition}[Partial Serre duality] \label{prop: partial_Serre}
With the notation as above, assume that $Z$ is $S_i$ for some $i\geq 1$. Then,
    \begin{enumerate}
        \item $\theta^s_1(\sF)$ is an isomorphism for all $s<i-1$, and
        \item $\theta^{i-1}_1(\sF)$ is surjective.
    \end{enumerate}
\end{proposition}
\begin{proof}
We look for conditions under which the groups $H^{-s-1}(\sF^\vee \otimes K_1^\bullet)$ and $H^{-s}(\sF^\vee \otimes K_1^\bullet)$ vanish, to ensure that $\theta^s_1(\sF)$ is an isomorphism. 
For any $a\in \bZ$, the local-to-global spectral sequence for the Ext sheaves reads
        \begin{equation}\label{eqn:spectral_seq}
        H^{j}(\sF^\vee \otimes \cH^{-a-j}(K_1^\bullet)) 
        \Longrightarrow H^{-a}(\sF^\vee \otimes K_1^\bullet).
        \end{equation}
Our goal is to show that the groups on the $E_2$-page vanish for appropriate values of $a$; it will follow that the abutment of \autoref{eqn:spectral_seq} vanishes.

When $a+j\geq d$, the cohomology sheaf $\cH^{-a-j}(K_1^\bullet)=0$ because $K_1^\bullet$ is supported in degrees $>-d$. To deal with the case $a+j<d$, we use the $S_i$ condition: by \autoref{lemma:equiv_def_Serre_cond}, for $a+j<d$ we get that the dimension of the support of $\cH^{-a-j}(K^\bullet)=\cH^{-a-j}(\omega_Z^\bullet)$ is $\leq a+j-i$. When $a+j-i<j$, equivalently when $a<i$, it follows from Grothendieck vanishing that
        $H^j(\sF^\vee \otimes \cH^{-a-j}(K_1^\bullet))=0$, 
and the statement is proved.
\end{proof}

Let us now state the $\bF_p$--, Witt-- and $\bQ_p$--$S_i$ versions of \autoref{prop: partial_Serre}. 
To prepare the statements, note that the Cartier module structure of $\omega_{Z_n}^\bullet$ induces a Cartier module structure on both $\omega_{Z_n}$ and $K_n^\bullet$. This gives a map of distinguished triangles of Cartier modules. Let tensor the sequences of Cartier operators by $\sF^\vee$, take cohomology, use the projection formula and the identifications we have seen above: we obtain that \autoref{eqn:serre_duality_exact_seq} can be extended in the following diagram with exact rows and $p^{-1}$-linear vertical arrows:
    \begin{equation}\label{eqn:twisted_Cartier_structures}
    \begin{tikzcd} 
    H^{-s-1}(\sF^\vee\otimes K_n^\bullet) \arrow[r] \arrow[from=d]
    & H^{d-s}(\sF^\vee\otimes \omega_{Z_n}) \arrow[r, "\theta^s_n(\sF)"] \arrow[from=d, "C"] &
    H^s(\sF)^\star \arrow[r] \arrow[from=d, "F^\star"] &
    H^{-s}(\sF^\vee\otimes K_n^\bullet ) \arrow[from=d] \\
    H^{-s-a}(F^{*}(\sF)^\vee\otimes K^\bullet_n) \arrow[r] \arrow[from=d]
    & H^{d-s}(F^{*}(\sF)^\vee\otimes \omega_{Z_n}) \arrow[r, "\theta^s_n(F^{*}\sF)"] \arrow[from=d, "C"] &
    H^s(F^{*}\sF)^\star \arrow[r] \arrow[from=d, "F^\star"] &
    H^{-s}(F^{*}(\sF)^\vee\otimes K_n^\bullet ) \arrow[from=d] \\
    \dots & \dots & \dots & \dots 
    \end{tikzcd}
    \end{equation}
We regard each column as a kind of ``twisted" $W_n(k)$-Cartier module structure on the groups of the first row. Similarly, applying $(-)^\star$ we obtain a ``twisted" $W_n(k)$-Frobenius module structure on the duals. We emphasize that these structures are simply obtained by tensoring the Cartier structures of $\omega_{Z_n}^\bullet$, $\omega_{Z_n}$ and $K_n^\bullet$ with $\sF^\vee$. Moreover:
    \begin{enumerate}
        \item Gabber's stabilization (as written in \cite[Lemma 4.4.2]{Baudin_Duality_W_n_Z/pn}) result still applies: along each column, the images in the top row stabilizes. (We may regard the stabilized image as the ``perfection" of the twisted $W_n$-Cartier structure).
        \item By duality for finite $W_n(k)$-modules, the stabilized image is trivial if and only if the Frobenius operator on the dual is nilpotent. 
        Let us note that the twisted Frobenius structure
            $$H^s(\sF)\overset{F}{\longrightarrow}
            H^s(F^*\sF) \overset{F}{\longrightarrow} \dots$$
        is also obtained by taking cohomology of the sequence
            $$W_n\sO_X\otimes\sF\to 
            F_* W_n\sO_X\otimes\sF \cong F_*(F^*\sF)
            \rightarrow \dots$$
        \item The kernel $Q$ and cokernel $T$ of $\theta^s_n(\sF)$ inherit a natural twisted Cartier structure from the diagram. We say that the duals $Q^\star$ or $T^\star$ are trivial (resp.\ $p^e$-torsion) up to Frobenius nilpotence if their Frobenius operator (resp.\ the restrictions of the Frobenius to $p^eQ^\star$ and $p^eT^\star$) is nilpotent.
    \end{enumerate}


\begin{proposition}\label{prop: partial_Serre_Fp}
Assume that $Z$ is $\bF_p$--$S_i$ for some $i\geq 1$. Then,
    \begin{enumerate}
        \item $\theta^s_1(\sF)^\star$ is an isomorphism up to Frobenius nilpotence for all $s<i-1$, and
        \item $\theta^{i-1}_1(\sF)^\star$ is injective up to Frobenius nilpotence. \hfill \qedsymbol
    \end{enumerate}
\end{proposition}

\begin{proposition}\label{prop: partial_Serre_Witt}
Assume that $Z$ is Witt--$S_i$ for some $i\geq 1$. Then there exists $e\geq 1$ such that for all $n\geq 1$ and all locally free $\sO_{Z_n}$-modules $\sF$,
    \begin{enumerate}
        \item $\theta^s_n(\sF)^\star$ is an isomorphism up to $p^e$-torsion for all $s<i-1$, and
        \item $\theta^{i-1}_n(\sF)^\star$ is injective up to $p^e$-torsion. \hfill \qedsymbol
    \end{enumerate}
\end{proposition}

\begin{proposition}\label{prop: partial_Serre_Qp}
Assume that $Z$ is $\bQ_p$--$S_i$ for some $i\geq 1$. Then there exists $e\geq 1$ such that for all $n\geq 1$ and all locally free $\sO_{Z_n}$-modules $\sF$,
    \begin{enumerate}
        \item for all $s<i-1$, the kernel and cokernel of
        $\theta^s_n(\sF)^\star$ are $p^e$-torsion up to Frobenius nilpotence, and
        \item the kernel of $\theta^{i-1}_n(\sF)^\star$ is $p^e$-torsion up to Frobenius nilpotence.
    \end{enumerate}
\end{proposition}

We only prove the $\bQ_p$-case, and we leave the details of the other two cases to the reader.

\begin{proof}[Proof of \autoref{prop: partial_Serre_Qp}]
It suffices to show that for appropriate values of $s$, one or two of the outer columns of \autoref{eqn:twisted_Cartier_structures}, after multiplication by some $p^e$, become nilpotent twisted Cartier module for every $n\geq 1$.

As in the proof of \autoref{prop: partial_Serre}, we look at the spectral sequences
        \begin{equation}
        H^{j}(Z_n, \sF^\vee \otimes\cH^{-a-j}(K_n^\bullet)) 
        \Longrightarrow H^{-a}(Z_n,\sF^\vee \otimes K_n^\bullet).
        \end{equation}
The cohomology sheaves $\cH^{-a-j}(K_n^\bullet)$ inherit Cartier module structures from $\omega_Z^\bullet$. By \autoref{cor:Serre_cond_with_supports}, there exists $e\geq 1$ such that for any $n\geq 1$, when $a+j<d$ the crystalline support of $p^e\cH^{-a-j}(K_n^\bullet)$ has dimension $\leq a+j-i$. This means that we have an exact sequence of $W_n$-Cartier modules
    $$0\to \sN_{-a-j,n}\to p^e\cH^{-a-j}(K_n^\bullet)\to 
    \sQ_{-a-j,n}\to 0$$
where the support of $\sN_{-a-j}$ has dimension $\leq a+j-i$, and where $\sQ_{-a-j,n}$ is nilpotent, cf.\ \autoref{rmk:crys_supp_closed}. Now tensor this sequence by $\sF^\vee$ and use the projection formula to obtain an exact sequence of ``twisted" $W_n$-Cartier modules: the support and the nilpotence properties remain true. So when $a<i$, by Grothendieck vanishing we obtain that
        $$p^eH^j(Z_n, \sF^\vee \otimes \cH^{-a-j}(K_n^\bullet))
        \cong H^j(Z_n,\sF^\vee \otimes\sQ_{-a-j,n})$$
is a nilpotent twisted Cartier module. It follows that when $s<i-1$, the duals of the kernel and cokernel of $\theta^s_n(\sF)$ are $p^e$-torsion up to Frobenius nilpotence; and when $s=i-1$, its cokernel is $p^e$-torsion up to Frobenius nilpotence.
\end{proof}

\subsection{Cone examples}\label{section:examples}

We consider cones to give several (non-)examples of the notions introduced above. See also \cite[Example 3.10]{BBK} for some computations with cones.

Let us fix some notations for the sub-section. Let $X$ be a projective integral $k$-scheme of finite type and dimension $d\geq 2$, with an ample line bundle $\mathscr{L}$. 
We let 
$$Y=\Spec \bigoplus_{m\geq 0}H^0(X,\mathscr{L}^m)$$ be the affine cone over $(X,\mathscr{L})$, with vertex $\upsilon \in Y$.

\begin{lemma}\label{lemma:basic_properties_cones}
With the notation as above:
    \begin{enumerate}
        \item $X$ is $S_2$ up to finite universal homeomorphism if and only $Y$ is so;
        \item $X$ is $S_i$ if and only if $Y$ is $S_i$ away from its vertex.
    \end{enumerate}
\end{lemma}
\begin{proof}
Let $\mathcal{Y}\to X$ be the relative spectrum of the $\sO_X$-algebra $\bigoplus_{m\geq 0}\mathscr{L}^{m}$: it is an $\bA^1$-bundle. It has a section $X^-$ given by the ideal $\bigoplus_{m>0}\mathscr{L}^{m}$, and the natural morphism $\mathcal{Y}\to Y$ restricts to an isomorphism $\mathcal{Y}\setminus X^-\cong Y\setminus\{\upsilon\}=Y^*$. 
The second statement follows.

To prove the first statement, assume first that $Y$ is $S_2$ up to universal homeomorphism. Then $\mathcal{Y}\setminus X-\cong Y^*$ also is, and as it is a $\mathbb{G}_m$-bundle over $X$ we obtain (using for example \autoref{Hartogs_for_weakened_S_2} and \autoref{lem:descent_and_ascent}) that $X$ is $S_2$ up to universal homeomorphism. 
Conversely, assume that the $S_2$-fication $X'\to X$ is a finite universal homeomorphism. Let $\mathscr{L}'$ be the pullback of $\mathscr{L}$, and $Y'$ be the affine cone over $(X',\mathscr{L}')$. Then there is an induced finite universal homeomorphism $Y'\to Y$, and it suffices to show that $Y'$ is $S_2$. So we may assume that $X$ is $S_2$; by the previous paragraph, we know that $Y$ is $S_2$ away from its vertex. Let $f\in H^0(Y^*,\sO_{Y^*})$: under the isomorphism $Y^*\cong \mathcal{Y}\setminus X^-$ it corresponds to an element of
    $$H^0(\mathcal{Y}\setminus X^-,\sO_\mathcal{Y})
    =\bigoplus_{m\in \bZ} H^0(X,\mathscr{L}^m)=
    \bigoplus_{m\geq 0}H^0(X,\mathscr{L}^m)=H^0(Y,\sO_Y),$$
where we have used $H^0(X,\mathscr{L}^m)=0$ if $m<0$ since $\mathscr{L}$ is ample. As $Y$ is affine we have $H^1_v(\sO_{Y,\upsilon})=H^1_v(H^0(Y,\sO_Y))\otimes \sO_{Y,\upsilon}$, and so we have proved that $Y$ is $S_2$ at its vertex as well.
\end{proof}

Given $n\geq 1$, we let $X_n=W_nX$ and $\underline{\mathscr{L}}_n$ be the Teichmüller lift of $\mathscr{L}$ to $X_n$ (cf.\ \autoref{section:Witt_and_cones}).

\begin{proposition}\label{prop:var_Serre_cond_for_cones_I}
With the notation as above, let $\dim X+1\geq i\geq 1$
Then:
    \begin{enumerate}
        \item $Y$ is $\bF_p$-$S_i$ if and only if $X$ is $\bF_p$-$S_i$ and
        the Frobenius action on $H^j(X, \mathcal{O}_X)$ is nilpotent for $0 < j <i-1$. 
        
        \item $Y$ is $\bQ_p$-$S_i$ if and only if $X$ is $\bQ_p$-$S_i$ and $H^j_\text{ét}(X_{\overline{k}},\bQ_p)=0$ for every $0<j<i-1$.
    \end{enumerate}
\end{proposition}

\begin{remark}
The argument of \autoref{lemma:Qp_cohom_via_Witt_cohom} shows that in the situation of \autoref{prop:var_Serre_cond_for_cones_I}, $Y$ is $\bF_p$-$S_i$ if and only if $X$ is $\bF_p$--$S_i$ and $H^j_\text{ét}(X_{\overline{k}},\bF_{p})=0$ for $0<j<i-1$. 
\end{remark}
\begin{proof}
The statement is empty when $i=1$, while the case $i=2$ follows from \autoref{lemma:basic_properties_cones} and \autoref{Hartogs_for_weakened_S_2}, so let us assume that $i>2$.
We start by reducing the proposition to statements about local cohomology at the vertex. 
Since $Y^*\cong \sY\setminus X^-$ is a $\mathbb{G}_m$-bundle over $X$, it follows from \autoref{lem:descent_and_ascent} that $Y^*$ is $\bF_p$--$S_i$ (resp.\ $\bQ_p$--$S_i$) if and only if $X$ satisfies the same property. So we may assume that $X$ is $\bF_p$--$S_i$ (resp.\ $\bQ_p$--$S_i$), and 
it suffices to show that: 
the local cohomology groups $H^{j+1}_\upsilon(\sO_{Y,\upsilon})$ (resp.\ 
$H^{j+1}_\upsilon(W_n\sO_{Y,\upsilon})$) are Frobenius-nilpotent 
(resp.\ $p^e$-torsion up to Frobenius nilpotence for some $e\geq 1$ independent of $n$) for every $0<j<i-1$,
if and only if the given conditions on the $\sO_X$-- (resp.\ $\bQ_p$--)cohomology of $X$ are satisfied. 

Recall the description of the local cohomology groups of $W_nY$ at its vertex given in \autoref{prop:local_cohom_at_vertex}: for $j\geq 1$,
        \begin{equation}\label{eqn:local_cohom}
        H^{j+1}_\upsilon(W_n\sO_{Y,\upsilon})
        \cong 
        \bigoplus_{(m,a)\in \Lambda_n} H^j(X_{n-a},\underline{\mathscr{L}}^m_{n-a}).
        \end{equation}
Here $\Lambda_n\subset \bZ^2$ is the set of pairs $(m,a)$ such that: either $n>a>0$ and $m\in \bZ$ is prime to $p$; or $a=0$ and $m\in \bZ$. 

There is no mystery about the $W_n(k)$-structure of the group \autoref{eqn:local_cohom}. The action of Frobenius stems from the natural maps
        $$W_{n-a}\sO_X\otimes \underline{\mathscr{L}}_{n-a}^m
        \to F_*W_{n-a}\sO_X\otimes \underline{\mathscr{L}}_{n-a}^m=
        F_*F^*(\underline{\mathscr{L}}_{n-a}^m)=F_*\underline{\mathscr{L}}_{n-a}^{mp}
        \expl{\longrightarrow}{if $a>0$} 
        \underline{\mathscr{L}}_{n-a+1}^m$$
where the last arrow is the one from \autoref{cor:identitication_Serre_sheaves}. In any case, this action factors through $H^j(X_{n-a},\underline{\mathscr{L}}_{n-a}^{mp})$: in this way we recover the ``twisted" Frobenius structure on $H^j(X_{n-a},\underline{\mathscr{L}}^m_{n-a})$ that we considered in \autoref{section:partial_serre_duality}. 

As $\underline{\mathscr{L}}_{n-a}$ is ample (\autoref{cor:Teich_lift_preserves_ample}), by Serre vanishing we see that $F$ acts nilpotently on the sub-group of \autoref{eqn:local_cohom} indexed by those $(m,a)$ with $m>0$, regardless of the assumptions on the cohomology of $X$. 

Now assume that $X$ is $\bF_p$--$S_i$: then we only care about $n=1$. To deal with the terms with $m<0$, we use \autoref{prop: partial_Serre_Fp}: for $j<i-1$ the group $H^j(X,\mathscr{L}^m)$ is isomorphic, up to Frobenius nilpotence, to
$H^{d-j}(X,\mathscr{L}^{-m}\otimes \omega_X)^\star$ where $d=\dim X$. Moreover, under this duality the Frobenius action takes $H^{d-j}(X,\mathscr{L}^{-m}\otimes \omega_X)^\star$ to $H^{d-j}(X,\mathscr{L}^{-mp}\otimes \omega_X)^\star$. Thus by Serre vanishing again, we deduce that the Frobenius action on the sub-group of \autoref{eqn:local_cohom} (with $n=1$) indexed by $(m,a)$ with $m<0$, is nilpotent. So up to Frobenius nilpotence only the terms with $m=0$ remain, and we get the condition of the statement.

The case where $X$ is $\bQ_p$--$S_i$ is similar: using \autoref{prop: partial_Serre_Qp} we see that for some $e\geq 1$ independent on $n$, the terms indexed with $m<0$ are $p^e$-torsion up to Frobenius nilpotence (although the nilpotence index might depend on $n$). So up to $p^e$-torsion and Frobenius nilpotence, only the terms with $m=0$ remain in \autoref{eqn:local_cohom}. We apply \autoref{lemma:Qp_cohom_via_Witt_cohom} to conclude.
\end{proof}

Since we do not even know whether the Witt--$S_i$ condition ascends or descends smooth morphisms, we content ourselves with the following statement:

\begin{proposition}\label{prop:var_Serre_cond_for_cones_II}
With the notation as above, let $\dim X+1\geq i\geq 1$ and assume that $X$ is $S_i$. Then $Y$ is Witt-$S_i$ if and only if $H^j(X,W\sO_{X,\bQ})=0$ for every $0<j<i-1$.
\end{proposition}
\begin{proof}
As before, we may assume that $i>2$.
Using \autoref{lemma:basic_properties_cones} and \autoref{lem: implication_various_S_i}, we see that it suffices to show that
there exists $e\geq 1$ such that: for every $n\geq 1$ and $j<i-1$, the group $H^{j+1}_\upsilon(W_n\sO_{Y,\upsilon})$ is $p^e$-torsion. We use the decomposition \autoref{eqn:local_cohom}.

We are looking at the cohomology groups $H^j(X_n,\underline{\mathscr{L}}_{n}^m)$ where either $n=1$ and $m\in \bZ$, or $n>1$ and $m\in \bZ$ is prime to $p$. When $n=1$ the cohomology groups are $p$-torsion in any case, so we may assume that $m$ is always prime to $p$.

To discard the groups with $m>0$ from consideration, we argue as follows. As explained in \autoref{cor:identitication_Serre_sheaves}, for every $n\geq 1$ and $l\in \bZ$ we have an exact sequence
        \begin{equation}\label{eqn:fund_seq_Teich_lifts}
	    0\to F_*\underline{\mathscr{L}^{pl}}_{n-1}
        \to \underline{\mathscr{L}}^l_n
        \to \underline{\mathscr{L}}_1^l \to 0.
	    \end{equation}
Let $m_0>0$ be such that $H^j(X,\mathscr{L}^{m})=0$ for every $m\geq m_0$ and $j>0$. Then, if $e\geq 1$ is such that $m_0<p^e$, we claim that 
$H^j_{n,m}=H^j(X_{n},\underline{\mathscr{L}}^m_{n})$ is $p^e$-torsion for any $n\geq 1$, $j\geq 1$ and $m>0$. 

We prove our claim by descending induction on $m$, uniformly in $n$ and $j$. Suppose first that $m\geq m_0$: then working by ascending induction on $n$ in the exact sequences \autoref{eqn:fund_seq_Teich_lifts}, one finds that $H^j_{n,m}=0$ for $j\geq 1$ and $n\geq 1$. 
Next, assume that $m_0/p^r\leq m < m_0/p^{r-1}$ for some positive integer $r$: we prove that $H^j_{n,m}$ is $p^r$-torsion for every $n\geq 1$ and $j\geq 1$. In fact, if $r=1$ then the long exact sequence of cohomology of \autoref{eqn:fund_seq_Teich_lifts} shows that the restriction map 
$H^j_{n,m}\to H^j_{1,m}$ is an isomorphism of abelian groups for $n,j\geq 1$. As the target is $p$-torsion, so is the source. For $r>1$, the long exact sequence of cohomology of \autoref{eqn:fund_seq_Teich_lifts} gives an exact sequence of abelian groups
		$$H^j_{n-1,pm}\to H^j_{n,m}\to H^j_{1,m}.$$
By induction the term on the left is annihilated by $p^{r-1}$, while the term on the right is $p$-torsion: so the term in the middle is $p^{r}$-torsion, as desired. Since $m>m_0/p^e$ for every positive integer $m$, our claim is proved.

For $m$ negative, we apply \autoref{prop: partial_Serre_Qp} together with Serre vanishing to obtain that there exists $e\geq 1$ and $m_0<0$ such that: $p^eH^j(X_n, \underline{\mathscr{L}}_n^m)=0$ for every $m \leq m_0$ and $0<j<i-1$.
Let $e>0$ be an integer number such that $p^e >|m_0|$. Repeating the same argument as above, we can show that $H^j_{n,m}=H^j(X_{n},\underline{\mathscr{L}}^m_{n})$ is $p^e$-torsion for any $n \geq 1$, $0<j<i-1$ and $m<0$.

So up to $p^e$-torsion, only the terms with $m=0$ remain. We apply \autoref{lemma:p_tors_in_proj_lim} to conclude.
\end{proof}

\begin{remark}
    We mentioned in \autoref{rmk:implications_are_strict} that $\bQ_p$-rationality implies $\bQ_p$-Cohen--Macaulayness (and similarly in the Witt case in dimension at most $3$). In the case of cone singularities, this is particularly apparent: if we assume that $X$ is smooth, then combining \autoref{prop:var_Serre_cond_for_cones_I}, \autoref{prop:var_Serre_cond_for_cones_II}, proper base change for étale sheaves \stacksproj{095T} and its ``birational Witt analogue'' \cite[Theorem 2.4.(1)]{BBE}, we obtain that the following properties hold:
    \begin{itemize}
        \item $Y$ has $\bQ_p$-CM singularities if and only if $H^i_{\et}(X, \bQ_p) = 0$ for all $0 < i < \dim(X)$, while $Y$ is has $\bQ_p$-rational singularities if and only if $H^i_{\et}(X, \bQ_p) = 0$ for all $i > 0$;
        \item $Y$ has Witt-CM singularities if and only if $H^i(Y, W\cO_{Y, \bQ}) = 0$ for all $0 < i < \dim(X)$, while $Y$ is has $W\cO$-rational singularities if and only if $H^i(X, W\cO_{X, \bQ}) = 0$ for all $i > 0$.
    \end{itemize}
\end{remark}

\begin{remark}[Approach via crystalline cohomology]\label{rmk:obstr_via_crys_coh}
Assume that $X$ is smooth and proper over $k$. 
Write $W=W(k)$ and $K=\Frac(W)$.
Then 
$H^i(X,W\sO_{X,\bQ})=0$ if and only if $H^i(X,W\sO_X)\otimes K=0$ \cite[Remark 3.3]{Patakfalvi_Zdanowicz_Ordinary_varieties_with_trivial_canonical_bundle_are_not_uniruled}. The latter group is identified with the part of crystalline cohomology with slopes in $[0,1)$, namely
    $$H^i(X,W\sO_X)\otimes K=
    H^i_\mathrm{crys}(X/K)_{<1}$$
by \cite[(II.3.5.3)]{Illusie_Complexe_de_dR_et_coh_cristalline}, where we set $H^i_\mathrm{crys}(X/K) \coloneqq H^i_\mathrm{crys}(X/W) \otimes K$.

To obtain information about the $\bQ_p$-cohomology, one looks only at the slope $0$ part: it follows from \cite[Corollary 3.8]{Patakfalvi_Zdanowicz_Ordinary_varieties_with_trivial_canonical_bundle_are_not_uniruled} that $H^i_\text{ét}(X_{\overline{k}},\bQ_p)=0$ if and only if $H^i_\mathrm{crys}(X/K)_{=0}$ vanishes. Note that this slope $0$ part detects fixed points of powers of Frobenius in $H^i_\mathrm{crys}(X/K)$ (up to Galois descent from $K \inc \Frac W(\overline{k})$).
\end{remark}

Keeping \autoref{prop:var_Serre_cond_for_cones_I},  \autoref{prop:var_Serre_cond_for_cones_II} and \autoref{rmk:obstr_via_crys_coh} in mind, we go now through several examples.

\begin{example}[Cone over an abelian variety]\label{example:cone_over_abelian_var}
We take $X$ to be an abelian variety of dimension at least 2. 
Note that the vertex of $Y$ is a log canonical center \cite[Lemma 3.1]{kk-singbook}, and that $Y$ is never $S_3$ at the vertex since $H^1(X,\sO_X)\neq 0$.

Recall that $H^j(X,\sO_X)\cong \bigwedge^j H^1(X,\sO_X)$ for any $j\geq 1$, and this is compatible with the Frobenius action.
Therefore, $Y$ is $\bF_p$-CM if and only if the Frobenius action on $H^1(X, \mathcal{O}_X)$ is nilpotent.

Moreover, the $W$-module $H^1_\mathrm{crys}(X/W)$ is free of rank $2d$, and we have $H^j_\mathrm{crys}(X/W)=\bigwedge^j H^1_\mathrm{crys}(X/W)$ for every $j$ as $F$-crystals \cite[II.7.1]{Illusie_Complexe_de_dR_et_coh_cristalline}. 
Note that $H^1_\mathrm{crys}(X/K)_{[0,1)}$ is never trivial, for the end-points of its Newton polygon are the origin and $(2d,d)$, so the slopes cannot all be $\geq 1$.
Hence $Y$ is never Witt-$S_3$.
Moreover, the slope $0$ part of $H^j_\mathrm{crys}(X/K)$ is trivial if and only if the slope $0$ part is trivial in degree one, which is equivalent to the $p$-rank of $X$ being $0$. 
So $Y$ is $\bQ_p$-CM if $X$ has $p$-rank $0$, and otherwise $Y$ is not even $\bQ_p$-$S_3$.
Note that for abelian varieties, having nilpotent Frobenius on $H^1(X, \mathcal{O}_X)$ is equivalent to having $p$-rank 0 (this follows from torsion freeness of the $W(k)$-module $H^{\bullet}_{\mathrm{crys}}(X/W)$).
\end{example}

\begin{example}[Cone over $\bP^1$ times a $K3$ surface]\label{example:cone_over_K3}
Next, let $X$ be a $K3$ surface. 
We have $H^1(X,\sO_X)=0$ by definition, while $H^1(X, \mathscr{L}^m)=0$ for every $m\neq 0$ by \cite[Proposition 3.1]{Huybrechts_Lectures_on_K3}: hence $Y$ is already CM. 
The difference between K3 surfaces of different heights shows up in the degree two cohomology groups. This is irrelevant for the CM properties of the cone over $X$, while it matters for its rationality properties.

On the other hand, if $Z$ is the cone over $X\times\bP^1$, then:
    \begin{enumerate}
        \item $Z$ is $S_3$ but never CM;
        \item $Z$ is Witt-CM if and only if $X$ has height $\infty$ (i.e.\ $X$ is supersingular);
        \item $Z$ is $\bF_p$--CM and $\bQ_p$--CM if and only if $X$ has height $>1$ (i.e.\ $X$ is not ordinary).
    \end{enumerate}
The second equivalence will be exploited for the proof of \autoref{prop:Witt_CM_not_open}. Note that the Künneth formula gives that $H^i(Z, \cO_Z) = 0$ for $i \in \{1, 3\}$ and $H^2(Z, \cO_Z) \neq 0$, so the first claim is clear. Furthermore, we have that $H^1_\mathrm{crys}(X/W)=0$ \cite[II.7.2]{Illusie_Complexe_de_dR_et_coh_cristalline}, so the Künneth formula for crystalline cohomology \cite{Ekedahl_Multiplicative_properties_dRW_complex_II} gives \[ H^2_{\crys}(Z/K) \cong \left(H^2_{\crys}(X/K) \otimes H^0_{\crys}(\bP^1/K)\right) \oplus \left(H^0_{\crys}(X/K) \otimes H^2_{\crys}(\bP^1/K)\right). \]
Since $H^{2i}_{\crys}(\bP^1/K)$ has rank $1$ and slope $i$ for $0 \leq i \leq 1$, we obtain that \[ H^2_{\crys}(Z/K)_{<1} \cong H^2_{\crys}(X/K)_{<1}, \] so we are left to show that the following equivalences:

\begin{enumerate}
    \item $H^2_{\crys}(X/K)_{<1} = 0$ if and only if $X$ has height $\infty$;
    \item $H^2_{\crys}(X/K)_{= 0} = 0$ if and only if $X$ has height $>1$;
    \item the Frobenius action on $H^2(X,\sO_X)$ is nilpotent (equivalently trivial, as this space is one-dimensional) if and only if $X$ has height $>1$.
\end{enumerate}

The first two equivalences follow from \cite[Section II.7.2]{Illusie_Complexe_de_dR_et_coh_cristalline}. The last one follows from \cite[Chapter 18, \S 3.4]{Huybrechts_Lectures_on_K3}.

\end{example}

\begin{example}[Cone over an Enriques surface in char.\ $2$]\label{example:cone_over_Enriques}
Finally, let $X$ be an Enriques surface and assume $p=2$. Recall that $X$ is either \emph{classical}, \emph{singular} or \emph{supersingular}: see \cite[II.7.3]{Illusie_Complexe_de_dR_et_coh_cristalline}. 

As $\Pic^0_{X,\text{red}}=0$ we have $H^1(X,W\sO_X)=0$ (combine Proposition 0.9.10 and (0.10.42) in \cite{CDL_Enriques_I}), so $Y$ is always Witt-CM and $\bQ_p$-CM.

The group $H^1(X,\sO_X)$ is trivial if $X$ is classical. It is isomorphic to $k$ otherwise; $F$ acts bijectively if $X$ is singular, and trivially if $X$ is supersingular. So $Y$ is \emph{not} $\bF_p$-CM if and only if $X$ is singular.
\end{example}

\section{Residues for de Rham--Witt top differential forms and traces for Witt sheaves} \label{s: traces}

In this section, we establish the existence of trace maps at the level of Witt sheaves for finite surjective morphism between snc schemes satisfying some additional hypotheses (see \autoref{prop:trace_maps_snc_schemes}). 

We start by recalling the smooth case. 
Let $Y$ be a smooth separated $k$-scheme of finite type and pure dimension $d$. Recall from \autoref{def: witt-dualising} our definitions of $W_n\omega_Y^\bullet$ and $W_n\omega_Y$ as dualizing complex and dualizing sheaf respectively.
By a result of Ekedahl we have a canonical isomorphism
$W_n\omega_Y^\bullet\cong W_n\Omega_Y^d[d]$
where $W_n\Omega_Y^\bullet$ is the de Rham--Witt complex of $Y$ over $k$ \cite[\S I]{Ekedahl_Multiplicative_properties_dRW_complex_I}.
If $f\colon X\to Y$ is a morphism of schemes, then
there exists a canonical pullback map of differential forms
$W_n\Omega^d_Y\to f_*W_n\Omega^d_X$ \cite[I.1.8]{Illusie_Complexe_de_dR_et_coh_cristalline}.
The following result is classical:

\begin{proposition}\label{prop:trace_maps_classical_case}
Let $f\colon X\to Y$ be a finite surjective morphism of smooth connected $k$-schemes of pure dimension $d$. For any $n\geq 1$, let
$\Tr_{f,n}\colon f_*W_n\sO_X\to W_n\sO_Y$ 
be the dual, with respect to the dualizing sheaf $W_n\Omega_Y^d$, of the pullback of forms
$W_n\Omega_Y^d \to f_*W_n\Omega_X^d$.
Then the maps $\Tr_{f,n}$ are mutually compatible under the maps $R$, $F$ and $V$ as $n$ varies, and each composition
        $$\begin{tikzcd}
            W_n\sO_Y \arrow[r, "f^*"] &
            f_*W_n\sO_Y \arrow[r, "\Tr_{f,n}"] &
            W_n\sO_Y
        \end{tikzcd}$$
is the multiplication by $\deg(f)$. 
\end{proposition}
\begin{proof}
See for example \cite[Definition II.1.2.1 and Proposition II.4.2.9]{Gros_Classes_de_Chern_et_classes_de_cycles_en_coho_de_hodge_witt_log}.
\end{proof}

We call the maps $\Tr_{f,n}$ the \emph{trace maps} associated to $f$.
We generalize the construction of such trace maps to well-chosen morphisms $f\colon T =\bigcup_i T_i\to S=\bigcup_j S_j$ of snc schemes. The idea is to glue the pullback of differentials forms of each $X_i\to Y_j$ together, and then to apply Grothendieck duality. 
Of course, such an extension of pullback of differential forms does not always exist, and the essential subtleties already appear in the case $n=1$ and for 1-dimensional non-normal schemes $S$: the following examples motivate the hypothesis and the proof of \autoref{prop:trace_maps_snc_schemes}.

\begin{example}[Normalization of the node]\label{example_disconnected_trace}
Let $k$ be a field and $S=\Spec k[u,v]/(uv)$. 
Its irreducible components are $S_1=V(v)\cong \bA^1_{\bar{u}}$ and $S_2=V(u)\cong \bA^1_{\bar{v}}$: here $\bar{u}$ denotes the restriction of $u$, etc. 
Let us describe the canonical sheaf of $S$: the description we give is well-known, especially as we deal with nodal curve singularities, see for example \cite[IV, \S 3, n.9]{Serre_Algebraic_groups_and_class_fields}. The dualizing complex of $S$ is quasi-isomorphic to the line bundle $\omega_S\cong \sO_S\cdot \xi$, where $\xi$ is the Poincaré residue of the $2$-form $\frac{1}{uv}du\wedge dv$ to $S$. Let us apply Grothendieck duality, i.e.\ $\cR\sHom(-,\omega_S)$, to the exact sequence
        $$0\to \sO_S\overset{\iota}{\longrightarrow} \sO_{S_1}\oplus \sO_{S_2}
        \overset{\delta}{\longrightarrow} k\to 0$$
where $\iota(f(u,v))= (f(\bar{u},0), f(0,\bar{v}))$ and $\delta(g,h)=g(0)-h(0)$. By considering $k$ as the push-forward of the structure sheaf of the origin $S_{12}$, we obtain 
        \begin{equation}\label{eqn:dual_sheaf_nodal_sing}
        0\to \bigoplus_{i=1,2}\omega_{S_i}
        \overset{\mathbb{D}(\iota)}{\longrightarrow} \omega_S 
        \to \omega_{S_{12}} \to 0,
        \end{equation}
where we have used duality for finite morphisms to write down
$\cR\sHom(\sO_{S_i},\omega_S)=\omega_{S_i}[0]$ and
$\cR\sHom(\sO_{S_{12}},\omega_S)=\omega_{S_{12}}[-1]$.
The map $\mathbb{D}(\iota)$ can be understood as follows: we have $\xi|_{S_1}=\frac{1}{\bar{u}}d\bar{u}$ and 
$\xi|_{S_2}=-\frac{1}{\bar{v}}d\bar{v}$, so $\omega_S$ can be regarded as the sub-sheaf of 
$\omega_{S_1}(S_{12})\oplus \omega_{S_2}(S_{12})$ of those pairs of rational $1$-forms with opposite residues at $S_{12}$, in other words the pairs
        $$\left(\frac{f}{\bar{u}}d\bar{u},\ 
        \frac{g}{\bar{v}}d\bar{v}\right), \quad f\in k[\bar{u}], \ g \in k[\bar{v}], \quad
        \text{with }f(0)+g(0)=0.$$
Under this identification, $\mathbb{D}(\iota)$ is the inclusion of the pairs of regular $1$-forms (and they have no compatibility condition to satisfy). Its cokernel is the $k$-vector space generated by the class of $(\bar{u}^{-1}d\bar{u}, -\bar{v}^{-1}d\bar{v})$, and the $k$-linear isomorphism $\omega_{S_{12}}\cong k$ is obtained by sending that class to the element $1$. 

This description shows that we can recover the exact sequence \autoref{eqn:dual_sheaf_nodal_sing} starting with the two exact sequences for $i=1,2$
        $$0\to \omega_{S_i}\to \omega_{S_i}(S_{12})
        \overset{\mathscr{P}}{\longrightarrow}
        \omega_{S_{12}}\to 0,
        \quad \mathscr{P}=\text{Poincar\'{e} residue},$$
and the compatibility condition defining $\omega_S$ inside $\bigoplus_i \omega_{S_i}(S_{12})$.

Now consider the normalization $\nu\colon S_1\sqcup S_2\to S$, induced by the map
        $$k[u,v]/(uv)\to k[\bar{u}]\oplus k[\bar{v}],
        \quad f(u,v)\mapsto (f(\bar{u},0),\ f(0,\bar{v})).$$
We have, as pull-back of rational differential forms, that
        $$\nu^*(\xi)=(\xi|_{S_1},\xi|_{S_2})=(\bar{u}^{-1}d\bar{u}, \bar{v}^{-1}d\bar{v}),$$
which belongs to $\bigoplus_i \omega_{S_i}(S_{12})$ but not to $\omega_{S_1}\oplus\omega_{S_2}$. So, there is no natural pullback map of differentials along the normalization of $S$.
\end{example}

\begin{example}[Morphism of nodes]\label{example:gluing_traces}
We keep the notation of the previous example. Let $T=\Spec k[x,y]/(xy)$ and $\varphi\colon T\to S$ be the morphism given by
$u=x^{n_1}$ and $v=y^{n_2}$ for some integers $n_1,n_2\geq 1$.

Let us write $T_1=V(y)\cong \bA^1_{\bar{x}}$ and $T_2=V(x)\cong \bA^1_{\bar{y}}$ so that $\varphi$ induces $\varphi_i\colon T_i\to S_i$ for $i=1,2$.
The pull-back maps on differential forms on these components are given by
        $$\varphi_1^*(g\cdot d\bar{u})
        =n_1\bar{x}^{n_1-1}\varphi_1^*(g)\cdot d\bar{x}, \quad 
        \varphi_2^*(h\cdot d\bar{v})
        =n_2\bar{y}^{n_2-1}\varphi_2^*(h)\cdot d\bar{y}.$$
Let us try to glue these maps together. We described $\omega_S$ in the previous example; a similar description holds for $\omega_T$.
The pullback maps $\varphi_i^*\colon \omega_{S_i}\to \varphi_*\omega_{T_i}$ extend to $\phi_i^*\colon \omega_{S_i}(S_{12})\to \varphi_*\omega_{T_i}(T_{12})$ as, for example,
    $$\varphi_1^*\left( 
    \frac{1}{\bar{u}}d\bar{u}
    \right)=
    \frac{n_1\bar{x}^{n_1-1}}{\bar{x}^{n_1}}d\bar{x}=
    \frac{n_1}{\bar{x}}d\bar{x}.$$
Now consider the following commutative square:
        $$\begin{tikzcd}
        \bigoplus_{i}\omega_{S_i}
        \arrow[r, hook, "\mathbb{D}(\iota_S)"] 
        \arrow[d, "\bigoplus_i \varphi_i^*" left]
        & \omega_S 
        \arrow[d, "(\bigoplus_i\phi_i^*)|_{\omega_S}"]
        \\
        \bigoplus_{i}\varphi_*\omega_{T_i}
        \arrow[r, hook, "\mathbb{D}(\iota_T)"] 
        & \bigoplus_i \varphi_*\omega_{T_i}(T_{12}).
        \end{tikzcd}$$
We see that in order to extend $\varphi_1^*$ and $\varphi_2^*$ into $\varphi^*\colon \omega_S\to \varphi_*\omega_T$, it is necessary and sufficient that $(\bigoplus_i\phi_i^*)|_{\omega_S}$ takes its values in $\omega_T$. Now:
    $$\left(\bigoplus_i\phi_i^*\right)\left(
    \frac{1}{\bar{u}}d\bar{u}, \frac{-1}{\bar{v}}d\bar{v}
    \right)=
    \left(\frac{n_1}{\bar{x}}d\bar{x}, \frac{-n_2}{ \bar{y}}d\bar{y}\right),$$
so assuming that $n_1$ and $n_2$ are invertible in $k$ it follows that $(\bigoplus_i\phi_i^*)|_{\omega_S}$ sends $\omega_S$ to $\varphi_*\omega_T$ if and only if $n_1=n_2$. 

If exactly one of the $n_i$ is divisible by $p$ then we cannot extend. But if both $n_1$ and $n_2$ are divisible by $p$, then both pullbacks of differentials $\varphi_i^*$ are zero, so we can trivially extend them into the zero map $\omega_S\to \varphi_*\omega_T$. As one can guess, we recover a non-degenerate picture if we pass to $\varphi\colon W_nT\to W_nS$ for $n$ such that $n_1$ and $n_2$ are not zero in $W_n(k)$, and we will see in \autoref{prop:trace_maps_snc_schemes} that the existence of an extension $W_n\omega_S\to \varphi_*W_n\omega_T$ for every $n$ is equivalent to $n_1=n_2$.
\end{example}

\begin{remarks}
\begin{enumerate}
    \item Note that $\varphi\colon T\to S$ is flat if and only if $n_1=1=n_2$ (if, say, $n_1>1$, then $x\varphi^*(v)=0$ but $x$ is not divisible by $\varphi^*(u)=x^{n_1}$). So flatness is a stronger condition than the existence of an extension. 

    \item \autoref{example:gluing_traces} is about curves over a field $k$, but we obtain the codimension one case by replacing $k$ with a regular local ring $A$ essentially of finite type over $k$. Then the analysis is exactly the same, after replacing $\frac{1}{uv}du\wedge dv$ by $\frac{1}{uv}du\wedge dv\wedge \zeta$ where $\zeta$ is a generator of the dualizing line bundle $\omega_{A}$, and replacing $\omega_{S_i}(S_{12})$ by $\Omega^d_{S_i}(\log S_{12})$, etc.

    \item The comparison of pullbacks of logarithmic differential forms is easy to generalize to Witt differentials once \autoref{Poincare_residue} is in place. On the other hand, the precise identification of $\omega_S$ as a sub-sheaf of $\bigoplus_i\omega_{S_i}( S_{12})$ using polar residues does not generalize well, and we will use a slightly different argument (see \autoref{lemma:preparation_for_traces_II} below).
\end{enumerate}
\end{remarks}

The next example is a variation of \autoref{example:gluing_traces}, which shows that we have some flexibility on the topology of the source. 

\begin{example}
Let $S$ be $\Spec k[u,v]/(uv)$, and let $T'=\Spec k[x,y]/(xy(y-1))$ with $\varphi'\colon T'\to S$ induced by $u=x^{n}$ and $v=y^m(y-1)^{m'}$. Then $T'=T'_1\cup T'_2\cup T'_3$ with $T'_1=V(x)\cong \bA^1_{\bar{y}}$, $T'_2=V(y)\cong \bA^1_{\bar{x}}$ and $T'_3=V(y-1)$. Moreover $\varphi'(T_1')=S_2$ and $\varphi'(T'_2)=S_1=\varphi'(T'_3)$. Extending the induced pullback of differentials is a local question above $S_{12}=\mathbf{0}$: so writing $T'_{1} \cap T'_2=\mathbf{0}'_2$ and $T'_{1} \cap T'_3=\mathbf{0}'_3$, by following the method of \autoref{example:gluing_traces} we are lead to consider the map
        $$\omega_{S,\mathbf{0}}\longrightarrow
        \big( \omega_{T_1'}(T_{12}')\oplus \omega_{T_2'}(T_{12}')
        \big)_{\mathbf{0}'_2}
        \oplus 
        \big( \omega_{T_1'}(T_{13}')\oplus \omega_{T_3'}(T_{13}')
        \big)_{\mathbf{0}'_3}$$
The extension problem has a solution if the image is contained in
$\omega_{T',\mathbf{0}'_2}\oplus \omega_{T',\mathbf{0}'_3}$.
By working on one summand at the time it is sufficient to consider separately $\mathbf{0}'_2$ and $\mathbf{0}'_3$: in this sense, the extension problem is also local on the source. 

Let us illustrate the computation at $\mathbf{0}'_2$. We must pullback $\bar{u}^{-1}d\bar{u}$ to $T'_2$ and $-\bar{v}^{-1}d\bar{v}$ to $T_1'$, and compare the residues at $\mathbf{0}'_2$. On the one hand,
    $$\frac{1}{\bar{u}}d\bar{u}=\frac{n}{\bar{x}}d\bar{x} \quad 
    \text{with residue at the pole equal to }n.$$
On the other hand, writing $\eta=(\bar{y}-1)^{m'}\in \sO_{T_1',\mathbf{0}'_2}^\times$, we have
        $$\frac{-1}{\bar{v}}d\bar{v}=
        \frac{-m}{\bar{y}}d\bar{y}-\eta^{-1}d\eta
        \quad \text{with residue at the pole equal to }-m.$$
So the extension condition at $\mathbf{0}'_2$ is $n=m$ (outside of degenerate cases where the characteristic divides $n$ and $m$), and the situation of $\mathbf{0}'_3$ is similar (i.e\. the extension condition is $n=m'$).
\end{example}

With these examples in mind, we are ready to discuss the general existence statement of trace maps \autoref{prop:trace_maps_snc_schemes}.
First, we need to recall the properties of Poincaré residues for Witt differentials and short exact sequences for Witt differentials on snc schemes.

\begin{construction}[Poincaré residues on $W_nX$]\label{Poincare_residue}
    Given a smooth scheme $X$ of pure dimension $d$ with a reduced \emph{smooth} divisor $D$, we denote by $W_n\Omega^i_X(\log D)$ the $i$-th piece of the logarithmic de Rham complex for the standard log structure on $X$ associated to $D$ (see \cite{Matsuue_Relative_de_Rham_Witt_cohomology}).
    
    Let $W_n\sI_D$ be the ideal of $W_nD$ inside $W_nX$. Let us take the Grothendieck dual of
    $W_n\sI_D\hookrightarrow W_n\sO_X\twoheadrightarrow W_n\sO_D$. We have 
    $\cR\sHom(W_n\sI_D, W_n\Omega^d_X)=W_n\Omega^d_X(\log D)[0]$ by \cite[Theorem 9.3]{Ren_Rulling_Duality_for_Hodge-Witt_with_modulus}, as explained in \cite[Remark 2.2.14]{Bau25}. Since $D$ is smooth, by finite duality we get
    $\cR\sHom(W_n\sO_D, W_n\Omega^d_X)=W_n\Omega^{d-1}_D[-1]$. Hence we obtain the exact sequence
        \begin{equation}\label{eqn:Witt_Poincaré_residue}
        \begin{tikzcd} 
        0\arrow[r] & 
        W_n\Omega^d_X \arrow[r, "\alpha"] & W_n\Omega^d_X(\log D) \arrow[r, "\res"] &
        W_n\Omega_D^{d-1}\arrow[r] & 0
        \end{tikzcd}
        \end{equation}
    which we refer to as the \emph{Poincaré residue exact sequence} for $W_nD\hookrightarrow W_nX$.
 
    We can describe the isomorphism $\coker(\alpha)\cong W_n\Omega^{d-1}_D$ explicitly, locally on $W_nX$. Let $x$ be a local function for which $D=(x=0)$. In \cite[Section 8.2]{Matsuue_Relative_de_Rham_Witt_cohomology} and more precisely in Lemma 8.4 of \emph{ibid.}, it is explained that there is a well--defined isomorphism 
        $$W_n\Omega^{d - 1}_D \overset{\sim}{\longrightarrow} \coker(\alpha),
        \quad 
        \widetilde{\omega}\mapsto  \omega \wedge d\log([x]) \text{ modulo } W_n\Omega^d_X,$$
    where $\omega \in W_n\Omega_X^{d - 1}$ denotes any lift of $\widetilde{\omega}$ and $[x] = (x, 0, \dots, 0) \in W_n\cO_X$ denotes the Teichmüller lift of $x$ (this isomorphism is independent of the chosen local equation $x$ of $D$). This shows in particular that any element in $W_n\Omega^d_X(\log D)$ can locally be written as $\omega_1 + \omega_2 \wedge d\log([x])$ with $\omega_1 \in W_n\Omega^d_X$ and $\omega_2 \in W_n\Omega^{d - 1}_X$, and that
            $$\res\left( \omega_1 + \omega_2 \wedge d\log([x])\right)=
            \omega_2|_D.$$
\end{construction}

\begin{lemma}\label{lemma:preparation_for_traces_II}
Let $X$ be an equidimensional snc finite type separated $k$-scheme, whose strata of codimension $\geq 2$ are empty. Then we have compatible short exact sequences for every $n\geq 1$:
        \begin{equation}\label{eqn:Witt_differentials}
            0\to \bigoplus_i W_n\Omega^d_{X_i}
        \to W_n\omega_X
        \to \bigoplus_{i<j}W_n\Omega^{d-1}_{X_{ij}}
        \to 0,
        \end{equation}
where $d=\dim X$, the $X_i$s are the irreducible components of $X$, and $X_{ij}=X_i\cap X_j$.

Furthermore, fix two indices $i\neq j$ such that $X_{ij}$ is not empty and consider in the derived category $D(W_n\sO_X)$ the map $W_n\Omega^{d-1}_{X_{ij}}[-1]\to W_n\Omega^d_{X_i}$ induced by the exact sequence \autoref{eqn:Witt_differentials}. Then, as an element of $\Ext^1(W_n\Omega^{d-1}_{X_{ij}},W_n\Omega^d_{X_i})$, this corresponds to the Poincaré residue exact sequence
\autoref{eqn:Witt_Poincaré_residue} for $W_nX_{ij}\hookrightarrow W_nX_i$.
\end{lemma}
\begin{proof}
By assumptions on $X$, the components $X_i$ and $X_{ij}$ are regular, and for every point $x\in X$ there are at most two components $X_i$s containing $x$. Thus we have an exact sequence
        \begin{equation}\label{eqn:structure_sheaf_snc}
        0\to \sO_X\overset{\iota}{\longrightarrow} 
        \bigoplus_i \sO_{X_i} \overset{\delta}{\longrightarrow} 
        \bigoplus_{i<j}\sO_{X_{ij}} \to 0
        \end{equation}
where $\iota$ is the sum of restrictions onto components, and $\delta$ is the difference of the restrictions (see the proof of \cite[Lemma 10.21]{kk-singbook}).
For any $n\geq 1$ this induces a sequence of $W_n\sO_X$-modules
    $$0\to W_n\sO_X\overset{\iota}{\longrightarrow} 
    \bigoplus_i W_n\sO_{X_i} \overset{\delta}{\longrightarrow} 
    \bigoplus_{i<j} W_n\sO_{X_{ij}} \to 0,$$
which component-wise is just the previous one. In particular it is still exact. Now, since $X$ is Cohen--Macaulay, $W_nX$ is Cohen--Macaulay by \autoref{lemma:Sn_preserved_by_Witt}. So $W_n\omega_X^\bullet$ is quasi-isomorphic to $W_n\omega_X[d]$, and thus $\cR\sHom(-,W_n\omega_X)$ is dualizing on $W_nX$. We apply this duality to the above exact sequence. By finite duality and smoothness of the strata we have
    $$\cR\sHom(W_n\sO_{X_i},W_n\omega_X)=
        W_n\Omega^d_{X_i}[0]
    \quad  \text{and} \quad
    \cR\sHom(W_n\sO_{X_{ij}},W_n\omega_X)=
    W_n\Omega_{X_{ij}}^{d-1}[-1].$$
This yields the exact sequences \autoref{eqn:Witt_differentials}. To prove the second assertion, let us go back to the exact sequence \autoref{eqn:structure_sheaf_snc} and notice that we have a map of short exact sequences
        \begin{equation}\label{eqn:structure_sheaf_snc_II}
        \begin{tikzcd}
        0 \arrow[r] & \sO_X \arrow[r] & \sO_{X_i}\oplus \sO_{X_j} \arrow[r] & \sO_{X_{ij}} \arrow[r] & 0 \\
        0 \arrow[r] & 
        \sI_{X_{ij}} \arrow[r] \arrow[u] & 
        \sO_{X_i} \arrow[r] \arrow[u, hook, "\iota_1"] & \sO_{X_{ij}} \arrow[r] \arrow[u, "="] & 0
        \end{tikzcd}
        \end{equation}
where $\iota_1$ is the inclusion of the first summand. As before, this diagram induces a commutative diagram with exact rows
        \begin{equation}\label{eqn:structure_sheaf_snc_III}
        \begin{tikzcd}
        0 \arrow[r] & W_n\sO_X \arrow[r] & W_n\sO_{X_i}\oplus W_n\sO_{X_j} \arrow[r] & W_n\sO_{X_{ij}} \arrow[r] & 0 \\
        0 \arrow[r] & 
        W_n\sI_{X_{ij}} \arrow[r] \arrow[u] & 
        W_n\sO_{X_i} \arrow[r] \arrow[u, hook, "\iota_1"] & W_n\sO_{X_{ij}} \arrow[r] \arrow[u, "="] & 0
        \end{tikzcd}
        \end{equation}
Now we apply Grothendieck duality to \autoref{eqn:structure_sheaf_snc_III} to obtain the commutative diagram with exact rows
        $$\begin{tikzcd}
        0 & 
        W_n\Omega_{X_{ij}}^{d-1} 
        \arrow[d, "="]\arrow[l]  &
        W_n\omega_X \arrow[l] \arrow[d] & 
        W_n\Omega_{X_{i}}^{d}\oplus W_n\Omega_{X_{j}}^{d}
        \arrow[l] \arrow[d, "\pr_1"] & 0 \arrow[l] \\
        0 & W_n\Omega_{X_{ij}}^{d-1} \arrow[l] &
        W_n\Omega_{X_{i}}^{d}(\log X_{ij}) \arrow[l] &
        W_n\Omega_{X_{i}}^{d} \arrow[l] & 0 \arrow[l]
        \end{tikzcd}$$
where $\pr_1$ is the projection onto the first summand. Here we have used that the Grothendieck dual of the bottom row in \autoref{eqn:structure_sheaf_snc_III} is the Poincaré residue exact sequence
for $W_nX_{ij}\hookrightarrow W_nX_i$, as explained in \autoref{Poincare_residue}.
This proves the second assertion.
\end{proof}

We are now ready to prove our extension result for the trace map. The necessity of the first and second conditions below are given by \autoref{example_disconnected_trace} and \autoref{example:gluing_traces} respectively.

\begin{thm}\label{prop:trace_maps_snc_schemes}
    Let $f \colon T \to S$ be a finite surjective morphism of $S_2$ schemes separated of finite type over $k$, which are snc in codimension one.  
    Assume that the following two conditions hold:
    \begin{enumerate}
        \item given points $\eta\in S$ and $\xi\in T$ of codimension one such that $f(\xi)=\eta$, if $\sO_{S,\eta}$ has two branches then so does $\sO_{T,\xi}$ and $f\colon \Spec(\sO_{T,\xi})\to \Spec(\sO_{S,\eta})$ induces a bijection of branches.
        
        \item for any two irreducible components $S_i$, $S_j$ of $S$ with $S_{ij} \neq \emptyset$, there exists an integer $m_{ij} \in \bZ$ such that for any irreducible component $T_l$ of $f^{-1}(S_i)$, the multiplicity of each irreducible component of $f^*S_{ij}$ in $T_l$ is $m_{ij}$; 
    \end{enumerate}
    Then there exist ``trace'' morphisms $f_*W_n\cO_T \to W_n\cO_S$, compatible with $R$, $F$ and $V$, such that the composition $W_n\cO_S \to f_*W_n\cO_T \to W_n\cO_S$ is given, over each connected component of $S$, by the multiplication by an integer that is independent of $n$.
\end{thm}
\begin{remark}
    As a matter of fact, the integer given by \autoref{prop:trace_maps_snc_schemes} has an explicit description (which follows from the proof): given any irreducible component $S_i$ of $S$ and $f^{-1}(S_i) = \bigcup_{j}T_{j}^{(i)}$ with each $T_{j}^{(i)}$  irreducible, then this integer is the sum of the degrees of the finite maps $T_{j}^{(i)} \to S_i$. As a byproduct of our proof, we obtain that this quantity does not depend on the chosen component $S_i$, even though one could of course show this directly. 
    
    We believe that the idea to prove this is best explained through an example: assume that we have $S = S_1 \cup S_2$ snc with $S_{12} \neq \emptyset$, and $T = T_a \cup T_b \cup T_c$ snc, with $T_{ab} \neq \emptyset$, $T_{bc} \neq \emptyset$ and $T_{ab} = \emptyset$. Assume that all these intersections are irreducible, and that $f^{-1}(S_1) = T_a \cup T_c$ and $f^{-1}(S_2) = T_b$ (we suggest to the reader to draw this situation). Set $m \coloneqq m_{12}$. Let $d_{ij}$ be the degree of the morphism $T_i \to S_j$. Our objective is therefore to show that $d_{a1} + d_{c1} = d_{b2}$.

    Let $e$ denote the degree of $T_{ab} \to S_{12}$ and $f$ denote the degree of $T_{bc} \to S_{12}$. Given that $f \colon T_a \to S_1$ satisfies $f^*S_{12} = mT_{ab}$, it is not hard to see that $d_{a1} = me$. Similarly, we obtain that $d_{c1} = mf$. Finally, since $f \colon T_b \to S_2$ satisfies $f^*S_{12} = mT_{ab} + mT_{bc}$, we deduce that $d_{b2} = me + mf$. All and all, we indeed have $d_{b2} = d_{a1} + d_{c1}$. The argument in the general situation follows the same ideas, although the combinatorics become admittedly more cumbersome. 
\end{remark}

\begin{proof}[Proof of \autoref{prop:trace_maps_snc_schemes}]
    We may assume that $S$ is connected. Since $W_n\sO_S$ is $S_2$ by \autoref{lemma:Sn_preserved_by_Witt}, it is enough to construct such a morphism on a big open set of $S$, whence we may assume that both $S$ and $T$ are snc whose strata of codimension $\geq 2$ are empty. We may also assume for the same reason that if $S_i$ and $S_j$ are two connected components of $S$, then any connected component of $S_{ij}$ is irreducible.
    
    Let us construct a morphism $W_n\omega_S \to f_*W_n\omega_T$ and use Grothendieck duality. Let $d = \dim(S) = \dim(T)$. Consider the diagram 
        \begin{equation}\label{eqn:diagram_to_fill_in_II}
        \begin{tikzcd}
        0 \arrow[r]   & \bigoplus_i W_n\Omega^d_{S_i} \arrow[r] \arrow[d, "f^*"]   & W_n\omega_S \arrow[r]      & \bigoplus_{i < j}W_n\Omega^{d - 1}_{S_{ij}} \arrow[r] \arrow[d, "m_{ij} \cdot f^*"] &   0 \\
        0 \arrow[r]   & \bigoplus_r f_*W_n\Omega^d_{T_r} \arrow[r]                 & f_*W_n\omega_T \arrow[r] &   \bigoplus_{r < s}f_*W_n\Omega^{d - 1}_{T_{rs}} \arrow[r]                 & 0,
    \end{tikzcd} 
    \end{equation}
    where the rows are the exact sequences of \autoref{lemma:preparation_for_traces_II} and
    the vertical maps denoted by ``$f^*$'' are the usual pullback of differential forms. Our objective will be to find a morphism $W_n\omega_S \to f_*W_n\omega_T$ making the above diagram commutative. 
    
    Note that if such a morphism exists, then it is necessarily unique. Indeed, if we have two valid choices of maps $W_n\omega_S\to f_*W_n\omega_T$, then their difference descends to an anti-diagonal map
    $\bigoplus W_n\Omega^{d-1}_{S_{ij}}\to \bigoplus f_*W_n\Omega_{T_r}^d$ such that the summand indexed by $(i,j)$ is mapped to the summands indexed by those $r$ satisfying $f(T_r)\subseteq S_i$. 
    Since $W_n\Omega^d_{T_r}$ is dualizing on $T_r$, it is $S_2$ with full support \cite[0AWN]{stacks-project}. Hence, it is torsion-free (\autoref{lemma:equiv_def_torsion_freeness}), and
    $f_*W_n\Omega^d_{T_r}$ is also torsion-free on $S_i$ (\autoref{lemma:push_of_tf_is_tf}). On the other hand, any $S_{ij}$ is generically empty on $S_i$, so it follows from \autoref{lemma:map_to_torsion-free} to any morphism $W_n\Omega^{d-1}_{S_{ij}}\to f_*W_n\Omega^d_{T_r}$ is necessarily zero. This proves the uniqueness property.
    
    Thanks to the uniqueness property, it is enough to construct the map $W_n\omega_S\to f_*W_n\omega_T$ locally on $S$. There are therefore two cases to consider:

    \begin{enumerate}
        \item[(i)] $S$ consists of only one component;
        \item[(ii)] $S$ consists of two components (recall that their intersection is irreducible).
    \end{enumerate}
    In the first case $(i)$ the assertion is immediate, since the map $\bigoplus_i W_n\Omega_{S_i}^d\to W_n\omega_S$ appearing in the first row of \autoref{eqn:diagram_to_fill_in_II} is an isomorphism.
    So let us assume that $S = S_1 \cup S_2$ has exactly two irreducible components, and let $\eta$ denote the generic point of $S_1 \cap S_2$. We set $m \coloneqq m_{12}$. We now reduce to the case where $T$ also has two components. Given $\xi_i \in f^{-1}(\eta)$, take an affine connected open $U_i \inc T$ such that $U_i \cap f^{-1}(\eta) = \xi_i$. By hypothesis, $T$ has two irreducible components $T_1^i$ and $T_2^i$ at $\xi$, and we may assume that $U_i \supseteq T_{12}^i$. Moreover, up to relabeling we have $f(T_1^i) \inc S_1$ and $f(T_2^i) \inc S_2$. For each $i$, assume that we have constructed morphism $\theta_i \colon W_n\omega_S \to f_*W_n\omega_{U_i}$ such that the diagram 
        \begin{equation}\label{eqn:diagram_to_fill_in}
        \begin{tikzcd}
        0 \arrow[r] &  W_n\Omega^d_{S_1} \oplus W_n\Omega^d_{S_2} \arrow[r] \arrow[d, "f^*"]  & W_n\omega_S \arrow[r]  \arrow[d, "\theta_i"]  &   W_n\Omega^{d - 1}_{S_{12}} \arrow[r] \arrow[d, "m \cdot f^*"] &  0 \\
        0 \arrow[r] &  f_*W_n\Omega^d_{T_1^i \cap U_i} \oplus f_*W_n\Omega^d_{T_2^i \cap U_i} \arrow[r]               &   f_*W_n\omega_{U_i} \arrow[r] &   f_*W_n\Omega^{d - 1}_{T^i_{12}} \arrow[r]               &  0
    \end{tikzcd} 
    \end{equation}
    commutes. Then since $U_{ij}=U_i \cap U_j$ contains no codimension one point with two branches (for $i \neq j$), it follows from case $(i)$ that $\theta_i = \theta_j$ on $U_{ij}$. Choose open subsets $V_l\subset T$, not containing any $\xi_i$, such that $\{U_i,V_l\}_{i,l}$ is an open cover of $T$. By case $(i)$ we have maps $\theta_l \colon W_n\omega_S \to f_*W_n\omega_{V_l}$ that agree with the other $\theta_i$ on overlaps. Therefore the sheaf property gives rise to a morphism $W_n\omega_S \to f_*W_n\omega_T$ with the desired properties. 
    
    In other words, we may and will assume that $T$ has exactly two irreducible components $T_1$ and $T_2$ mapping respectively to $S_1$ and $S_2$. Note, however, that $f$ may not be finite anymore, only affine. This will not cause any issue for the construction.

    Note that the top exact sequence of \autoref{eqn:diagram_to_fill_in} gives rise to a morphism $W_n\Omega_{S_{12}}^{d - 1}[-1] \to W_n\Omega^d_{S_1} \oplus W_n\Omega^d_{S_2}$ in the derived category $D(W_n \mathcal{O}_S)$---and similarly on $T$.
    In order to show that the sought diagram admits a filling, it is then equivalent to show that the square  
    \[ \begin{tikzcd}
        {W_n\Omega^{d - 1}_{S_{12}}[-1]} \arrow[rr] \arrow[d, "m\cdot f^*"'] &  & W_n\Omega^d_{S_1} \oplus W_n\Omega^d_{S_2} \arrow[d, "f^*"] \\
        {f_*W_n\Omega^{d - 1}_{T_{12}}[-1]} \arrow[rr]      &  & f_*W_n\Omega^d_{T_1} \oplus f_*W_n\Omega^d_{T_2}      
    \end{tikzcd} \] commutes in $D(W_n\cO_S)$: the induced map on cones will be the one we look for. Both compositions are by construction the direct sum of two maps, so without loss of generality it is enough to show that the diagram
    \begin{equation} \label{diagram: poincaré}
    \begin{tikzcd}
        {W_n\Omega^{d - 1}_{S_{12}}[-1]} \arrow[rr] \arrow[d, "m\cdot f^*"] &  & W_n\Omega^d_{S_1} \arrow[d, "f^*"] \\
        {W_n\Omega^{d - 1}_{T_{12}}[-1]} \arrow[rr]      &  & W_n\Omega^d_{T_1}   
    \end{tikzcd} 
    \end{equation}
    commutes. By \autoref{lemma:preparation_for_traces_II}, the morphism $W_n\Omega_{S_{12}}^{d - 1}[-1] \to W_n\Omega_{S_1}^d$ is induced by the Poincaré residue exact sequence \[ \begin{tikzcd}
        0 \arrow[rr] &  & W_n\Omega^d_{S_1} \arrow[rr] &  & W_n\Omega^d_{S_1}(\log S_{12}) \arrow[rr, "\res"] &  & W_n\Omega^{d - 1}_{S_{12}}  \arrow[rr] &  & 0
    \end{tikzcd} \] 
    , and similarly on $T$.
    To show that the square (\ref{diagram: poincaré}) commutes, we therefore have to show that the diagram
    \[ \begin{tikzcd}
        0 \arrow[rr] &  & W_n\Omega^d_{S_1} \arrow[d, "f^*"] \arrow[rr] &  & W_n\Omega^d_{S_1}(\log S_{12}) \arrow[rr, "\res"] \arrow[d, "f^*"] &  & W_n\Omega^{d - 1}_{S_{12}} \arrow[d, "m \cdot f^*"] \arrow[rr] &  & 0 \\
        0 \arrow[rr] &  & f_*W_n\Omega^d_{T_1} \arrow[rr]             &  & f_*W_n\Omega^d_{T_1}(\log T_{12}) \arrow[rr, "\res"]        &  & f_*W_n\Omega_{T_{12}}^{d - 1} \arrow[rr]                  &  & 0
    \end{tikzcd} \] commutes. The left-most part of the diagram commutes by definition, so let us only verify the right--most part. This a local computation and throughout, we will use the statements from \autoref{Poincare_residue} implicitly. Let $x$ (resp. $y$) be a parameter of $S_{12}$ in $S_1$ (resp. a parameter of $T_{12}$ in $T_1$). By hypothesis, we can write $f^*x = u \cdot y^m$ where $u$ is a unit. Given an element $\omega_1 + \omega_2 \wedge d\log([x]) \in W_n\Omega_{S_1}^d(\log S_{12})$ with $\omega_1 \in W_n\Omega_{S_1}^{d}$ and $\omega_2 \in W_n\Omega_{S_1}^{d - 1}$, we have that \[ mf^*(\res(\omega_1 + \omega_2 \wedge d\log([x]))) = mf^*(\omega_2|_{S_{12}}), \] while \[ \res(f^*(\omega_1 + \omega_2 \wedge d\log([x])) = \res\left(f^*\omega_1 + f^*\omega_2 \wedge \left(d\log([u]) + m\cdot d\log([y])\right)\right) = m(f^*\omega_2)|_{T_{12}}. \] 
    The construction of $W_n\omega_S \to f_*W_n\omega_T$ is therefore finished. 

    Now we apply Grothendieck duality to obtain a map $\vartheta\colon f_*W_n\sO_T\to W_n\sO_S$. Grothendieck duality is Zariski-local: so if $U\subset S$ is the open set such that $U$ and $V=f^{-1}(U)$ are regular, then the induced map $\vartheta|_U\colon (f^U_V)_*W_n\sO_V\to W_n\sO_u$ is the trace map $\Tr_{f^U_V,n}$ of \autoref{prop:trace_maps_classical_case}. The composition
            $$W_n\sO_S\to f_*W_n\sO_T \overset{\vartheta}{\longrightarrow} W_n\sO_S$$
    is determined at the generic points of $S$ since $W_n\sO_S$ is torsion-free. As these generic points belong to $U$, by \autoref{prop:trace_maps_classical_case} we obtain that the composition is the multiplication by an integer that depends only on $f\colon T\to S$ and not on $n$.
\end{proof}

\section{Witt vanishing results for log canonical threefolds} \label{s: witt_results_3-folds}

In this section, we recall properties of log canonical threefold singularities and we prove a torsion-free theorem of higher direct images of Witt sheaves \autoref{prop:reduced_fiber_thm}. From this, we prove \autoref{thm: main-3fold-logcanonical}.

\subsection{Dlt modifications, connectedness principles and properties of log canonical centers}

In this subsection we collect several results on 3-fold log canonical singularities.
We start by recalling what a dlt modification is.

\begin{definition}\label{def:dlt_modif}
Let $(X,\Delta)$ be a log canonical pair. A \emph{dlt modification} of $(X,\Delta)$ is a projective birational morphism $f\colon (Y,\Delta_Y+E)\to (X,\Delta)$ such that:
    \begin{enumerate}
        \item $\Delta_Y=f_*^{-1}\Delta$, $E$ is the divisorial part of $\Exc(f)$ one and every irreducible component $E_i$ of $E$ is a $\bQ$-Cartier Weil divisor,
        \item $(Y,\Delta_Y+E)$ is a  dlt pair,
        \item $K_Y+\Delta_Y+E=f^*(K_X+\Delta)$, 
        \item $E$ supports an anti-effective $f$-ample $\mathbb{Q}$-divisor. 
    \end{enumerate}
\end{definition}

Note that Item (d) implies that the exceptional locus is purely divisorial (see the end of proof of Proposition 5.2).
We recall the existence of dlt modifications for 3-folds and the connectedness theorem for the non-klt locus on a dlt modification (compare with \cite[Proposition 3.5]{HNT20}).

\begin{proposition} \label{prop: connectedness_easy}
    Let $(X,\Delta)$ be a log canonical threefold pair.
    Then a dlt modification $f \colon (Y, \Delta_Y+E) \to (X, \Delta)$ exists and $f^{-1}(\Nklt(X, \Delta))=\Nklt(Y,\Delta_Y+E)$.
\end{proposition}

\begin{proof}
    The existence of dlt modifications for log canonical pairs  in dimension $3$ is shown in \cite[Theorem 9]{Kol--relative--MMP--noQfactorial}. 
    Let $G=\sum a_i E_i$ be an effective $f$-anti-ample $\mathbb{Q}$-divisor such that $ \Supp(G) \subset \Exc(f)$ given by condition (d) of the definition of dlt modification.
    
    We prove the claim on the non-klt locus.
    First, we observe that $\Nklt(Y,\Delta_Y+E) \to \Nklt(X, \Delta)$ is surjective (see e.g.\ \cite[Lemma 2.30]{Kollar_Mori_Birational_geometry_of_algebraic_varieties}) and thus 
    $$E \subset \Nklt(Y,\Delta_Y+E) \subset f^{-1}(\Nklt(X, \Delta)).$$
    We are left to show that $\Nklt(Y,\Delta_Y+E) \supset f^{-1}(\Nklt(X, \Delta))$.
    Suppose by contradiction that there exists a point $y \in f^{-1}(\Nklt(X,\Delta))$ and $y \notin \Nklt(Y, \Delta_Y+E)$.
    In particular, $f^{-1}(f(y)) \not\subset \Nklt(Y, \Delta_Y+E)$.
    As $f$ has connected fibres by Zariski's main theorem, there exists a curve $C$ contained in $f^{-1}(f(y))$ that intersects $\Nklt(Y, \Delta_Y+E)$ and it is not contained in $\Nklt(Y, \Delta_Y+E)$. 
    In particular, as $C$ is not contained in $E$, we have $G \cdot C \geq 0$ which contradicts the $f$-anti-ampleness of $G$.
\end{proof}

We now discuss properties of threefold log canonical centers, extending the results of \cite{Posva_Gluing_theory_surfaces_and_3folds} and \cite{Filipazzi-Waldron} to low characteristics. 
For the definition of weak standard $\mathbb{P}^1$-link we use, we refer to \cite[Definition 5.2.11]{Posva_Gluing_theory_surfaces_and_3folds}. 
We first need to study surfaces:

\begin{proposition}[Connectedness principle for surfaces over perfect fields] \label{prop: connectedness-principle-surfaces}
    Let $(S, \Delta)$ be a quasi-projective klt surface pair defined over the perfect field $k$ with a projective morphism 
    $f \colon S \to Z$.
    Let $D$ be an effective $\mathbb{Z}$-divisor that dominates $Z$ and such that $K_S + \Delta + D \sim_{\mathbb{Q},f} 0$ and $(S, \Delta+D)$ is dlt. 
    Let $z \in Z$ be a point such that $f^{-1}(z)$ is connected but $f^{-1}(z) \cap D$ is disconnected.
    Then there exists an elementary \'{e}tale morphism $(z' \in Z') \to (z \in Z)$ and a proper morphism $W \to Z'$ such that $(S , \Delta + D) \times_Z Z' = (S', \Delta'+ D')$ is crepant birational to a weak standard $\mathbb{P}^1$-link over $W$.
\end{proposition}

\begin{proof}
    In the case of perfect ground fields, the proof of \cite[Proposition 5.2.9]{Posva_Gluing_theory_surfaces_and_3folds} also extends to characteristic $2$. 
    In that proof, the assumption $p>2$ is only required to apply \cite[Lemma 5.1.6]{Posva_Gluing_theory_surfaces_and_3folds}, which states that given a fibration $\pi \colon T \to C$ from a normal surface to a normal curve with $-K_T$ ample over a field $k$ of characteristic $p>2$, the general fibre is geometrically normal. 
    When the ground field $k$ is perfect, we can extend this result to characteristic $2$ as the generic fibre of $\pi$ is a regular conic over a field of transcendence degree $1$ by \cite[Lemma 2.16]{Bernasconi-Tanaka-delPezzofibr}. By \cite[Theorem, p.~36]{Sch10}, this conic is geometrically integral, and a geometrically integral conic is geometrically normal by \cite[Lemma 2.17]{Bernasconi-Tanaka-delPezzofibr}.
\end{proof}

\begin{proposition} \label{prop: weak-P1-linking}
    Let $(X, \Delta)$ be a log canonical 3-fold pair over $k$ and let $f \colon (Y, \Delta_Y+E) \to (X, \Delta)$ be a dlt modification.
    Given a point $x \in X$, a log canonical center $Z \subset Y$ of $(Y, \Delta_Y )$ that is minimal for the property $x \in f (Z)$, a log canonical center $W \subset Y$ such that $x \in f (W)$, then there exists a log canonical center
$Z_W \subset W$ such that $Z$ and $Z_W$ are weakly $\mathbb{P}^1$-linked.
\end{proposition}

\begin{proof}
    By \autoref{prop: connectedness_easy}, we have that $\Nklt(Y,\Delta_Y+E) \to \Nklt(X, \Delta)$ has geometrically connected fibres.
    Then the same proof of \cite[Claim 5.2.14]{Posva_Gluing_theory_surfaces_and_3folds} applies here, using the connectedness principle for surfaces \autoref{prop: connectedness-principle-surfaces} at the appropriate place.
\end{proof}

\begin{corollary}\label{prop:lc_centers_3folds}
Let $(X,\Delta)$ be a threefold log canonical pair over $k$. Then:
    \begin{enumerate}
        \item If $Z_1$ and $Z_2$ are log canonical centers of $(X,\Delta)$, then $Z_1\cap Z_2$ is a union of log canonical centers of $(X,\Delta)$.
        \item Minimal log canonical centers of $(X,\Delta)$ are normal up to universal homeomorphisms.
    \end{enumerate}
\end{corollary}
\begin{proof}

Let $f\colon (Y,\Delta_Y+E)\to (X,\Delta)$ be a dlt modification. By definition of a dlt pair, the log canonical centers of $(Y,\Delta_Y+E)$ are the closures of the strata of $\lfloor\Delta_Y\rfloor +E$. Since $f$ is crepant, the log canonical centers of $(X,\Delta)$ are the images of these closures.

Let $x \in Z_1 \cap Z_2$. By \autoref{prop: weak-P1-linking}, there exists a minimal log canonical center $W$ of $(Y, \Delta_Y+E)$ such that $x \in f(W)$ and $f(W) \subset Z_1 \cap Z_2$, thus proving (a). 
As for (b), the normality up to universal homeomorphism of minimal log canonical centers follows from the previous property as in \cite[Corollary 5.2.18]{Posva_Gluing_theory_surfaces_and_3folds}.
\end{proof}

\subsection{A Witt torsion-freeness result on the first higher direct image}

In this subsection, we collect torsion-free results up to uniform $p$-power for the higher direct images of the Witt sheaves.

\begin{proposition}\label{prop:torsion_freeness_via_base_change}
Let $C$ be a connected finite type $k$-scheme of pure dimension one and $f\colon Z\to C$ be a surjective morphism of schemes. Assume that there exists a commutative (not necessarily cartesian) diagram
        \begin{equation}\label{eqn:tf_via_base_change}
        \begin{tikzcd}
        Z'\arrow[d, "f'"] \arrow[r, "g'"] & Z \arrow[d, "f"] \\
        C' \arrow[r, "g"] & C
        \end{tikzcd}
        \end{equation}
where:
    \begin{enumerate}
        \item $C'$ is a regular $k$-curve and $g$ is a finite surjective morphism,
        \item $g'$ is finite,
        \item $f'$ is flat projective with \emph{reduced} and \emph{connected} fibers, and
        \item there exists a positive integer $r > 0$ and a collection of maps $\left\{\theta_n\colon g'_*W_n\sO_{Z'}\to W_n\sO_Z\right\}_n$ such that the compositions \[ \begin{tikzcd}
            W_n\cO_Z \arrow[r] & g'_*W_n\cO_{Z'} \arrow[r, "\theta_n"] & W_n\cO_Z
        \end{tikzcd} \] are given by multiplication by $r$ for every $n$.
    \end{enumerate}
Then the sheaves $\{R^1f_*W_n\cO_Z\}_n$ are torsion-free up to uniform $p$--power torsion (in the sense of \autoref{def:torsion-free}).
\end{proposition}
\begin{proof}
We decompose the proof in three steps.
    \begin{itemize}
    \item First of all, we claim that $R^1f'_*\sO_{Z'}$ is torsion-free. To see this, we may assume that $k$ is algebraically closed. 
    We may replace also $C'$ by $\Spec(\sO_{C',\mathfrak{p}})$ for an arbitrary closed point $\mathfrak{p}$ of $C'$, so that $C'$ is the spectrum of a DVR with uniformizer $t$ and residue field $k$. In this situation, by \autoref{lemma:equiv_def_torsion_freeness} we have to show that $R^1f'_*\sO_{Z'}$ has no $t$-torsion. Let $\mathfrak{F}$ be the scheme-theoretic fiber of $f'$ above the closed point of $C'$: by assumption $(c)$ it is reduced connected and projective over $k$. As $k$ is algebraically closed it follows that $H^0(\mathfrak{F},\sO_\mathfrak{F})=k$. Since $f'$ is flat we have a short exact sequence 
        $$0\to \sO_{Z'} \overset{t}{\longrightarrow} \sO_{Z'}
        \to \sO_\mathfrak{F}\to 0,$$
    and pushing it along $f'$ yields the exact sequence 
        $$f'_*\sO_{Z'}
        \overset{\text{res}}{\longrightarrow} f'_*\sO_\mathfrak{F} \to \ker\left(
        R^1f'_*\sO_{Z'}\overset{t}{\longrightarrow} R^1f'_*\sO_{Z'}
        \right)\to 0.$$
    As $f'_*\sO_\mathfrak{F}=H^0(\mathfrak{F},\sO_\mathfrak{F})=k$, the restriction map $f'_*\sO_{Z'}\to f'_*\sO_\mathfrak{F}$ is surjective. This show that the kernel on the right of the sequence is trivial, as claimed.

    \item Next we claim that $R^1f'_*W_n\sO_{Z'}$ is torsion-free for all $n \geq 1$. Since the restriction maps $R\colon W_{n+1}\sO_{Z'}(U)\to W_n\sO_{Z'}(U)$ are surjective for \emph{any} open subset $U\subset Z'$, the map $f'_*R\colon f'_*W_{n+1}\sO_{Z'}\to f'_*W_n\sO_{Z'}$ is surjective. Therefore we have an exact sequence
        $$0\to R^1f'_*(F_*^n\sO_{Z'})\to R^1f'_*W_{n+1}\sO_{Z'}\to R^1f'_*W_n\sO_{Z'}.$$
    Taking in account that $R^1f'_*(F_*^n\sO_{Z'})\cong F^n_*R^1f'_*\sO_{Z'}$, using \autoref{lemma:torsion_and_exact_sequences} and induction on $n$ we deduce that every $R^1f'_*W_n\sO_{Z'}$ is torsion-free.

    \item Finally, we prove that $R^1f_*W_n\sO_Z$ is torsion-free up to uniform $p$--power torsion. 
    From assumption $(d)$, it follows that there are maps $Rf_*\theta_n\colon Rf_*g'_*W_n\cO_{Z'} \to Rf_*W_n\cO_Z$ such that each composition 
    \[ \begin{tikzcd}
        Rf_*W_n\cO_Z \arrow[r] & Rf_*g'_*W_n\cO_{Z'} \arrow[r, "Rf_*\theta_n"] & Rf_*W_n\cO_Z
    \end{tikzcd} \] is given by multiplication by the integer $r > 0$. Note that $R^1f_*\circ g'_* = g_*\circ R^1f'_*$ (recall that $g$ and $g'$ are finite), so taking $\cH^1$ above yields morphisms $\vartheta_n \colon g_*R^1f'_*W_n\cO_{Z'} \to R^1f_*W_n\cO_Z$ such that the compositions 
    \[ \begin{tikzcd}
        R^1f_*W_n\cO_Z \arrow[r] & g_*R^1f'_*W_n\cO_{Z'} \arrow[r, "\vartheta_n"] & R^1f_*W_n\cO_Z
    \end{tikzcd} \] are given by multiplication by $r$. Given that $g_*R^1f'_*W_n\cO_{Z'}$ is torsion-free by the previous item and \autoref{lemma:push_of_tf_is_tf}, we deduce from \autoref{lemma:map_to_torsion-free} that $R^1f_*W_n\cO_Z$ is torsion-free up to $p^{v_p(r)}$-torsion, where $v_p(r)$ denotes the $p$-adic valuation of $r$. \qedhere

\end{itemize}
\end{proof}

Next we describe a situation in which the assumptions of \autoref{prop:torsion_freeness_via_base_change} can be verified. 

\begin{thm}\label{prop:reduced_fiber_thm}
Let $C$ be a regular $k$-curve, and $f\colon Z\to C$ be an equidimensional, projective and surjective morphism.
Assume that:
    \begin{enumerate}
        \item $Z$ is pure-dimensional, $S_2$ and connected, it is snc generically along every stratum, and its codimension one points that do not belong to any strata of codimension $\geq 1$ are regular;

        \item every stratum of $Z$ dominates $C$;

        \item $f_*\sO_Z=\sO_C$.
    \end{enumerate}
Then the sheaves $\{R^1f_*W_n\cO_Z\}_n$ are torsion-free up to uniform $p$--power torsion. 
\end{thm}
\begin{proof}
Observe that $f$ is flat. Hence, by the reduced fiber theorem \stacksproj{09IJ}, there is a regular $k$-curve $C'$ and a finite surjective morphism $g\colon C'\to C$ such that the normalized base-change $T_\nu=(Z\times_CC')^\nu$ is smooth over $C'$ at all the generic points of all fibers.
Since $T_\nu$ is $S_2$ and $T_\nu\to C'$ is clearly flat, it follows that the fibers are 
$S_1$ and thus reduced. However there is no chance to get trace maps $W_n\sO_{T_{\nu}}\to W_n\sO_{Z}$ when $Z$ has several irreducible components, see \autoref{example_disconnected_trace}. We will therefore construct a partial normalization of $Z\times_CC'$ that is better suited for our purpose.

To start with, let $T_0$ be the semi-normalization of the reduction of $Z\times_CC'$. 
The induced morphism $T_\nu\to T_0$ is the normalization morphism. Let $D'\subset T_\nu$ and $E'\subset T_0$ be the corresponding conductor sub-schemes. Since $T_0$ is semi-normal, $D'$ and $E'$ are reduced \cite[Proposition 1.5]{Leahy_Vitulli_Seminormal_rings}. Let $D\subset D'$ be the union (in $T_\nu$) of the irreducible components of $D'$ which have codimension one in $T_\nu$ and dominate $C'$, with its reduced structure. We define $E\subset E'$ similarly. Since $D'\to E'$ is finite, the image of $D$ in $T_0$ is precisely $E$. Consider now the push-out diagram
        $$\begin{tikzcd}
        D\arrow[r, hook] \arrow[d] & T_\nu \arrow[d, "n"] \\
        E \arrow[r, hook] & T_1=T_\nu\cup_E D.
        \end{tikzcd}$$
Since $T_\nu$ and $E$ are quasi-projective over $k$, the push-out $T_1$ indeed exists as a reduced scheme of finite type over $k$, and $n$ is finite surjective \cite[Th\'{e}or\`{e}me 5.4 and Proposition 5.6.(2)]{Ferrand_Conductor_descente_pincement}. The morphisms $T_\nu\to T_0$ and $E\hookrightarrow T_0$ induce, by the universal property, a morphism $T_1\to T_0$ which factors $T_\nu\to T_0$. Since $T_\nu$ is proper over $T_0$, so is $T_1$ \stacksproj{09MQ}. As $T_\nu$ is quasi-finite over $T_0$, so is $T_1$, and therefore $T_1$ is finite over $T_0$. 
Finally, let $Z'$ be the $S_2$-fication of $T_1$ (see e.g.\ \cite[Proposition 2.10]{Posva_Abundance_slc_surfaces}), so that we have the following commutative diagram
    \begin{equation}\label{eqn:tf_via_base_change_2}
        \begin{tikzcd}
        Z'\arrow[d, "f'"] \arrow[r, "g'"] & Z \arrow[d, "f"] \\
        C' \arrow[r, "g"] & C
        \end{tikzcd}
    \end{equation}
\begin{claim}
The scheme $Z'$ has the following properties:
    \begin{enumerate}
        \item $Z'$ is $S_2$ and semi-normal;
        \item the morphism $Z'\to C'$ is projective and flat, with reduced and connected fibers;
        \item the induced morphism $f'\colon Z'\to Z$ is finite, and it is flat over a big open subset of $Z$.
    \end{enumerate}
\end{claim}
\begin{proof}[Proof of the claim]\renewcommand{\qedsymbol}{$\lozenge$}
Since $D\subset D'$ and $E\subset E'$ are equalities at the generic points of $D$ and $E$ respectively, it follows from \autoref{lemma:normalization_and_push_out} below that $T_1\to T_0$ is an isomorphism at the generic points of $E$. As $T_\nu\to T_1$ is an isomorphism over the codimension one points not contained in $E$, we deduce that $T_1$ is semi-normal in codimension one. The $S_2$-fication $Z'\to T_1$ is an isomorphism in codimension one, and so $Z'$ is also semi-normal in codimension one. Since it is $S_2$, it is actually semi-normal everywhere.

Recall that the fibers of $T_\nu\to C'$ are generically reduced. Since $D$ contains no fiber by construction, $T_\nu\to T_1$ is an isomorphism at all the generic points of all fibers. Since $Z'\to T_1$ is an isomorphism in codimension one, the fibers of $Z'\to C'$ are generically reduced. Clearly $Z'$ is flat over $C'$ \cite[Proposition III.9.7]{Hartshorne_Algebraic_Geometry}, so the fibers are $S_1$ and therefore reduced.

The fact that $Z'\to C'$ is projective follows from $Z\times_CC'\to C'$ being projective and $Z'\to Z\times_CC'$ being finite. To show that $Z'\to C'$ has connected fibers, 
by \cite[15.5.9]{EGA_IV3} it suffices to show that the generic fiber is geometrically connected. The generic fiber of $Z\to C$ is geometrically connected by assumption, so the same holds for $Z\times_CC'\to C'$. As $T_0\to Z\times_CC'$ is a universal homeomorphism (see \cite[0EUS]{stacks-project}), the same also holds for $T_0\to C'$.
Moreover, the generic fiber of $Z\to C$ is pure-dimensional by hypothesis, so the same holds for the generic fibers of $T_0\to C'$ and $T_\nu\to C'$. Since $Z'$ factors $T_\nu\to T_0$, we see that the generic fiber of $Z'\to C'$ is also pure-dimensional.
Therefore, if $\bar{\eta}'$ denotes the geometric generic point of $C'$, then $Z'_{\bar{\eta}'}\to T_{0,\bar{\eta}'}$ is a finite morphism between pure-dimensional schemes, it is an isomorphism in codimension zero, and its target is connected. This implies that $Z'_{\bar{\eta}'}$ is connected, as desired.

The morphism $f'\colon Z'\to Z$ is finite by construction, and flat over the regular codimension points of $Z$ by \cite[Proposition III.9.7]{Hartshorne_Algebraic_Geometry} again. Let $\eta\in Z$ be a singular codimension one point. By assumption $\eta$ is a generic point of a stratum of $Z$, it maps to the generic point of $C$ and $Z$ is snc at $\eta$. So $\sO_{Z,\eta}$ is semi-normal, Gorenstein, and its normalization is not a domain: by \cite[Theorem 8.1]{Greco_Traverso_Seminormal_schemes} it follows that
        $$\widehat{\sO}_{Z,\eta}\cong \kappa\llbracket x,y\rrbracket /(xy)$$
where $\kappa$ is the residue field of $\eta$. Let $K=K(C)$: the $K$-algebra structure of $\widehat{\sO}_{Z,\eta}$ is given by an extension $K\hookrightarrow \kappa$. Let $K\hookrightarrow K'$ be the finite field extension corresponding to $C'\to C$. Then $\kappa\otimes_K K'$ a finite $\kappa$-algebra that is not necessarily reduced. Its reduction is a finite product of field extensions of $\kappa$:
        $$(\kappa\otimes_K K')_\text{red}=
        \prod_{i=1}^m \kappa_i.$$
It follows that 
        $$(\widehat{\sO}_{Z,\eta}\otimes_K K')_\text{red}\cong \prod_{i=1}^m \kappa_i\llbracket x,y\rrbracket/(xy).$$
The factors correspond bijectively to the codimension one points $\xi_i$ of $(Z\times_CC')_\text{red}$ mapping to $\eta$. Since each $\kappa_i\llbracket x,y\rrbracket/(xy)$ is semi-normal, and semi-normality descends completions of Noetherian local rings \cite[Corollary 1.8]{Greco_Traverso_Seminormal_schemes}, we obtain that $(Z\times_CC')_\text{red}$ is already semi-normal at these $\xi_i$. Since these are not normal points, each $\xi_i$ belongs to $E$, so we may see the $\xi_i$s as codimension one points of $Z'$ with
        $$\widehat{\sO}_{Z',\xi_i}\cong \kappa_i\llbracket x,y\rrbracket/(xy).$$
It is immediate to check that $\widehat{\sO}_{Z',\xi_i}$ is flat over $\widehat{\sO}_{Z,\eta}$. By faithful flatness of completions it follows that $\sO_{Z',\xi_i}$ is flat over $\sO_{Z,\eta}$. By construction the preimage of $\eta$ in $Z'$ is the set $\{\xi_1,\dots,\xi_m\}$, so $Z'\to Z$ is indeed flat over $\eta$. This completes the proof of the Claim.
\end{proof}

To apply \autoref{prop:torsion_freeness_via_base_change} to the square (\ref{eqn:tf_via_base_change_2}),
it remains to show the existence of maps $\theta_n\colon f'_*W_n\sO_{Z'} \to W_n\cO_Z$ with the appropriate property. We achieve this by applying \autoref{prop:trace_maps_snc_schemes} to $f'\colon Z'\to Z$: assumption (a) of \autoref{prop:trace_maps_snc_schemes} is satisfied by flatness (or the local description), and assumption (b) is satisfied by the construction of $Z'$. So the proof is complete.
\end{proof}

We used the following result on normalizations:
\begin{lemma}\label{lemma:normalization_and_push_out}
Let $Z$ be a reduced excellent separated scheme, with normalization $Z^\nu$. If $C\subset Z$ and $\mathfrak{C}\subset Z^\nu$ are the conductor sub-schemes, then the square
        $$\begin{tikzcd}
        \mathfrak{C}\arrow[r, hook] \arrow[d] & Z^\nu \arrow[d] \\
        C\arrow[r, hook] & Z
        \end{tikzcd}$$
is cartesian and co-cartesian.
\end{lemma} 
\begin{proof}
In this situation, the cartesian property follows from the co-cartesian one \cite[Th\'{e}or\`{e}me 7.1]{Ferrand_Conductor_descente_pincement}, so we prove the latter. Let $Z^\nu\to W$ and $C\to W$ be two morphisms of schemes such that
        $$(\mathfrak{C}\to C\to W)=(\mathfrak{C}\to Z^\nu\to W);$$
we have to show the existence and uniqueness of a morphism $Z\to W$ making the relevant diagram commutative. The formation of normalization and its conductors sub-schemes commutes with restriction to open subsets, and the image of any affine in $Z^\nu$ is affine in $Z$ by \cite[Theorem 6.7.1]{EGA_II}.
So in view of uniqueness we may assume that $W=\Spec(B)$ and $Z=\Spec(A)$ are affine. Then $Z^\nu=\Spec(A^\nu)$, the conductor of $\nu$ is the set
        $$\mathfrak{c}=\{a\in A\mid aA^\nu\subset A\}$$
which is an ideal in both $A$ and $A^\nu$. Denote by $\bar{\cdot}$ the composition with the quotient by $\mathfrak{c}$. We are given two ring morphisms $\varphi\colon B\to A^\nu$ and $\psi\colon B\to A/\mathfrak{c}$ such that $\bar{\varphi}=(A/\mathfrak{c}\hookrightarrow A^\nu/\mathfrak{c})\circ \psi$, and we have to show that $\varphi$ factors uniquely through $A$. Since $A\hookrightarrow A^\nu$ is injective, this is equivalent to showing that the image of $\varphi$ is contained in $A$. For $b\in B$, we can find an $a\in A$ such that $\bar{a}=\psi(b)=\bar{\varphi}(b)$. So 
$a-\varphi(b)=a_b\in\mathfrak{c}$ and hence $\varphi(b)=a-a_b\in A$ as $\mathfrak{c}\subset A$. Thus $\varphi$ co-restricts to $\varphi\colon A\to B$ as desired, and the proof is complete.
\end{proof}

\subsection{Proof of the main theorem}

We start with the following general result that allows us to descend the Witt--$S_3$ condition from a dlt modification.

\begin{proposition}\label{main_result_ABP}
    Let $f \colon Y \to X$ be a projective birational morphism between normal threefolds. Suppose that
    \begin{enumerate}
        \item $Y$ has W$\cO$--rational singularities,
        \item there exists  an effective reduced  $E \inc Y$ divisor such that $-E$ supports a $f$--ample divisor.
    \end{enumerate} 
    Let $x$ be a closed point contained in $f(E)$. 
    Then $X$ is Witt--$S_3$ at $x$ if and only if the sheaves $\{\cH^0_x(R^1f_*W_n\cO_E)\}_n$ vanish up to uniform $p$--power torsion.
\end{proposition}

Our proof follows the strategy of \cite[\S 3.2]{ABP24}, see also \cite[\S 7.3]{kk-singbook}, and takes advantage of the extra flexibility given by Witt sheaves.

\begin{proof}

     Let us first show that $X$ is Witt--$S_3$ at $x$ if and only if the sheaves $\cH^0_x(R^1f_*W_n\cO_Y)$ vanish up to uniform $p$--power torsion. Fix $n \geq 1$, and consider the exact triangle 
    \[ \begin{tikzcd}
        W_n\cO_X \arrow[rr] &  & Rf_*W_n\cO_Y \arrow[rr] &  & \tau_{\geq 1}Rf_*W_n\cO_Y.
    \end{tikzcd} \]
    Applying the functor $R\Gamma_x$ and the long exact sequence in cohomology gives \[  \dots \to H^1_x(X, Rf_*W_n\cO_Y) \to H^0_x(R^1f_*W_n\cO_Y) \to H^2_x(X, W_n\cO_X) \to H^2_x(X, Rf_*W_n\cO_Y) \to \dots \]
    Let us show that for any $i < 3$, the modules $H^i_x(X, Rf_*W_n\cO_Y)$ vanish up to uniform $p$--power torsion. By local duality \stacksproj{0A81}, this is the case if and only if the modules $\cH^{-i}\cR\HHom(Rf_*W_n\cO_Y, W_n\omega_X^{\bullet})_x$ do. By Grothendieck duality, this sheaf is precisely the stalk at $x$ of $R^{-i}f_*W_n\omega_Y^{\bullet}$. Take a quasi--resolution $\theta \colon Z \to Y$, so that by assumption (a) and \autoref{rem:wittrational}, the natural map $W_n\cO_Y \to R\theta_*W_n\cO_Z$ is an isomorphism up to uniform $p$--power torsion. By Grothendieck duality, the same holds for the trace maps $R\theta_*W_n\omega_Z^{\bullet} \to W_n\omega_Y^{\bullet}$, so in particular it is enough to show that $R^{-i}(f \circ \theta)_*W_n\omega_Z^{\bullet}$ is of uniform $p$--power torsion. Since $Z$ has Witt--CM singularities by \cite[Lemma 5.1.6]{Bau25}, we only have to show the result for $R^{3-i}(f \circ \theta)_*W_n\omega_Z$. This follows from Witt--GR vanishing in dimension 3 \cite[Proposition 5.1.8]{Bau25}.

    To conclude the proof, it is then enough to show that the natural map $R^1f_*W_n\cO_Y \to R^1f_*W_n\cO_E$ is an isomorphism up to uniform $p$--power torsion. Write $E = \sum_i E_i$. By assumption, there exist integers $a_i > 0$ such that $E' \coloneqq \sum_i a_iE_i$ is $f$--anti--ample. Up to multiplying by some big positive integer, we may assume by Serre vanishing that $R^if_*\cO_Y(-E') = 0$ for all $i > 0$. We then obtain for the exact sequences 
    \[ \begin{tikzcd}
        0 \arrow[rr] &  & F_*W_nI_{E'} \arrow[rr, "V"] &  & W_{n + 1}I_{E'} \arrow[rr, "R"] &  & I_{E'} \arrow[rr] &  & 0
    \end{tikzcd} \] that for all $n \geq 1$ and $i > 0$, \[ R^if_*W_nI_{E'} = 0. \]

    This immediately gives that, in particular, the morphism $R^1f_*W_n\cO_Y \to R^1f_*W_n\cO_{E'}$ is an isomorphism. Since $E'_{\mathrm{red}} = E$, the kernel of $W_n\cO_{E'} \twoheadrightarrow W_n\cO_E$ is killed by some fixed power of the Frobenius (independent of $n$), and hence also killed by a power of fixed power of $p$. In other words, this surjection is an isomorphism up to uniform $p$--power torsion. This is then also the case for $R^1f_*W_n\cO_{E'} \to R^1f_*W_n\cO_E$, so the proof is complete.
\end{proof}

Note that the only true limitation we have to obtain a similar statement as above in dimension at least four is the fact that we do no know an analogue of Witt--GR vanishing in this case (namely \cite[Theorem 4.2.1]{Bau25}). Nonetheless, we have a version of $\bQ_p$-version of this vanishing in \cite[Theorem 4.3.4]{Bau25}, which we can use to prove a $\bQ_p$-version of \autoref{main_result_ABP}. 

Before we state it, let us set the following notation: given an $\bF_p$-algebra $R$, we set $R^{\perf}$ to be the perfection of $R$, namely 
\[ \begin{tikzcd}
R^{\perf} = \varinjlim \: (R \arrow[r, "F"] & R \arrow[r, "F"] & R \arrow[r, "F"] & \dots)
\end{tikzcd} \]
This can be generalised to sheaves of algebras: given $\mathcal{A}$ be a sheaf of $\mathbb{F}_p$-algebras, we define $\mathcal{A}^{\perf}$ by $\mathcal{A}^{\perf}(U) \coloneqq \mathcal{A}(U)^{\perf}$.

\begin{proposition}
     Let $f \colon Y \to X$ be a projective birational morphism between normal varieties. Suppose that
    \begin{enumerate}
        \item $Y$ has $\bQ_p$--rational singularities,
        \item there exists an effective reduced  $E \inc Y$ divisor such that $-E$ supports an $f$--ample divisor.
    \end{enumerate} 
    Let $x \in f(E)$. Then $X$ is $\bQ_p$--$S_3$ at $x$ if and only if there exists an integer $e > 0$ and an open neighbourhood $U \ni x$ such that, if we define $T$ to be the union of the irreducible components of $f(E)$ of codimension $2$, then the restriction to $U$ of the sheaves $p^eR^1f_*W_n\cO^{\perf}_E$ are supported on $T$ and are torsion-free.

    In particular, if $\codim(\Supp(f(E)) \geq 3$ near $x$, then $X$ is $\bQ_p$--$S_3$ at $x$ if and only if the sheaves $\{R^1f_*W_n\cO_E^{\perf}\}_{n \geq 1}$ vanish up to uniform $p$-power torsion in a neighbourhood of $x$.
\end{proposition}
\begin{proof}
    Given that $X$ is $S_2$, we see from the definitions that $X$ is $\bQ_p$--$S_3$ at $x$ if and only if there exists $e > 0$ such that for all generizations $\eta \leadsto x$ with $\dim(\cO_{X, \eta}) \geq 3$ (i.e. $\eta$ has codimension at least $3$) and $i \leq 2$, than $H^i_\eta(W_n\cO_X)$ is $p^e$-torsion up to Frobenius nilpotence. Pick such a generization $\eta \leadsto x$. By local duality as in \cite[Section 4.4]{Baudin_Duality_Cartier_F_p_sheaves} in the $W_n$-case (adapt the arguments of \emph{loc.\ cit.}, together with the duality theory developed in \cite{Baudin_Duality_W_n_Z/pn}), we see that this vanishing is equivalent to the fact that the Cartier modules $\cH^{-i}\cR\HHom(W_n\cO_X, W_n\omega_X^{\bullet}[-d(\eta)])_\eta = \cH^{-i - d(\eta)}\cR\HHom(W_n\cO_X, W_n\omega_X^{\bullet})_\eta$ is nilpotent up to uniform $p$-power torsion (the $p$-power being independent of $\eta$), where we set $d(\eta) = \dim(\overline{\{\eta\}}) = \dim(X) - \dim(\cO_{X, \eta})$. As in the proof of \autoref{main_result_ABP}, the $\bQ_p$-rational hypothesis on $Y$ implies that the latter Cartier modules are equal to $R^{\dim(Z)-i-d(\eta)}(f \circ \theta)_*W_n\omega_Z$ up to nilpotence and uniform $p$-power torsion (independently of $\eta$), where $\theta \colon Z \to Y$ is a quasi-resolution. Thus, the $\mathbb{Q}_p$-version of GR vanishing \cite[Proposition 5.1.8]{Bau25} and the fact $\dim(Z) = \dim(X) > i + d(\eta)$ gives that these Cartier modules are of uniform $p$-power torsion (independently of $\eta$), up to nilpotence. 
    
    Note that we can still apply the second part of the proof of \autoref{main_result_ABP}, so all in all we deduce that the following are equivalent:

    \begin{enumerate}
        \item $X$ is $\bQ_p$--$S_3$ at $x$;
        \item there exists $e > 0$ such that for any generization $\eta \leadsto x$ with $\codim(\eta) \geq 3$, the sheaves $H^0_{\eta}(R^1f_*W_n\cO_E)$ vanish up to Frobenius nilpotence and uniform $p$--power torsion. Equivalently, there exists $e > 0$ such that $p^eH^0_{\eta}(R^1f_*W_n\cO_E^{\perf}) = 0$ for all generizations $\eta \leadsto x$ with $\codim(\eta) \geq 3$.
    \end{enumerate}

    Note that it is immediate that the second side of the equivalence in the statement implies condition (b), so we are left to show that condition (b) implies it.
    
    Let $Z \coloneqq \Supp(\ker(R^1f_*\cO_E^{\perf} \to (R^1f_*\cO^{\perf}_E)_x))$, and note that $Z$ is closed. Indeed, $Z$ is equal to the support of \[ \im\left(\ker\left(R^1f_*\cO_E \to (R^1f_*\cO_E)_x\right) \to \ker\left(R^1f_*\cO_E^{\perf} \to (R^1f_*\cO^{\perf}_E)_x\right)\right), \] which is a coherent sheaf. Note that due to the exact sequences \[ 0 \to F^n_*R^1f_*W_n\cO_E^{\perf} \to R^1f_*W_{n+1}\cO_E^{\perf} \to R^1f_*W_n\cO_E^{\perf}, \] we obtain by induction that \[ \Supp\left(\ker\left(R^1f_*W_n\cO_E^{\perf} \to (R^1f_*W_n\cO^{\perf}_E)_x\right)\right) \inc Z \] for all $n \geq 1$. Let $U \ni x$ be the open complement of $Z$. By condition (b), we obtain that for any $x \in V \inc U$ and $f \in \Gamma(V, R^1f_*W_n\cO_E^{\perf})$, we have that $(p^ef)_x$ vanishes on the complement of $T$ on $\Spec(\cO_{X, x})$ (see the statement of the proposition for the definition of $T$). Hence, $p^ef \in \ker\left(R^1f_*W_n\cO_E^{\perf} \to (R^1f_*W_n\cO^{\perf}_E)_x\right)|_V = 0$, where the last equality follows from the construction of $U$. Hence, $p^ef = 0$, so we have shown that $\Supp(p^eR^1f_*W_n\cO_E^{\perf}) \inc T$. The proof of the torsion-freeness on $T$ is identical.  
\end{proof}


    
We finally apply the previous results together with \autoref{prop:reduced_fiber_thm} to study the Witt-depth of log canonical singularities.

\begin{thm}\label{thm: witt--CM--lc}
    Let $(X, \Delta)$ be a log canonical threefold over $k$. 
    If $x\in X$ is not a log canonical center of $(X,\Delta)$, then $X$ is Witt--$S_3$ in a neighbourhood of $x$.
\end{thm}

\begin{remark}
The hypothesis that $x$ is not a log canonical center is sharp, as a cone over an abelian surface shows (\autoref{example:cone_over_abelian_var}).  
\end{remark}

\begin{proof}

If $x \in X$ belongs to the klt locus, then $X$ is Witt--CM in a neighbourhood of $x$ by \cite[Corollary 5.2.1]{Bau25}. For the rest of the proof, we will therefore assume that $x \in X$ lies in a log canonical center, and we will allow ourselves to shrink $X$ Zariski locally around $x$.

Let $C$ be the minimal log canonical center of $(X,\Delta)$ at $x$, which satisfies $\dim C\geq 1$ by assumption. If $\dim C=2$, then $(X,\Delta)$ is plt in a neighbourhood of $x$. Then $X$ is of klt type around $x$ (one can repeat the proof \cite[Proposition 2.43]{Kollar_Mori_Birational_geometry_of_algebraic_varieties} using the existence of log resolutions), so \cite[Corollary 5.2.1]{Bau25} also applies.

We are then left with the case where $\dim C=1$. Since $C$ is disjoint from the other log canonical centers (by minimality and \autoref{prop:lc_centers_3folds}), after localizing we may assume that $C$ is the only log canonical center of the pair $(X,\Delta)$. Let $f\colon (Y,\Delta_Y+E)\to (X,\Delta)$ be a dlt modification (in the sense of \autoref{def:dlt_modif}). Then $Y$ is $W\sO$-rational by \cite[2.5.1]{Bau25}, so by \autoref{main_result_ABP} we have to show that the sheaves $R^1f_*W_n\sO_E$ are torsion--free on $C$ up to uniform $p$--power torsion. 

For any $x\in C$, the fiber $f^{-1}(x)$ is connected and, as observed in the proof of \autoref{prop: connectedness_easy}, contained in $E$. So $g=f|_E\colon E\to C$ has connected fibers.
By \autoref{prop:lc_centers_3folds}, the curve $C$ is normal up to universal homeomorphism. Its weak normalization $C^\text{wn}$ is therefore its actual normalization. By \cite[Lemma 2.8]{BPRZ}, the weak normalization $E^\text{wn}$ of $E$ is $S_2$. Notice that $E^\text{wn}\to E$ is an isomorphism generically above every stratum, and above every codimension one point. Since every stratum of $E$ dominates $C$ (by minimality of $C$), we have an induced morphism $g^\text{wn}\colon E^\text{wn}\to C^\text{wn}$ by \cite[Proposition 2.3.6]{AP_Normality}, yielding a commutative diagram
    $$\begin{tikzcd}
    E^\text{wn} \arrow[d, "g^\text{wn}"] \arrow[r, "v"] &
    E \arrow[d, "g"] \\
    C^\text{wn} \arrow[r, "u"] & C.
    \end{tikzcd}$$
We have $u_*R^1g^\text{wn}_*W_n\sO_{E^\text{wn}}=
R^1g_*(v_*W_n\sO_{E^\text{wn}})$. The natural maps
$W_n\sO_E\to v_*W_n\sO_{E^\text{wn}}$ are isomorphism up to uniform $p$-power torsion since $v$ is a universal homeomorphism \cite[Lemma 5.1.5]{Bau25}, and the induced map
$R^1g_*W_n\sO_E\to R^1g_*(v_*W_n\sO_{E^\text{wn}})$ is injective, cf.\ the second step in the proof of 
\autoref{prop:torsion_freeness_via_base_change}. Hence, it suffices to show that $R^1g^\text{wn}_*W_n\sO_{E^\text{wn}}$ is torsion-free up to uniform $p$--power torsion. 
Since $u$ and $v$ are universal homeomorphism, the fibers of $g^\text{wn}$ are still connected.

We can simplify our set-up even further. Let $h\colon E^\text{wn}\to D$ be the Stein factorization of $g^\text{wn}$:
it suffices to show that the $R^1h_*W_n\sO_{E^\text{wn}}$ are torsion-free up to uniform $p$-power torsion. Since $g^\text{wn}$ has connected fibers, the induced morphism $D\to C^\text{wn}$ is a finite universal homeomorphism, and so the normalization of $D$ is also its weak normalization $D^\text{wn}$. Repeating the argument of the previous paragraph, we see that there is an induced morphism 
$h^\text{wn}\colon E^\text{wn}\to D^\text{wn}$ and that it suffices to show that the $R^1h^\text{wn}_*W_n\sO_{E^\text{wn}}$ is torsion-free up to uniform $p$-power torsion. 

All in all, our set-up is now the following: an equidimensional projective flat morphism $h^\text{wn}\colon E^{\text{wn}}\to D^{\text{wn}}$, where:
    \begin{itemize}
        \item $D^{\text{wn}}$ is a regular curve;
        \item $E^{\text{wn}}$ is $S_2$, pure-dimensional, it is snc generically along every stratum, and its codimension one points that do not belong to any stratum are regular;
        \item every stratum of $E^{\text{wn}}$ dominates $D^{\text{wn}}$;
        \item $h^\text{wn}_*\sO_{E^\text{wn}}=\sO_{D^\text{wn}}$.
    \end{itemize}
We are finally in position to apply \autoref{prop:reduced_fiber_thm} to obtain that the sheaves $R^1h^\text{wn}_*W_n\sO_{E^{\text{wn}}}$ are torsion-free up to uniform $p$--power torsion, as desired. 
\end{proof}

\section{Locally stable families, $\mathbb{F}_p$- and Witt- singularities} \label{s: locallystable-CM}

In this section, we study the Witt- and $\mathbb{F}_p$-Serre's conditions for fibres appearing in locally stable families (which are the families appearing in the KSBA moduli functor \cite{k-families-book}).

\subsection{Witt-demi-normality of fibers in locally stable families}

In \cite{Kollar-families-3folds-charp} and \cite{Posva_pathological_MMP_Sings}, Koll\'ar and the third author showed that, starting in dimension 3, the central fiber of a locally stable family of varieties in characteristic $p$ needs not satisfy condition $S_2$. This issue does not arise under the weaker $S_2$ conditions (which are all equivalent by \autoref{Hartogs_for_weakened_S_2}).

\begin{thm} \label{thm: fibres-locallystable-F_p-Witt}
Let $C$ be a regular curve over $k$, and $f\colon (X,\Delta)\to C$ be a locally demi-stable family. Then each closed fiber $X_c$ is $S_2$ up to universal homeomorphism, and nodal in codimension one.
\end{thm}
\begin{proof}
The fact that $X_c$ is nodal in codimension one follows from \cite[Lemma 3.3.2]{AP_Normality}. If $X$ is normal then the other properties follow from \cite[Lemma 2.8]{BPRZ} and \autoref{lem: descent_witt_fp-Serre}. So it remains to explain how to handle the non-normal, semi-log canonical case.

Consider the crepant normalization    
    $$(\bar{X},\bar{\Delta}+\bar{X}_c+\bar{D})\longrightarrow (X,\Delta+X_c).$$
Here $\bar{D}$ is a reduced divisor on $\bar{X}$ whose every irreducible component dominates $C$. The induced pair $(\bar{D}^\nu, (\bar{D}^\nu)_c+\Diff_{\bar{D}^\nu}(\bar{\Delta})$
is endowed with a log involution $\tau$ over $C$ such that $X=\bar{X}/R(\tau)$. Let $\tau_c$ be the induced involution of the fiber $(\bar{D}^\nu)_c$, and $R(\tau_c)\rightrightarrows \bar{X}_c$ be the equivalence relation induced by $\tau_c$ and $(\bar{D}^\nu)_c\to \bar{X}_c$: it is a finite equivalence relation because $R(\tau)$ is so. As explained in \cite[Lemma 4.1.2]{Posva_Gluing_surfaces_mixed_char} (the argument there is dimension-free), we have a finite universal homeomorphism $\bar{X}_c/R(\tau_c)\to X_c$. So it is sufficient to show that $\bar{X}_c/R(\tau_c)$ is $S_2$ up to universal homeomorphism.

Consider the weak normalization $\bar{X}_c^{\text{wn}}\to \bar{X}_c$: it is a universal homeomorphism, which is an isomorphism in codimension one because $\bar{X}_c$ is at worst nodal in codimension one (\emph{op.cit.}), and since $\bar{X}_c$ is Cartier it follows from \cite[Lemma 2.8]{BPRZ} that $\bar{X}_c^{\text{wn}}$ is $S_2$. 
Now, the generic points of the intersection $\bar{D}\cap \bar{X}_c$ have codimension one in $\bar{X}_c$ and are regular points of $\bar{D}_c$. This implies the following: Let $\Theta$ be the closure of the generic points of $\bar{D}\cap \bar{X}$ in $\bar{X}_c^{\text{wn}}$. Then we have a finite morphism $\Theta^\nu\to (\bar{D}^\nu)_c$ that is the normalization morphism. Thus $\tau_c$ lifts uniquely to an involution $\widetilde{\tau}_c$ of $\Theta^\nu$ and induces a finite equivalence relation $R(\widetilde{\tau}_c)$ on $\bar{X}_c^{\text{wn}}$. By \cite[Lemma 2.2.1]{Posva_Gluing_surfaces_mixed_char} the quotient $\bar{X}_c^{\text{wn}}/R(\widetilde{\tau}_c)$ is $S_2$. 

Let $R\rightrightarrows \bar{X}_c$ be the equivalence relation generated by the image of $R(\widetilde{\tau}_c)$ in $\bar{X}_c\times\bar{X}_c$. Then $R$ is actually the equivalence relation $R(\tau_c)$, because we have the commutative diagram
        $$\begin{tikzcd}
            \Theta^\nu \arrow[r]\arrow[d] & (\bar{D}^\nu)_c \arrow[d] \\
            \bar{X}_c^\text{wn} \arrow[r] & \bar{X}_c.
        \end{tikzcd}$$
Since $\bar{X}_c^{\text{wn}}\to \bar{X}_c$ is a finite universal homeomorphism, we obtain that the natural comparison map $\bar{X}_c^{\text{wn}}/R(\widetilde{\tau}_c)\to \bar{X}_c/R(\tau_c)$ is also a finite universal homeomorphism. The proof is complete.
\end{proof}

\subsection{Locally stable families with isolated $\bF_p$-, Witt-, or $\bQ_p$-CM fibers}\label{section:non_openness}
We use the examples studied in \autoref{section:examples} to show that neither of the three variants of the CM condition is open in locally stable families of relative dimension $\geq 3$: this is
in stark contrast with the CM condition itself \cite[12.1.1]{EGA_IV3}.

\begin{proposition}\label{prop:Witt_CM_not_open}
Given a flat proper morphism $Y\to T$, the set $\{t\in T\mid X_t \text{ is Witt-CM}\}$ is not necessarily open, even if $Y\to T$ is locally stable.
\end{proposition}
\begin{proof}
Let $S\to T$ be a smooth projective family of K3 surfaces over an affine smooth curve such that for a general closed point $t\neq 0$ the fiber $S_t$ is ordinary, while the closed fiber $S_0$ is supersingular. Such families exist by \cite[Chapter 18, Theorem 3.7]{Huybrechts_Lectures_on_K3}.

Consider the product family $X=S\times_k\bP^1\to T$. If $\mathscr{L}'$ is a relative ample line bundle for $S\to T$, then $\mathscr{L}=\mathscr{L}'\boxtimes\sO(1)$ is relatively ample over $T$ on $X$. It follows from the Künneth formula and from \cite[Chapter 2, Proposition 3.1]{Huybrechts_Lectures_on_K3} that $(X,\mathscr{L})$ satisfies (KV). Let $Y\to T$ be the relative cone over $(X,\mathscr{L})$. By taking $\mathscr{L}'$ sufficiently ample, we may assume that it has no higher cohomology on the fibers of $S\to T$; 
then it follows from Grauert's theorem \cite[III.12.9]{Hartshorne_Algebraic_Geometry} that for any $t\in T$, the fiber $Y_t$ is the cone over $(X_t,\mathscr{L}_t)$. Thus, $Y\to T$ is a finite type flat family of affine cones.

We claim that $Y\to T$ is locally stable. Indeed, if $0,\infty\in \bP^1$
are two distinct points and $\Delta=S\times \{0\}+S\times\{\infty\}$, then $(X,\Delta)$ is log canonical and $K_X+\Delta\sim 0$.
Let $\Delta_Y$ be the closure of the preimage of $ \Delta$ under the projection $Y\setminus \upsilon\to X$. 
By \cite[Lemma 3.1]{kk-singbook}, the pair $(Y,\Delta_Y)$ is lc. In fact, a log resolution is given by the blow-up of the relative vertex, in other words by
	$$\mu\colon \sY=\Spec_X\bigoplus_{n\geq 0} \mathscr{L}^n \to Y.$$
The exceptional divisor $\sE$ is the zero section of the structural morphism $\pi\colon\sY\to X$, and its discrepancy with respect to
$(Y,\Delta_Y)$ is $-1$. Moreover, 
$\mu^{-1}_*\Delta_Y=\pi^{-1}\Delta$ and $\mu^{-1}_*Y_t=\pi^{-1}X_t$. So we find that
		$$K_\sY+\pi^{-1}(\Delta+X_t) + \sE
		=\mu^{-1}(K_Y+\Delta_Y+Y_t).$$
Since $(\sY,\pi^{-1}(\Delta+X_t+\sE)$ is log canoical, we deduce that $(Y,\Delta+Y_t)$ is log canonical as well. This implies that $(Y,Y_t)$ is log canonical for every closed point $t\in T$.

Fix a closed point $t\in T$. As we have seen in \autoref{example:cone_over_K3}, the cone $Y_t$ is Witt--CM if and only if $S_t$ is supersingular. Thus $Y_0$ is Witt-CM while a general $Y_t$ is not Witt-CM, and the proposition is proved.
\end{proof}

\begin{proposition}\label{prop:Qp-CM_not_open}
Given a flat proper family $X\to T$, the set $\{t\in T\mid X_t \text{ is }\bQ_p\text{-CM}\}$ needs not be open, even if $X\to T$ is locally stable.
\end{proposition}
\begin{proof}
The following construction is very similar to that of \autoref{prop:Witt_CM_not_open}, and we leave the details to the reader. 
Let  $A\to T$ be a smooth projective family of abelian varieties over a smooth affine curve $T$ such that
a general fiber $A_t$ is ordinary, and $A_0$ has zero $p$-rank. Such a family can be obtained by taking the relative product
of a family of ordinary elliptic curves degenerating to a supersingular one. Then the cone over $(A,\mathscr{L})$, for a sufficiently
relatively ample line bundle $\mathscr{L}$, is a locally stable family. It follows from \autoref{example:cone_over_abelian_var} that its general fiber is not $\bQ_p$-CM, unlike
the one over $0$.
\end{proof}

\begin{proposition}\label{prop:Fp-CM_not_open}
Given a flat proper family $X\to T$, the set $\{t\in T\mid X_t \text{ is }\bF_p\text{-CM}\}$ needs not be open, even if
$X\to T$ is locally stable.
\end{proposition}
\begin{proof}
Here as well, we shall leave the details to the reader. 
Assume that $p=2$ and let $E\to T$ be a smooth projective family of Enriques surfaces over a smooth affine curve $T$ such that
a general fiber $E_t$ is singular, and $E_0$ is supersingular. Such a family exists by \cite{Liedtke_Arithmetic_moduli_Enriques}. Then the cone over $(A,\mathscr{L})$, for a sufficiently
relatively ample line bundle $\mathscr{L}$, is a locally stable family. It follows from \autoref{example:cone_over_Enriques} that its general fiber is not $\bQ_p$-CM, unlike
the one over $0$.
\end{proof}

\subsection{About closedness in locally stable families}
A fundamental result in characteristic~$0$ \cite[Corollary 1.6]{Kollar-Kovacs-deformations} asserts that being Cohen--Macaulay is a closed condition for locally stable families. One might ask if this behaviour extends to our weak CM conditions:

\begin{question}\label{question:closed_cond?}
Let $C$ be a regular curve over a perfect field $k$ and let $f \colon X \to C$ be a locally stable family of varieties in characteristic $p>0$. 
    Assume that the general fibre of $f$ is Witt--CM (resp.\ $\bF_p$--CM, $\bQ_p$--CM).
    Are all fibres of $f$ Witt--CM (resp.\ $\bF_p$--CM, $\bQ_p$--CM)?
\end{question}

We can phrase a global version of \autoref{question:closed_cond?}, related to it by taking relative cones and using the cone computations from \autoref{section:examples}.

\begin{question}\label{globalquestion:closed_cond?}
    Let $C$ be a regular curve over a perfect field $k$ and let $f \colon X \to C$ be a projective, locally stable family of varieties in characteristic $p>0$. 
    Assume that the general fibre $X_c$ of $f$ satisfies $H^i(X_c, W\cO_{X_c, \bQ}) = 0$  (resp. $H^i(X_{c, \overline{k}}, \bQ_p) = 0$, $H^i(X_{c, \overline{k}}, \bF_p) = 0$) for all $0 < i < \dim(X_c)$. Do all closed fibres of $f$ share the same property?
\end{question}

We hope that this question should be easier, and we can in fact show the smooth version in the Witt and $\bQ_p$-case, whose proof already showcases arguments of more ``analytic'' flavour:

\begin{proposition}\label{smooth_case_closedness}
    Let $f \colon X \to Y$ be a smooth proper morphism, with $Y$ smooth. If the general fibre $X_y$ of $f$ satisfies $H^i(X_y, W\cO_{X_y, \bQ}) = 0$  (resp. $H^i(X_{c, \overline{k}}, \bQ_p) = 0$) for some $i > 0$, then all fibres do.
\end{proposition}
\begin{proof}
    We may assume that $k$ is algebraically closed. As explained in \autoref{rmk:obstr_via_crys_coh}, Witt cohomology corresponds to the part of rational crystalline cohomology with slopes $< 1$, while $\bQ_p$-cohomology corresponds to the slope $0$ part. Hence, it is enough to show that if for $y \in Y$ general, the slopes of $H^i_{\crys}(X_y/K)$ are $\geq 1$ (resp. $> 0$), then this is the case everywhere. Note that combining Berthelot's conjecture (see e.g. \cite[Propositions A.1 and A.7]{Morrow_A_variational_Tate_conjecture_in_crystalline_cohomology}) together with uppersemicontinuity of Newton polygons of $F$-isocrystals (see e.g. \cite[Theorem 3.12]{Kedlaya_Notes_on_isocrystals}), the function sending $y \in Y$ to the Newton polygon of $H^i_{\crys}(X_y/K)$ is upper semicontinuous, so in particular the function sending $y \in Y$ to the smallest slope of $H^i_{\crys}(X_y/K)$ is also upper semicontinuous. If this smallest slope is generically $\geq 1$ (resp $> 0$), then it is the case everywhere.
\end{proof}

On the other hand, we believe that \autoref{globalquestion:closed_cond?} might be false in the $\bF_p$--case property, similarly to the fact that it fails for $\cO$-cohomology (a counter-example is obtained by considering a smooth one-parameter family of Enriques surfaces in characteristic $2$, the general member of which is classical, degenerating to a supersingular one, cf.\ \autoref{example:cone_over_Enriques}). 

Let us give counterexample to the $\bF_p$--CM version of \autoref{question:closed_cond?} in any characteristic: these examples are family versions of the one considered in \cite[\S 5]{Totaro_Failure_Kodaira_vanishing}.
Let us consider the affine regular variety
        $$Y= \left( \bigtimes_{i=1}^n D(x_i+1) \right)
        \times \bA^1_y\times \bA^1_t
        \ \hookrightarrow \
        \bA^{n+2}_{x_\bullet,y,t}$$
equipped with the projection $Y\to \bA^1_t$ onto its last factor. Let $G=\mathbb{Z}/p\mathbb{Z}$ and let it act on $Y$, relatively over $\bA^1_t$, via the automorphism
        $$\sigma\colon \quad 
        x_i\mapsto \frac{x_i}{1+x_i}, \quad 
        y\mapsto y+t, \quad 
        t\mapsto t.$$
We let $X=Y/G$: it is an affine normal variety, and the projection $Y\to \bA^1_t$ factors through a flat finite type morphism $X\to \bA^1_t$.

\begin{thm}\label{thm:non_Fp_CM_central_fiber}
Assume that $n\geq \max\{p,3\}$. Then:
    \begin{enumerate}
        \item $X\to \bA^1_t$ is locally stable (i.e.\ for every closed point $\alpha\in \bA^1_t$, the pair $(X,X_\alpha)$ is lc);
        \item if $\alpha\neq 0$ then $X_\alpha$ is regular;
        \item $X_0$ is not $S_2$ and not $\mathbb{F}_p$-$S_3$,
         while it is Witt--CM.
    \end{enumerate}
\end{thm}
\begin{proof}
We start with the statements about the singularities of the fibers of $X\to \bA^1$. The fixed locus of the $G$-action on $Y$, with reduced structure, is given by $\mathbf{R}=V(x_1,\dots,x_n,t)\subset Y_0$. Thus the $G$-action on $Y_{(t\neq 0)}$ is free and $Y_{(t\neq 0)}\to X_{(t\neq 0)}$ is flat. Hence for $\alpha\neq 0$ the induced morphism $Y_\alpha\to X_\alpha$ is flat, and as $Y_\alpha$ is regular it follows that $X_\alpha$ is regular.

Let $\zeta$ be the generic point of $\mathbf{R}$ in $Y$. Then $G$ acts on $\Spec(\sO_{Y,\zeta})$, freely outside its closed point and trivially on its residue field. If $\xi$ is the image of $\zeta$ in $X$, then by \cite{Fogarty_Depth_rings_of_inv} we deduce that $\depth \sO_{X,\xi}\leq 2$. In fact equality holds, since $X$ is normal and $\xi$ is a point of codimension at least $3$ in $X$. This implies that $\depth \sO_{X_0,\xi}=1$ and so $X_0$ is not $S_2$.

The morphism $Y_0\to X_0$ is $G$-invariant, and induces a comparison morphism $\varphi_0\colon Y_0/G_0\to X_0$. 
The quotient $Y_0/G_0$ is Witt--Cohen--Macaulay by \cite[Lemma 5.1.6]{Bau25}. Since it is isomorphic to the product of $\bA^1_y$ with the quotient of $\bigtimes_i D(x_i+1)$ by the $\bZ/p$-action $x_i\mapsto x_i(1+x_i)^{-1}$, we obtain that it is not $\mathbb{F}_p$-$S_3$ when $n\geq 3$ by combining \cite[Lemma 5.1]{BBK} and \autoref{lem:descent_and_ascent}.

Since $G$ is geometrically reductive over $\bA^1$, the morphism $\varphi_0$ is a finite universal homeomorphism \cite[Theorem 9.1.4]{Alper_Adequate_moduli_spaces}. Therefore $X_0$ is Witt--Cohen--Macaulay but not $\mathbb{F}_p$-$S_3$ by \autoref{lem: descent_witt_fp-Serre}.

It remains to show that $X\to \bA^1$ is locally stable. Each pair $(X,X_\alpha)$ with $\alpha\neq 0$ is snc along $X_\alpha$, so it suffices to show that $(X,X_0)$ is log canonical. The argument of the first paragraph shows that $X_0$ is regular away from the image of $\mathbf{R}\subset Y_0$. Therefore we only need to analyze the singularities of $(X,X_0)$ along the image of $\mathbf{R}$. This is the least straightforward part of the proof, where we need to construction a resolution and compute the discrepancies.

Let us consider the blow-up $b\colon Y'\to Y$ of $\mathbf{R}$ with exceptional divisor. Then $b$ is $G$-equivariant. Let $E$ be the unique $b$-exceptional divisor: clearly $E$ is $G$-invariant and the $G$-action is free outside $E$. We let $X'=Y'/G$, leading to a commutative diagram
        \begin{equation}\label{eqn:blow_up_diagram}
        \begin{tikzcd}
        Y' \arrow[rr, "q'"] \arrow[d, "b"] && X' \arrow[d, "\mathfrak{b}"] \\
        Y \arrow[rr, "q"]\arrow[dr] && X \arrow[dl] \\
        & \bA^1_t
        \end{tikzcd}
        \end{equation}
where $q$ and $q'$ are the quotient morphisms and $\mathfrak{b}\colon X'\to X$ is birational. Since $E$ is $G$-invariant, $\mathfrak{b}$ has a unique exceptional divisor $F=q'(E)$ with center $c_X(F)=q(\mathbf{R})$ on $X$.

\begin{claim}\label{claim:qt_pair_is_lc}
$(X',\mathfrak{b}_*^{-1}X_0)$ is log canonical.
\end{claim}
\begin{proof}\renewcommand{\qedsymbol}{$\lozenge$}
Since $q'$ is \'{e}tale away from $E$ and $(Y',b_*^{-1}Y_0)$, we only have to prove the claim along $q'(E)$.
We start by looking on the standard blow-up chart $D_+(t)\subset Y'$ chart where $t=s'$, $x_i=u_i's'$ for $i=1,\dots,n$ and $y=y$ we have
        $$\sigma\colon \quad 
        u_i'\mapsto \frac{u_i'}{1+u'_is'}, \quad 
        y\mapsto y+s', \quad 
        s'\mapsto s'.$$
The scheme-theoretic fixed locus of the $G$-action on $D_+(t)$ is defined by the ideal $I_{D_+(t)}$ generated by the differences $\sigma(u_i')-u_i'$ for $i=1,\dots,n$, $\sigma(y)-y$ and $\sigma(s')-s'$. Hence $I_{D_+(t)}=(s')$ is principal. As $b_*^{-1}X_0\cap D_+(t)=V(s')$ and $s'$ is $G$-invariant, by \cite[Theorem 2 and Proposition 6]{Kiraly_Lutkebohmert_Group_action_of_prime_order} 
(see also \cite[Theorem 2.6]{Totaro_Terminal_non_CM_3folds}) we deduce that $(X',\mathfrak{b}_*^{-1}X_0)$ is snc, and hence lc, on $q'(D_+(t))$.

Next we analyze the situation on the blow-up charts $D_+(x_i)$. By symmetry it suffices to do so on $D_+(x_1)$, where $x_1=u_1$, $x_i=u_1u_i$ for $i=2,\dots,n$, $y=y$ and $t=u_1s$. We compute that
    $$\sigma\colon \quad 
    u_1\mapsto \frac{u_1}{1+u_1}, \quad 
    u_i\mapsto u_i \cdot \frac{1+u_1}{1+u_1u_i} \ \ (i=2,\dots,n), \quad 
    y\mapsto y+u_1s, \quad
    s\mapsto s\cdot (1+u_1).$$
It follows that
        \begin{equation*} 
        I_{D_+(x_1)}=\big(
        u_1^2,u_1u_i(1-u_i),u_1s \mid i=2,\dots,n\big).
        \end{equation*}
The radical of this ideal is $(u_1)$: this implies that for any $\mathbf{y}\in E\cap D_+(x_1)=V(u_1)$, the $G$-action restrict to an action on the local ring $\sO_{Y',\mathbf{y}}$ with trivial action on the residue field. 

Fix such a closed point $\mathbf{y}$ with image $\mathbf{x}=q'(\mathbf{y})$. We distinguish two cases.
\begin{enumerate} 
\item Suppose that $I_{D_+(x_1)}$ is principal at $\mathbf{y}$. Then by 
\cite[Theorem 2]{Kiraly_Lutkebohmert_Group_action_of_prime_order} 
we find that $\mathbf{x}$ is a regular point of $X'$.
In case $\mathbf{x}$ lies on $\mathfrak{b}_*^{-1}X_0$, let $J$ be the ideal of $\mathfrak{b}_*^{-1}X_0$ in $\sO_{X',\mathbf{x}}$. Then $J$ is principal, and so is $J\sO_{Y',\mathbf{y}}$. Set-theoretically the latter ideal cuts out $b_*^{-1}Y_0$, and so
        $$\sqrt{J\sO_{Y',\mathbf{y}}}=(s).$$
This implies that $J\sO_{Y',\mathbf{y}}=(sf)$ for some $f\in \sO_{Y',\mathbf{y}}$. As $q'$ is \'{e}tale outside $E$, we see that $J\sO_{Y',\mathbf{y}}$ is already radical outside $E$, and so $f$ is a unit away from $E$. But then either $V(f)=mE$ for some $m>0$, or $f$ is invertible: the first case cannot happen, and so we find that $J\sO_{Y',\mathbf{y}}=\sqrt{J\sO_{Y',\mathbf{y}}}=(s)$. In particular $J\sO_{Y',\mathbf{y}}\not\subset\fm_{Y',\mathbf{y}}^2$. The point of these observations is that if $J\subset \fm_{X',\mathbf{x}}^2$ then $J\sO_{Y',\mathbf{y}}\subset\fm_{Y',\mathbf{y}}^2$, which cannot happen by what we have said: so necessarily $J$ is generated by a local parameter. Therefore $\mathfrak{b}_*^{-1}X_0$ is regular at $\mathbf{x}$, and so $(X',\mathfrak{b}_*^{-1}X_0)$ is log canonical at $\mathbf{x}$.

\item Assume that $I_{D_+(x_1)}$ is not principal at $\mathbf{y}$. In this case we must have $s=0$ and $u_i(1-u_i)=0$ for $i=2,\dots,n$ at $\mathbf{y}$. For $i=1,\dots,n+2$ we let
        $$v_i=\begin{cases}
        u_i-u_i(\mathbf{x}) & \text{if }i\leq n, \\
        y-y(\mathbf{x}) & \text{if }i=n+1, \\
        s & \text{if }i=n+2.
        \end{cases}$$
Then $v_1,\dots,v_{n+2}$ is a system of parameters of $\sO_{Y',\mathbf{y}}$. It is easily computed that $\sigma(v_i)-v_i\in (v_1)$ for every $i$ and that $\sigma(v_1)-v_1=v_1^2\cdot (\text{unit})$. So we are in position to apply \cite[Theorem 2.2]{Totaro_Terminal_non_CM_3folds} with $e=s=u_1$. We get that: there exists a commutative square of affine local integral schemes
        $$\begin{tikzcd}
        W \arrow[d, "\lambda"] \arrow[r, "q_W"] & Q \arrow[d, "\varpi"] \\
        \Spec(\sO_{Y',\mathbf{y}}) \arrow[r, "q"] & \Spec(\sO_{X',\mathbf{x}})
        \end{tikzcd}$$
where:
    \begin{itemize}
        \item $Q$ is regular,
        \item $W$ is endowed with a $G\times \mu_p$-action,
        \item $\lambda$ is the quotient by the $\mu_p$-action, $q_W$ the quotient by the $G$-action, and
        \item $\varpi$ is the quotient by the induced $\mu_p$-action on $Q$.
    \end{itemize}
So it follows that $\sO_{X',\mathbf{x}}$ has klt singularities \cite[Proposition 4.1.1]{Posva_Sing_of_qt_by_1_foliations}. 

In case $\mathbf{y}\in b_*^{-1}Y_0=V(v_{n+2})$, notice that $\sigma(v_{n+2})-v_{n+2}=v_{n+2}v_1$. So we also see that $v_1$ is the greatest common divisor of the $\sigma(v_i)-v_i$ for $i=1,\dots,n+2$. Therefore we can apply \cite[Theorem 4.1.(3)]{Totaro_Terminal_non_CM_3folds}, and find that: there is a local parameter $h$ on $Q$ that is a $\mu_p$-eigenfunction and such that $\varpi^{-1}(\mathfrak{b}_*^{-1}X_0)=V(h)$. Let $\sF$ be the $1$-foliation on $Q$ induced by the $\mu_p$-action: then $\sF$ is lc by \cite[Corollary 3.0.7]{Posva_Sing_of_qt_by_1_foliations}, $V(h)$ is $\sF$-invariant since $h$ is a $\mu_p$-eigenfunction, and $(Q,V(h))$ is lc since $Q$ is regular and $h$ is a local parameter. Thus by \cite[Theorem 4.2.5]{Posva_Sing_of_qt_by_1_foliations} we obtain that $(X',\mathfrak{b}^{-1}_*X_0)$ is log canonical at $\mathbf{x}$.
\end{enumerate}
The claim is therefore proved.
\end{proof}

We are now in position to conclude. Write
        $$K_{X'}+\mathfrak{b}_*^{-1}X_0-aF=
        \mathfrak{b}^*(K_X+X_0).$$
If we show that $a\geq 0$, then it will follow from \autoref{claim:qt_pair_is_lc} and linearity properties of discrepancies that $(X,X_0)$ is lc. We pullback $K_X+X_0$ two ways in \autoref{eqn:blow_up_diagram} to compute $a=a(F;X,X_0)$. Since $q$ is \'{e}tale in codimension one and $Y_0$ is $G$-invariant, we have $q^*(K_X+X_0)=K_Y+Y_0$. Moreover,
        \begin{equation}\label{eqn:1st_pullback}
        b^*(K_Y+Y_0)=K_{Y'}+b_*^{-1}Y_0-(n-1)E.
        \end{equation}
On the other hand the divisorial part of the schematic fixed locus of the $G$-action on $Y'$ is $E$, as we have seen during the proof of \autoref{claim:qt_pair_is_lc}. So by \cite[Lemma 3.1]{Totaro_Terminal_non_CM_3folds} we have 
    $$q'^*K_{X'}=K_{Y'}-(p-1)E.$$ 
We have $q'^*(\mathfrak{b}_*^{-1}X_0)=b_*^{-1}Y_0$ since $G$ does not act trivially on (the strict transform of) $Y_0$. To compute $q'^*F$, observe that with the notations of \autoref{claim:qt_pair_is_lc} we have 
    $$\sO_{Y',E}=k[u_\bullet,y,s]_{(u_1)} \quad 
    \text{and} \quad 
    \ord_E(\sigma(u_1)-u_1)=2>1=\ord_E(\sigma(y)-y).$$
Thus the ramification of the $G$-action along $E$ is fierce \cite[\S 3]{Totaro_Terminal_non_CM_3folds} and so $q'^*F=E$. Hence
        \begin{equation}\label{eqn:2nd_pullback}
        q'^*\mathfrak{b}^*(K_X+X_0)=K_{Y'}+b_*^{-1}Y_0-(p-1+a)E
        \end{equation}
As $q\circ b=\mathfrak{b}\circ q'$, by comparing \autoref{eqn:1st_pullback} and \autoref{eqn:2nd_pullback} we get that $p-1+a=n-1$. So $a=n-p$ is non-negative if and only $n\geq p$. The proof is complete.
\end{proof}

\appendix
\section{Witt vectors and cones} \label{appendix: witt-cones}
In this appendix we study the interactions between the functors $W_n(-)$ and $\Proj(-)$ on graded rings. The graded rings that we consider in practice are always graded by a monoid that is abstractly isomorphic to $\mathbb{N}$. So the definitions and results of the relevant parts of \cite{EGA_II} are valid in our context. However, by applying the functor $W_n(-)$ we will be led to consider rings whose natural grading is indexed by $\frac{1}{p^{n-1}}\mathbb{N}$. It would be extremely confusing to rescale the grading every time, especially as $n$ varies. Moreover, the theory of Witt vectors makes heavy use of the Frobenius $F\colon W_n(-)\to F_*W_n(-)$, of the Verschiebung $V\colon F_*W_n(-)\to W_{n+1}(-)$ and of the restriction $R\colon W_{n+1}(-)\to W_n(-)$, so we would like to consider them as graded operators even though the grading monoids are not the same on the source and the target. Following \cite[\S 7.2]{KTTWYY_Quasi_F-splittings_II}, we work with $\mathbb{Q}_{\geq 0}$-gradings to solve both issues at once.

\subsection{Homogeneous spectra of $\mathbb{Q}_{\geq 0}$-graded rings}
In this sub-section we lay down some basic definitions for such graded rings.

\medskip
A $\mathbb{Q}$-\emph{graded ring} is a ring $R$ which, as an abelian group, decomposes as $R=\bigoplus_{\alpha\in \mathbb{Q}} R_\alpha$, and such that the multiplication law verifies $R_\alpha\cdot R_\beta\subseteq R_{\alpha+\beta}$. 

A graded morphism of $\mathbb{Q}$-graded rings is a ring morphism $\varphi\colon R\to R'$ such that $\varphi(R_\alpha)\subseteq R'_{\alpha}$ for every $\alpha\in \mathbb{Q}$.

Let $R$ be a $\mathbb{Q}$-graded ring, and take an homogeneous element $f\in R_\alpha$. Then the localisation $R_f=R[1/f]$ is naturally $\mathbb{Q}$-graded: if $x\in R_\beta$ then $x/f^s$ has degree $\beta-s\alpha$. We denote by $R_{(f)}$ the sub-ring of $R_f$ consisting of elements of degree $0$. 

\begin{lemma}\label{lemma:localiz_at_power}
 If $f\in R_{n/m}$ with $n,m\in\mathbb{Z}$ and $m\neq 0$ then we have a canonical $R$-algebras isomorphism $R_f=R_{f^m}$ that restricts to $R_{(f)}=R_{(f^m)}$.
\end{lemma}
\begin{proof}
The localization $R_{f^m}$ contains an inverse of $f$, namely $\frac{f^{m-1}}{f^m}$. So the universal property gives the morphism
        $$\phi\colon R_f\to R_{f^m}, \quad \frac{x}{f}\mapsto \frac{xf^{m-1}}{f^m}$$
which is unique with the property of being a morphism of $R$-algebras. Since $R_f$ has an inverse of $f^m$, namely $1/f^m$, the same argument gives a morphism $\phi'\colon R_{f^m}\to R_f$ in the other direction. It is easy to check that $\phi'\circ \phi=\id$, and we leave the verification of $\phi\circ\phi'=\id$ to the reader. So $\phi$ is the desired isomorphism, and its explicit description makes evident that it restricts to $R_{(f)}\cong R_{(f^m)}$.
\end{proof}

There is an obvious notion of $\mathbb{Q}_{\geq 0}$-graded $R$-module $M=\bigoplus_\alpha M_\alpha$ and of $\mathbb{Q}_{\geq 0}$-graded $R$-module morphism. If $f\in R_\alpha$ then $M\otimes_R R_f$ is naturally $\mathbb{Q}$-graded: if $m\in M_\beta$ and $s\in \mathbb{N}$ then the degree of $m/f^s$ is $\beta-s\alpha$. We define $M_{(f)}$ to be the sub-module of those elements of degree $0$.


From we on we restrict our attention to $\mathbb{Q}_{\geq 0}$-graded ring, i.e.\ $\mathbb{Q}$-graded rings $R$ with $R_\alpha=0$ for $\alpha<0$. The \emph{irrelevant ideal} of $R$ is the ideal $R_+=\bigoplus_{\alpha >0}R_\alpha$. A prime ideal $\mathfrak{p}$ of $R$ is \emph{homogeneous} if $\mathfrak{p}=\bigoplus_{\alpha} (\mathfrak{p}\cap R_\alpha)$.

The set of homogeneous prime ideals of $R$ that do not contain $R_+$ is denoted $\Proj(R)$. For $f\in R$ homogeneous, let $D_+(f)=\{\mathfrak{p}\in \Proj(R)\mid f\notin \mathfrak{p}\}$. For a subset $E\subset R$, we let 
$V_+(E)=\{\mathfrak{p}\in \Proj(R)\mid E\subset \mathfrak{p}\}$. 

\begin{lemma}\label{lemma:basis_of_Proj}
The sets $D_+(f)$, as $f$ runs through the homogeneous elements of $R_+$, is a basis of topology on $\Proj(R)$. Moreover, it is sufficient to consider those $f$ \emph{of integer degrees}.
\end{lemma}
\begin{proof}
One sees as in \cite[2.3.4]{EGA_II} that the collection $\{D_+(f)\}$, as $f$ runs through the homogeneous elements of $R_+$, is a basis of topology for $\Proj(R)$. As $D_+(f)=D_+(f^n)$ for any integer $n\geq 1$, we can restrict to those homogeneous elements with integer degrees. 
\end{proof}

\begin{proposition}\label{prop:Proj_Q_graded_ring}
There is a scheme structure on $\Proj(R)$ such that $D_+(f)\cong \Spec(R_{(f)})$ for every homogeneous $f\in R_+$.
\end{proposition}
\begin{proof}
Taking in account that $D_+(f)=D_+(f^n)$ and $\Spec(R_{(f)})\cong \Spec(R_{(f^n)})$ for every integer $n\geq 1$, the result is proven as in \cite[2.4.2]{EGA_II}. (Tracing back the references, the fact that it suffices to consider homogeneous elements of integer degrees is useful for the analog of \cite[2.2.2]{EGA_II} in our context).
\end{proof}

Let $M$ be a $\mathbb{Q}_{\geq 0}$-graded $R$-module. There exists a quasi-coherent $\sO_{\Proj(R)}$-module $\widetilde{M}$ on $\Proj(R)$ with $\widetilde{M}(D_+(f))=M_{(f)}$ for every $f\in R_+$ homogeneous, the restriction maps being the obvious ones: this is proved as in \cite[2.5.2]{EGA_II}.

In particular, we define the Serre sheaf $\sO_{\Proj(R)}(q)$, for $q\in \mathbb{Q}$, as the quasi-coherent sheaf of modules associated to the graded $R$-module $R(q)$, where $R(q)_\alpha=R_{q+\alpha}$. Then by definition, for $f\in R_+$ homogeneous we have $\Gamma(D_+(f),\sO(q))=R[1/f]_q$.

\begin{remark}\label{rmk:pathologies_Serre_sheaves}
The sheaves $\sO(q)$ are badly behaved without further assumptions on the graded ring $R$. Typically they fail to be invertible on $\Proj(R)$; it is usually not true that $\sO(q)\otimes\sO(q')=\sO(q+q')$; and they can be zero, even though $R(q)$ is not the zero module. 

Here is an example of the latter: suppose that $R_\alpha=0$ when $\alpha\notin \frac{1}{m}\mathbb{N}$, and take $q\in \mathbb{Q}_{\geq 0}\setminus \frac{1}{m}\mathbb{N}$. Then $R(q)\neq 0$ (unless $R$ is the trivial ring), as $R(q)_{\frac{n}{m} -q}=R_{\frac{n}{m}}$ when $n$ is an integer. However, if $0\neq f\in R_+$ is homogeneous of degree $\frac{n}{m}$ and $x/f^s$ belongs to $R(q)_{(f)}$ then $x\in R_{\frac{ns}{m}+q}=0$, so in fact $R(q)_{(f)}=0$. So $\sO(q)=0$ in this case.
\end{remark}

\begin{proposition}\label{prop:proj_from_affine_cone}
Let $C=\Spec(R)$, $\upsilon =\{R_+\}\in C$ and $X=\Proj(R)$. Then there is a morphism
        $$\pi=\pi_R\colon C\setminus\{\upsilon\} \longrightarrow X$$
such that:
    \begin{enumerate}
        \item $\pi$ is affine and surjective (but usually \emph{not} a $\mathbb{G}_m$-bundle);
        \item for $f\in R_+$ homogeneous, we have $\pi^{-1}(D_+(f))=D(f)$ and the (co-)restriction $\pi\colon D(f)\to D_+(f)$ corresponds to the inclusion $R_{(f)}\hookrightarrow R_f$;
        \item $\pi_*\sO_{C\setminus \{\upsilon\}}=
        \bigoplus_{q\in \mathbb{Q}}\sO_X(q)$.
    \end{enumerate}
\end{proposition}
\begin{proof}
The existence of $\pi$ and its first two asserted properties are proved as in \cite[8.3.6]{EGA_II}. Let us compute $\pi_*\sO_{C\setminus \{\upsilon\}}$: for $f\in R_+$ homogeneous we have
    \begin{eqnarray*}
        \pi_*\sO_{C\setminus \{\upsilon\}}(D_+(f)) &=&
        \Gamma(D(f),\sO_C) \\
        &=& 
        R_f \\
        &=& \bigoplus_{q\in \mathbb{Q}} R[1/f]_q \\
        &=& \Gamma\left(
        D_+(f),\bigoplus_{q\in \mathbb{Q}} \sO_X(q)
        \right)
    \end{eqnarray*}
as claimed.
\end{proof}

\subsection{Witt vectors and graded rings}\label{section:Witt_of_graded_rings}
Let $R$ be a $\mathbb{Q}_{\geq 0}$-graded $\bF_p$-algebra, and $n\geq 1$ be an integer. Let us recall:

\begin{proposition}[{\cite[Proposition 7.1]{KTTWYY_Quasi_F-splittings_II}}]\label{prop:Wn_of_graded_ring}
The ring $W_nR$ is naturally $\mathbb{Q}_{\geq 0}$-graded as follows:
        $$(W_nR)_\alpha=\{(a_0,\dots,a_{n-1})\mid 
        a_i\in R_{p^i\alpha}\}.$$
Furthermore, if $r\geq 1$ is an integer, define
        $$(F^r_*W_nR)_\alpha:=
        F_*^r\left((W_nR)_{p^r\alpha}\right)
        \quad \text{for }\alpha\in \mathbb{Q}_{\geq 0}.$$
Then:
    \begin{enumerate}
        \item $F^r_*W_nR=\bigoplus_\alpha (F^r_*W_nR)_\alpha$ is a graded $W_nR$-module;
        \item the Frobenius operator
        $F\colon W_nR\to F_*W_nR$ is a graded morphism of $W_n(R)$-modules;
        \item the restriction operator
        $R\colon W_{n+1}R\to W_nR$ is a graded morphism of rings;
        \item the Verschiebung operator $V\colon F_*W_nR\to W_{n+1}R$ is a graded morphism of $W_{n+1}R$-modules. Here the module structure structure on the source is induced by the exact sequence \autoref{eqn:F_V_exact_sequence}.     
    \end{enumerate}
\end{proposition}

Thus we can define and study $\Proj(W_nR)$.
We use the following notation: given $f\in R$, we denote its \emph{$n$-th truncated Teichmüller lift} to be the element $\underline{f}_n=(f,0,\dots,0)\in W_nR$. If there is no risk of confusion, we simply write $\underline{f}$. The application $f\mapsto \underline{f}$ is multiplicative, but usually not additive \cite[IX, \S 1, n.6, Proposition 4]{Bourbaki_AC_8-9}.

\begin{lemma}\label{lemma:properties_Teich_lift}
Let $\mathbf{a}=(a_0,a_1\dots,a_{n-1})\in W_nR$ and write $a_0=a$. Then:
    \begin{enumerate}
        \item $\mathbf{a}=\underline{a}+(0,a_1,\dots,a_{n-1})$;
        \item $(0,a_1,\dots,a_{n-1})$ is nilpotent (in fact its $n$-th power is zero);
        \item $\underline{a}\cdot (b_0,\dots,b_{n-1})=
        (ab_0,a^pb_1,\dots,a^{p^{n-1}}b_{n-1})$ for all $(b_0,\dots,b_{n-1})\in W_nR$; in particular $\underline{1}=1$.
        \item $\mathbf{a}$ is homogeneous of degree $\alpha$ if and only if $a$ is homogeneous of degree $\alpha$.
    \end{enumerate}
\end{lemma}
\begin{proof}
The first property is a special case of \cite[IX, \S 1, n.6, Lemme 4]{Bourbaki_AC_8-9}, the second one follows from \cite[IX, \S 1, n.8, Corollaire]{Bourbaki_AC_8-9}, and the third one is \cite[IX, \S 1, n.6, Proposition 4]{Bourbaki_AC_8-9}. The last assertion is immediate by the previous proposition.
\end{proof}

\begin{lemma}\label{lemma:basis_of_Proj(Wn)}
An open cover of $\Proj(W_nR)$ is given by the collection $\{D_+(\underline{f})\}$ where $f$ runs through the homogeneous elements of $R_+$.
\end{lemma}
\begin{proof}
By \autoref{lemma:basis_of_Proj} we know that an open cover of $\Proj(W_nR)$ is given by $\{D_+(\mathbf{f})\}$ where $\mathbf{f}=(f,f_1,\dots,f_{n-1})$ runs through the homogeneous elements of $(W_nR)_+$. But as $\mathbf{f}-\underline{f}$ is nilpotent, we have $D_+(\mathbf{f})=D_+(\underline{f})$ as sets. (It is not difficult to see that the equality upgrades as a canonical isomorphism of affine schemes.)
\end{proof}

Let $f\in R_+$ be homogeneous. By applying $W_n(-)$ to the localization morphism $R\to R_f$ we obtain the morphism
        $$w_f\colon W_nR\to W_n(R_f), \quad 
        (a_0,\dots,a_{n-1})\mapsto 
        \left(\frac{a_0}{1},\dots, \frac{a_{n-1}}{1}\right),$$
see \cite[IX, \S 1, n.7, (43)]{Bourbaki_AC_8-9}.

\begin{lemma}\label{lemma:Wn_and_localization}
The morphism $w_f$ above induces a graded isomorphism
$(W_nR)_{\underline{f}}\cong W_n(R_f)$.
\end{lemma}
\begin{proof}
Notice that $\underline{f^{-1}}\in W_n(R_f)$ is an inverse of $\underline{f}$ by multiplicativity of Teichmüller lifts. So $w_f$ extends to a morphism $w'_f\colon (W_nR)_{\underline{f}}\to W_n(R_f)$, given explicitly by
        $$w'_f\colon 
        (\underline{f})^{-1}\cdot (a_0,\dots,a_{n-1})
        \mapsto 
        \underline{f^{-1}}\cdot \left(\frac{a_0}{1},\dots, \frac{a_{n-1}}{1}\right).$$
It is easy to check, using \autoref{lemma:properties_Teich_lift}, that if $f$ and $\mathbf{a}=(a_0,\dots,a_{n-1})$ are homogeneous, then $(\underline{f})^{-1}\cdot \mathbf{a}$ and its image through $w_f'$ are homogeneous of the same degree. This shows that $w'_f$ is a graded morphism of rings; the fact that it is bijective is well-known, and left to the reader.
\end{proof}


\begin{proposition}\label{prop:Wn_commutes_with_Proj}
We have a canonical isomorphism $\Proj(W_nR)\cong W_n\Proj(R)$.
\end{proposition}
\begin{proof}
By \autoref{lemma:basis_of_Proj(Wn)}, an open cover of $\Proj(W_nR)$ is given by the $D_+(\underline{f})$ where $f$ runs through the homogeneous elements of $R_+$. By \autoref{prop:Wn_of_graded_ring} we have $W_n(R_f)_0=W_n(R_{(f)})$; combining this equality with \autoref{lemma:Wn_and_localization}, we obtain a ring isomorphism
        $$w_{(f)}\colon W_n(R_{(f)})\overset{\sim}{\longrightarrow} 
        (W_nR)_{(\underline{f})}$$
This shows that we have an affine surjective morphism
        $$\rho=\bigsqcup_{f\in R_\alpha, \ \alpha>0}\rho_{(f)}\colon \bigsqcup_{f\in R_\alpha, \ \alpha>0} \Spec W_n(R_{(f)})
        \longrightarrow \Proj(W_nR)$$
where each $\rho_{(f)}$ is an open immersion. We claim that $\rho$ descends to a scheme morphism $\varrho \colon W_n\Proj(R)\to \Proj(W_nR)$: it suffices to show that the diagram
        $$\begin{tikzcd}
        W_n(R_{(f)}) \arrow[rrr, "w_{(f)}"] \arrow[dr]
        &&& (W_nR)_{(\underline{f})} \arrow[dl]
        \\
        & W_n(R_{(fg)}) \arrow[r, "w_{(fg)}"] & (W_nR)_{(\underline{fg})} & \\
        W_n(R_{(g)}) \arrow[rrr, "w_{(g)}"] \arrow[ur]
        &&& (W_nR)_{(\underline{g})} \arrow[ul]
        \end{tikzcd}$$
commutes, where the unnamed arrows are the obvious localization maps. We leave the verification to the reader. Now $\varrho \colon W_n\Proj(R)\to \Proj(W_nR)$ is by construction a surjective open immersion, so it is the desired isomorphism.
\end{proof}

By definition $w_{(f)}$ is the (co-)restriction of the isomorphism of $w'_f\colon (W_nR)_{\underline{f}}\cong W_n(R_f)$ of \autoref{lemma:Wn_and_localization}. In view of the description of the morphism $\pi_{(-)}$ in \autoref{prop:proj_from_affine_cone}, we obtain the following: if $\upsilon=\{R_+\}\in \Spec(R)$ and $\upsilon_n=\{(W_nR)_+\}\in \Spec(W_nR)$, then the isomorphism of \autoref{prop:Wn_commutes_with_Proj} fits into a commutative diagram
    \begin{equation}\label{eqn:proj_from_Wn_affine_cone}
    \begin{tikzcd}
        \Spec(W_nR)\arrow[r, "\sim" below, "j_n(R)" above] & W_n\Spec(R) \\
        \Spec(W_nR)\setminus \{\upsilon_n\} \arrow[r, "\sim"] \arrow[d, "\pi_{W_nR}"] \arrow[u, hook]
        & W_n(\Spec(R)\setminus \{\upsilon\}) 
        \arrow[d, "W_n(\pi_R)"] \arrow[u, hook]\\
        \Proj(W_nR)\arrow[r, "\sim"] & W_n\Proj(R)
    \end{tikzcd}
    \end{equation}
where $j_n$ is the natural isomorphism of functors
$\Spec\circ W_n\cong W_n\circ \Spec$.

\begin{notation}
    In what follows, let us write $X_n=\Proj(W_nR)$. 
\end{notation}

\begin{lemma}\label{lemma:thickening_of_Proj}
Fix some integers $n,m\geq 1$. Then the restriction $R^m\colon W_{n+m}R\to W_nR$ induces a thickening (\footnote{I.e.\ a closed embedding whose sheaf of ideals contain only nilpotents.}) $\iota_{n,n+m}\colon X_n\hookrightarrow X_{n+m}$. Under the isomorphisms of \autoref{prop:Wn_commutes_with_Proj}, this corresponds to the thickening $W_nX_1\hookrightarrow W_{n+m}X_1$.
\end{lemma}
\begin{proof}
We know (\autoref{prop:Wn_of_graded_ring}) that $R^m$ is a graded morphism of rings. Since it is surjective, it induces a scheme morphism $\iota_{n,n+m}\colon X_n\to X_{n+m}$. The kernel of $R^m$ consists of the elements $(a_0,\dots,a_{n+m-1})$ such that $a_i=0$ for $n\leq i\leq n+m-1$, and by \autoref{lemma:properties_Teich_lift} the $n+m$-th power of these elements are zero. So $\iota_{n,n+m}$ is a thickening. We leave the verification of the last assertion to the reader.
\end{proof}

\begin{lemma}\label{lemma:Frob_on_Wn_of_Proj}
For each $n\geq 1$, the Frobenius $F^r\colon W_nR\to F_*^rW_nR$ induces a universal homeomorphism $F^r\colon X_n\to X_n$, and the diagrams
    $$\begin{tikzcd}
    X_n \arrow[rr, hook, "\iota_{n,n+m}"] \arrow[d, "F^r"] &&
    X_{n+m} \arrow[d, "F^r"] \\
    X_n \arrow[rr, hook, "\iota_{n,n+m}"] && X_{n+m}
    \end{tikzcd}$$
commute for every $n,m\geq 1$.
\end{lemma}
\begin{proof}
Recall that $F\colon W_nR\to F_*^rW_nR$ is a graded ring morphism (\autoref{prop:Wn_of_graded_ring}); since $F^r(a_0,\dots,a_{n-1})=(a_0^{p^r},\dots,a_{n-1}^{p^r})$ \cite[IX, \S 1, n.8, Proposition 5]{Bourbaki_AC_8-9}, we see that the induced morphism $\Proj(F_*^rW_nR)\dashrightarrow \Proj(W_nR)$ is defined everywhere. We have an isomorphism $F_*^rW_nR\cong W_nR$, which is the identity on elements but rescale the grading by a factor $p^r$. This gives $\Proj(F_*^rW_nR)\cong \Proj(W_nR)$. The commutativity of the diagram is left to the reader. For $n=1$ the morphism $F^r$ is the usual absolute Frobenius, in particular a universal homeomorphism; as a thickening is a universal homeomorphism, we deduce that $\iota_{1,n}\circ F^r=F^r\circ \iota_{1,n}$ is a universal homeomorphism. By \stacksproj{02HM} we deduce that $F^r\colon X_n\to X_n$ is a universal homeomorphism.
\end{proof}

The scheme $X_n$ is endowed with the Serre sheaves $\sO_n(q)=\sO_{X_n}(q)$ for $q\in \mathbb{Q}$, corresponding to the graded $W_nR$-modules $(W_nR)(q)$. Note that these sheaves are trivial when $q\notin \frac{1}{p^{n-1}}\mathbb{N}$ by \autoref{rmk:pathologies_Serre_sheaves}, and recall that
        \begin{equation}\label{eqn:Serre_sheaf_on_basic_open}
        \Gamma\left(D_+(\underline{f}), \sO_n(q)
        \right)=
        (W_nR)[1/\underline{f}]_q
        \end{equation}
for any $f\in R$ homogeneous.

The exact sequence \autoref{eqn:F_V_exact_sequence}, combined with \autoref{prop:Wn_of_graded_ring}, yields the relations between these Serre sheaves, for varying $n$ and $q$, along the thickenings $\iota_{\bullet,\bullet}$. First of all, we have:

\begin{proposition}\label{prop:identification_Serre_sheaves}
Let $n,m\geq 1$ be integers and $q\in \mathbb{Q}$. Then:
    \begin{enumerate}
        \item $(\iota_{n,n+m})_*\sO_m(q)$ is the quasi-coherent sheaf on $X_{n+m}$ associated to the $W_{n+m}R$-module $(W_nR)(q)$;
        \item $F^m_*(\iota_{n,n+m})_*\sO_n(p^mq)$ the quasi-coherent sheaf on $X_{n+m}$ associated to the $W_{n+m}R$-module $\big(F^m_*(W_nR)\big)(q)$.
    \end{enumerate}
\end{proposition}
\begin{proof}
Let $f\in R_+$ be homogeneous. We have:
    \begin{eqnarray*}
        \Gamma\left(D_+(\underline{f}_{n+m}),
        (W_nR)(q)^{\sim}
        \right) 
        &=&
        (W_nR)(q)_{(\underline{f})} \\
        &=& 
        \Gamma\left(D_+(\underline{f}_{n}),
        (W_nR)(q)^{\sim}
        \right)  \\
        &=&
        \Gamma\left(D_+(\underline{f}_{n}),
        \sO_n(q)
        \right).
    \end{eqnarray*}
Recall that $\iota_{n,n+m}$ is an homeomorphism, and take the open set $D_+(\underline{f}_n)$ in $X_n$ to $D_+(\underline{f}_{n+m})$ in $X_{n+m}$. So we have
        $$\Gamma\left(D_+(\underline{f}_{n+m}),
        (W_nR)(q)^{\sim}
        \right) =
        \Gamma\left(D_+(\underline{f}_{n+m}),
        (\iota_{n,n+m})_*\sO_n(q)
        \right).$$
This identification is compatible with the restriction maps along the inclusions $D_+(\underline{fg})\hookrightarrow D_+(\underline{f})$, as is easily seen. So $(W_nR)(q)^{\sim}=(\iota_{n,n+m})_*\sO_n(q)$ as claimed. 

The second point is proved similarly: using \autoref{prop:Wn_of_graded_ring} we find equalities
         $$\Gamma\left(D_+(\underline{f}_{n+m}),
        (F_*^mW_nR)(q)^{\sim}
        \right) =
        \Gamma\left(D_+(\underline{f}_{n+m}),
        (\iota_{n,n+m})_*F^m_*\sO_n(p^mq)
        \right),$$
that are compatible with restrictions to smaller basic open subsets. So 
    $$(F^m_*W_nR)(q)^{\sim}=
    (\iota_{n,n+m})_*F^m_*\sO_n(p^mq)=
    F^m_*(\iota_{n,n+m})_*\sO_n(p^mq)$$
where we have used \autoref{lemma:Frob_on_Wn_of_Proj} for the last equality.
\end{proof}

The main exact sequences are given by the following proposition:

\begin{proposition}\label{prop:exact_seq_Serre_sheaves}
Let $n,m\geq 1$ be integers and $q\in \mathbb{Q}$. Then we have an exact sequence
    \begin{equation}\label{eqn:exact_seq_Serre_sheaves}
    \begin{tikzcd}
        0 \arrow[r] &
        F^m_*(\iota_{n,n+m})_*\sO_n(p^mq) \arrow[r] &
        \sO_{n+m}(q) \arrow[r] &
        (\iota_{m,n+m})_*\sO_m(q) \arrow[r] &
        0
    \end{tikzcd}
    \end{equation}
of quasi-coherent $\sO_{X_{n+m}}$-modules.
\end{proposition}
\begin{proof}
Consider the exact sequence \autoref{eqn:F_V_exact_sequence}, \emph{viz.}
    $$\begin{tikzcd}
        0 \arrow[r] &
        F^m_*W_nR \arrow[r, "V^m"] &
        W_{n+m}R \arrow[r, "R^n"] &
        W_mR \arrow[r] &
        0.
    \end{tikzcd}$$
By \autoref{prop:Wn_of_graded_ring} it is an exact sequence of \emph{graded} $W_{n+m}R$-modules. So the twisted sequence of $W_n(R)$-modules
    $$\begin{tikzcd}
        0 \arrow[r] &
        (F^m_*W_nR)(q) \arrow[r, "V^m"] &
        (W_{n+m}R)(q) \arrow[r, "R^n"] &
        (W_mR)(q) \arrow[r] &
        0
    \end{tikzcd}$$
is still exact. By \cite[2.5.4]{EGA_II}, after applying the functor $(-)^\sim$, i.e.~ after taking associated quasi-coherent sheaves on $X_{n+m}$, we get an exact sequence of sheaves of $\sO_{X_{n+m}}$-modules. By definition $(W_{n+m}R)(q)^\sim=\sO_{n+m}(q)$, while the two other sheaves have been identified in \autoref{prop:identification_Serre_sheaves}.
\end{proof}

For ease of notation, from now on we write $(\iota_{n,n+m})_*\sO_n(q)=\sO_n(q)$ if there is no risk of confusion. 

\begin{corollary}\label{cor:birth_of_Serre_sheaves}
Let $n\geq 1$ be an integer. Then:
    \begin{enumerate}
        \item If $l$ is an \emph{integer} then we have an exact sequence 
        \begin{equation*}
            0 \to F_*\sO_{n-1}(pl)\to \sO_n(l)\to \sO_1(l)\to 0
        \end{equation*}
        of $\sO_{X_n}$-modules.

        \item Let $i$ and $m$ be integers such that $i>0$ and $m$ is not divisible by $p$. Then:
        \begin{equation}\label{eqn:identify_graded_pieces}
                \sO_n\left(\frac{m}{p^i}\right)=
                \begin{cases}
                    F_*^i\sO_{n-i}(m) & \text{if }i<n, \\
                    0 & \text{if }i\geq n.
                \end{cases}
        \end{equation}
    \end{enumerate}
\end{corollary}
\begin{proof}
Both points are special cases of \autoref{eqn:exact_seq_Serre_sheaves}. For the second one, in addition we use \autoref{rmk:pathologies_Serre_sheaves} to see that: $\sO_n(m/p^i)=0$ when $i\geq n$, since $W_nR$ is $\frac{1}{p^{n-1}}\mathbb{N}$-graded; and when $1\leq i\leq n-1$, that $\sO_i(m/p^i)=0$.
\end{proof}

\subsection{Witt schemes associated to cones}\label{section:Witt_and_cones}
Let $X$ be a projective $\bF_p$-scheme, and $\mathscr{L}$ an ample line bundle on $X$. In this sub-section, we let
        $$R=R(X,\mathscr{L})=\bigoplus_{n\geq 0}H^0(X,\mathscr{L}^n)$$
be the section ring of $\mathscr{L}$. It is naturally $\mathbb{N}$-graded, but we regard it as $\mathbb{Q}_{\geq 0}$-graded by setting $R_\alpha=0$ when $\alpha\notin\mathbb{N}$.

Since $\mathscr{L}$ is ample, it is well-known that we have an isomorphism $X\cong \Proj(R)$ under which $\mathscr{L}^r$ corresponds to $\sO_{\Proj(R)}(r)$ for every integer $r$ \cite[4.6.3, 5.3.3]{EGA_II}. Moreover, if $f\in R_+$ is homogeneous, then the open set $X_f$ corresponds to $D_+(f)$ in $\Proj(R)$ \cite[(4.2.1.2)]{EGA_II}. In particular,
        \begin{equation}\label{eqn:section_ample}
        \Gamma(X_f,\mathscr{L}^r)=
        \Gamma(D_+(f),\sO(r))=
        (R_f)_r.
        \end{equation}
Now fix an integer $n\geq 1$. We define the \emph{$n$-truncated Teichmüller lift} of $\mathscr{L}$, which is a line bundle on $X_n=W_nX$ denoted $\underline{\mathscr{L}}_n$, as follows \cite[\S 3.2]{Tanaka_Vanishing_thm_of_Kod_type_for_Witt_sheaves}. If $\{U_i\}$ is an open cover of $X$ which trivializes $\mathscr{L}$, and if $t_{ij}\in H^0(U_{ij},\sO_X^*)$ denote the transition functions of $\mathscr{L}$, then $\underline{\mathscr{L}}_n$ is the invertible $W_n\sO_X$-module associated to the trivializing cover $\{W_nU_i\}$ and the transition functions $\underline{t_{ij}}\in H^0(W_nU_{ij},\sO_{W_nX}^*)$.

\begin{lemma}
For any $i,j\in \mathbb{Z}$ we have $\underline{\mathscr{L}^i}_n\otimes \underline{\mathscr{L}^j}_n\cong \underline{\mathscr{L}^{i+j}}_n$.
\end{lemma}
\begin{proof}
The transition functions of the tensor product of two line bundles, are the product of their transition functions (for a common trivializing cover). So the statement follows from multiplicativity of Teichmüller lifts.
\end{proof}

\begin{lemma}\label{lemma:restriction_Teichmuller_lift}
Consider the thickening $\iota\colon X_n\hookrightarrow X_{n+1}$. Then $\iota^*\underline{\mathscr{L}}_{n+1}=\underline{\mathscr{L}}_n$.
\end{lemma}
\begin{proof}
The morphism $\iota$ corresponds to the sheaf morphism $R\colon W_{n+1}\sO_X\to W_n\sO_X$. The statement follows from the observation that the restriction $R(\underline{t}_{n+1})=\underline{t}_n$ for any $t\in H^0(U_{ij},\sO_X)$.
\end{proof}

\begin{corollary}\label{cor:Teich_lift_preserves_ample}
The sheaf $\underline{\mathscr{L}}_n$ is ample on $X_n$.
\end{corollary}
\begin{proof}
By \autoref{lemma:restriction_Teichmuller_lift} the restriction of $\underline{\mathscr{L}}_n$ on $X$ is $\mathscr{L}$, and by \autoref{lemma:thickening_of_Proj} the closed immersion $X\hookrightarrow X_n$ is a thickening. Since $X_n$ is of finite type over $W_n\bF_p$, it is Noetherian and the ideal defining $X$ is nilpotent. So we can apply \cite[4.5.13]{EGA_II}.
\end{proof}

\begin{lemma}\label{lemma:section_Teich_lift}
Let $V\subset X$ be an open subset and $r$ be an integer. Then:
        $$H^0(W_nV,\underline{\mathscr{L}^r}_n)=\left\{
        (t_0,\dots,t_{n-1}) \mid t_i\in H^0\left(V,\mathscr{L}^{rp^i}\right)
        \right\}.$$
\end{lemma} 
\begin{proof}
Write $V_i=V\cap U_i$. Then $H^0(W_nV,\underline{\mathscr{L}^r}_n)$ is the set of arrays $(f^{(i)})_{i}$ such that: $f_i\in H^0(W_nV_i,\sO_{W_nX})$ for each $i$, and 
$f^{(i)}=\underline{t}_{ij}^rf^{(j)}$ on $W_nV_{ij}$ for every pairs of indices $i\neq j$. Now write $f^{(i)}=(f_0^{(i)}, \dots,f_{n-1}^{(i)})$. Given how Teichmüller lifts scale elements in $W_n\sO_X$ (\autoref{lemma:properties_Teich_lift}.c), the gluing condition on the $f^{(i)}$ is equivalent to say: for every $s\in \{0,\dots,n-1\}$, and every pair of indices $i\neq j$, we have
        $f_s^{(i)}=t_{ij}^{rp^s}f_s^{(j)}$.
As the transition functions of $\mathscr{L}^{rp^s}$ are the $t_{ij}^{rp^s}$, we obtain that the gluing condition on the $f^{(i)}$ are equivalent to: for each $s$, the local sections $\{f^{(i)}_s\}_i$ glue into an element of $H^0(V,\mathscr{L}^{rp^s})$. This proves the statement.
\end{proof}

For the rest of the sub-section, we fix the integer $n$.
For simplicity, for $r\in \mathbb{Z}$ and $1\leq m\leq n$, we denote by $\underline{\mathscr{L}^r}_m$ the pushforward of the Teichmüller lift of $\mathscr{L}^r$ on $X_m$ under the thickening $X_m\hookrightarrow X_n$.

By \autoref{prop:Wn_commutes_with_Proj} we have $X_n\cong \Proj(W_nR)$, so $X_n$ is endowed with the collection of Serre sheaves
    $$\sO_{X_n}(q)=\sO_n(q), \quad q\in \mathbb{Q},$$
in addition to the sheaves $\underline{\mathscr{L}^r}_m$. 

\begin{proposition}\label{prop:teich_lift_and_Serre_sheaves}
If $r$ is an integer, then $\sO_n(r)\cong \underline{\mathscr{L}^r}_n$ on $X_n$.
\end{proposition}
\begin{proof}
Let us compare the sections of both sheaves on $D_+(\underline{f})$:
    \begin{eqnarray*}
        \Gamma\left( D_+(\underline{f}), \sO_n(r)\right)
        &=&
        (W_nR)(r)_{(\underline{f})} \\
        &=&
        (W_n(R_f))_r \\
        &=&
        \left\{(t_0,\dots,t_{n-1})\mid 
        t_i\in (R_f)_{p^ir}\right\} \\
        &=&
        \left\{(t_0,\dots,t_{n-1})\mid 
        t_i\in \Gamma(X_f,\mathscr{L}^{rp^i})\right\}
    \end{eqnarray*}
where we have used \autoref{lemma:Wn_and_localization} for the second equality, and \autoref{eqn:section_ample} for the last one. On the other hand, as $X_f=D_+(f)$ we have $W_nX_f=D_+(\underline{f})$, and so by \autoref{lemma:section_Teich_lift} we get
    \begin{eqnarray*}
        \Gamma\left( D_+(\underline{f}), \underline{\mathscr{L}}_n^r\right)
        &=&
        \left\{ (t_0,\dots,t_{n-1})\mid 
        t_i\in \Gamma(X_f,\mathscr{L}^{rp^i})
        \right\}.
    \end{eqnarray*}
So we obtain identifications
    $$\Gamma\left( D_+(\underline{f}), \sO_n(r)\right)=
    \Gamma\left( D_+(\underline{f}), \underline{\mathscr{L}^r}_n\right)$$
which are compatible with restrictions on smaller basic open subsets, as the reader will check. This implies the statement.
\end{proof}

From \autoref{cor:birth_of_Serre_sheaves} we deduce:

\begin{corollary}\label{cor:identitication_Serre_sheaves}
On $X_n$, for every integer $l\in \mathbb{Z}$ we have an exact sequence
        $$0\to F_*\underline{\mathscr{L}^{pl}}_{n-1}
        \to \underline{\mathscr{L}}^l_n
        \to \underline{\mathscr{L}}_1^l \to 0.$$
Furthermore, if $n>i\geq 1$ is an integer, and $m\in \mathbb{Z}$ is an integer not divisible by $p$, then
        $$\sO_n\left(\frac{m}{p^i}\right)
        = F_*^i\underline{\mathscr{L}^m}_{n-i}$$
on $X_n$. \hfill \qedsymbol
\end{corollary}

There are two ``affine cones" that we can construct over $X_n$: the spectrum of the section ring $\mathscr{R}=\bigoplus_{r\geq 0} H^0(X_n,\underline{\mathscr{L}}^r_n)$, and $W_n\Spec(R)=\Spec(W_nR)$. The ring $\mathscr{R}$ is $\mathbb{N}$-graded, while $W_nR$ is $\frac{1}{p^{n-1}}\mathbb{N}$-graded. In fact, by \autoref{prop:teich_lift_and_Serre_sheaves} we have a graded inclusion $\mathscr{R}\hookrightarrow W_nR$ inducing 
$\mathscr{R}_r=(W_nR)_r$ for every integer $r\geq 0$. So we obtain a commutative diagram
        $$\begin{tikzcd}
        \Spec(W_nR)\arrow[rr, "\mu"] && \Spec(\mathscr{R})
        \\
        \Spec(W_nR)^*\arrow[dr, "\pi_{W_nR}" below left] \arrow[u, hook] \arrow[rr] && \Spec(\mathscr{R})^*\arrow[dl, "\pi_{\mathscr{R}}"] \arrow[u, hook] \\
        & X_n
        \end{tikzcd}$$
where $(-)^*$ denotes the complement of the closed point given by the irrelevant ideal. The morphism $\mu$ is a finite universal homeomorphism which factors the Frobenius morphism $F^{n-1}$ of $\Spec(W_nR)$. In particular we can regard $\Spec(W_nR)^*$ as a thickening of $\Spec(\mathscr{R})^*$ over $X_n$.

\subsubsection{Local cohomology at the vertex}
We compute the local cohomology of $W_nR$ along its irrelevant ideal, equivalently of $\Spec(W_nR)$ along its vertex $\upsilon$. 

Let us fix some notation. Since $\mathscr{L}$ is ample, we can find a positive integer $r$ and global sections $f^{(1)},\dots,f^{(s)}\in H^0(X,\mathscr{L}^r)=R_r$ such that the $X_{f^{(i)}}=D_+(f^{(i)})$ form an affine open cover of $X$. For any $n\geq 1$, we let
$\underline{f}_n^{(i)}\in H^0(X_n,\underline{\mathscr{L}}^r_n)$ be the Teichmüller lifts of these global sections (cf.\ \autoref{lemma:section_Teich_lift}). 
Since $X\hookrightarrow X_n$ is a thickening, the affine open sets
$U_n^{(i)}=D_+(\underline{f}_n^{(i)})$ form an open cover of $X_n$. 
Given an increasing sequence $J=(i_1,\dots,i_N)$, 
we let
    $$U^{(J)}_n=\bigcap_{j=1}^NU_n^{(i_j)}
    =D_+\left( \underline{\mathbf{f}}_n^{(i_1,\dots,i_N)}
    \right) 
    \quad \text{where} \quad
    \underline{\mathbf{f}}_n^{(i_1,\dots,i_N)}=\prod_{j=1}^N \underline{f}_n^{(j)}.$$
If the sequence $(i_1,\dots,i_N)$ if empty, we declare this product to be $1$, so that $U^\emptyset_n=X_n$.

For any quasi-coherent sheaf of $\sO_{X_n}$-modules $\sF$, consider the ordered \v{C}ech complex
        \begin{equation}\label{eqn:Cech_complex}
        0\to \bigoplus_{i}\sF\left(U_n^{(i)}\right)
        \to 
        \bigoplus_{i<j}\sF\left(U_n^{(i,j)}\right)\to \dots
        \end{equation}
Here the direct sum of over $i$ is placed in cohomological degree $0$, and
the differentials of the complex are the alternating sums of restriction maps: see \cite[01FG]{stacks-project}.
Then the cohomology of the complex \autoref{eqn:Cech_complex} is the cohomology of $\sF$ on $X_n$: combine \cite[01FK, 01FM]{stacks-project} with \cite[01XD]{stacks-project}.

To state the following result, we define the following subset of $\mathbb{Z}^2$:
\[ \Lambda_n \coloneqq \left\{(m,a) \in \mathbb{Z}^2 \mid \text{ either } n>a>0 \text{ and } p \nmid m, \text{ or } a=0 \text{ and } m \in \mathbb{Z}\right\}. \]  
Observe that $p^{-n+1}\mathbb{Z}=\{m/p^a\mid (m,a)\in \Lambda_n\}$.

\begin{proposition}\label{prop:local_cohom_at_vertex}
We have
        $$H^{i+1}_{\upsilon}(\Spec(W_nR), \sO_{W_nR})=
        \bigoplus_{(m,a)\in \Lambda_n}
        H^i(X_{n-a},\underline{\mathscr{L}}^m_{n-a})$$
for every $i\geq 1$.
\end{proposition}
\begin{proof}
The ideal $(f^{(1)},\dots,f^{(s)})$ is $R_+$-primary. As the kernel of the graded restriction map $W_nR\to R$ is nilpotent, we obtain that the ideal $(\underline{f}^{(1)}_n,\dots,\underline{f}^{(s)}_n)$ is $(W_nR)_+$-primary. So it follows from \cite[Theorems 7.3 and 7.13]{24_hours_local_cohomology} that the local cohomology
$H^\bullet_{(W_nR)_+}(W_nR)$ is computed by the complex
        \begin{equation}\label{eqn:complex_for_local_cohom}
        0\to W_nR\to \bigoplus_i (W_nR)[1/\underline{f}_n^{(i)}] \to 
        \bigoplus_{i<j} (W_nR)[1/\underline{\mathbf{f}}_n^{(i,j)}]
        \to \dots
        \end{equation}
where the differentials are alternating sums of localization maps.
This is a complex of $p^{-n+1}\mathbb{Z}$-graded $W_nR$-module, with graded differentials, whose homogeneous parts we identify now.
Let $(m,a)\in\Lambda_n$ and fix a subset $J\subset \{1,\dots,s\}$, possibly empty. Then we have:
        \begin{eqnarray*}
            (W_nR)[1/\underline{\mathbf{f}}_n^{(J)}]_{m/p^a}
            &=&
            \Gamma\left(D_+(\underline{\mathbf{f}}_n^{(J)}),
            \sO_n(m/p^a)\right) \\
            &=&
            \Gamma\left(
            D_+(\underline{\mathbf{f}}_n^{(J)}),
            F_*^a\underline{\mathscr{L}}_{n-a}^m 
            \right) \\
            &=&
            \Gamma\left(
            D_+(\underline{\mathbf{f}}_{n-a}^{(J)}),
            \underline{\mathscr{L}}_{n-a}^m 
            \right) \\
            &=&
            H^0\left( U^{(J)}_{n-a}, \underline{\mathscr{L}}_{n-a}^m \right)
        \end{eqnarray*}
where the first equality holds by \autoref{eqn:Serre_sheaf_on_basic_open}, and the second one follows from  \autoref{cor:identitication_Serre_sheaves}; all these equalities take place in the category of abelian groups. Therefore we find
        $$(W_nR)[1/\underline{\mathbf{f}}_n^{(J)}]=
        \bigoplus_{(m,a)\in \Lambda_n}
        H^0\left( U^{(J)}_{n-a}, \underline{\mathscr{L}}_{n-a}^m \right)$$
as abelian groups. Define the complexes
    $$\check{C}(U^\bullet_{n-a},\underline{\mathscr{L}}^m_{n-a})=
    \left(
        0\to H^0(X_{n-a}, \underline{\mathscr{L}}^m_{n-a})\to 
        \bigoplus_i H^0(U^{(i)}_{n-a}, \underline{\mathscr{L}}^m_{n-a})
        \to \dots
        \right)$$
where the differentials are the alternating sums of restrictions maps. By our description of $(W_nR)[1/\underline{\mathbf{f}}_n^{(J)}]$ and the fact that the differentials of \autoref{eqn:complex_for_local_cohom} are graded maps, we find that \autoref{eqn:complex_for_local_cohom} can be written as the direct sum of complexes
        $$\bigoplus_{(m,a)\in\Lambda_n}
        \check{C}(U^\bullet_{n-a},\underline{\mathscr{L}}^m_{n-a}).$$
Therefore
        $$H^i_{(W_nR)_+}(W_nR)=
        \bigoplus_{(m,a)\in\Lambda_n}
        h^i\left(\check{C}(U^\bullet_{n-a},\underline{\mathscr{L}}^m_{n-a})\right)
        \quad \text{for all }i\geq 0.$$
Now the shift of the ``stupid truncation" $(\sigma_{\geq 1}\check{C}(U^\bullet_{n-a},\underline{\mathscr{L}}^m_{n-a}))[1]$ is nothing else than the complex \autoref{eqn:Cech_complex} for the sheaf $\underline{\mathscr{L}}_{n-a}^m$ on $X_{n-a}$. Taking the stupid truncation $\sigma_{\geq 1}$ does not affect the cohomology in degrees $\geq 2$.
So by what we said before the proof, we find
    $$H^{i+1}_{(W_nR)_+}(W_nR)=
        \bigoplus_{(m,a)\in\Lambda_n}
        H^i(X_{n-a},\underline{\mathscr{L}}_{n-a}^m)
        \quad \text{for all }i\geq 1$$
as claimed.
\end{proof}

\bibliographystyle{amsalpha}
\bibliography{refs}

\end{document}